\documentclass[11pt]{amsart}
\usepackage[margin=1.0in]{geometry} 
\usepackage{esint,amsthm,amsmath,amssymb,amsfonts,graphicx,color,comment,enumerate,psfrag,caption,bbm,bm,hyperref,enumitem,mathrsfs}
\usepackage{mathtools}

\usepackage{tikz,pgf}
\usepackage{pgfplots}
\usetikzlibrary{calc}
\usetikzlibrary{patterns}
\usetikzlibrary{patterns.meta}

\allowdisplaybreaks

\DeclareMathOperator*{\esssup}{ess\,sup}
\DeclareMathOperator\supp{supp}

\newtheorem{lemma}{Lemma}[section]
\newtheorem{remark}{Remark}[section]
\numberwithin{equation}{section}
\newtheorem{theorem}{Theorem}[section]
\newtheorem{proposition}[theorem]{Proposition}

\newtheorem{corollary}[theorem]{Corollary}

\begin{document}
\title[Bochner-Riesz means for Grushin operator]{On Bochner-Riesz means for the Grushin operator and applications}

\author[J. Singh]{Joydwip Singh} 

\address[J. Singh]{Department of Mathematical Sciences, Indian Institute of Science Education and Research Mohali, Mohali--140306, Punjab, India.}
\email{joydwipsingh@gmail.com}



\begin{abstract}
In this paper, we study the boundedness of the maximal Bochner-Riesz means $S_*^{\alpha}(\mathcal{L})$, the Bochner-Riesz square function $\mathfrak{S}^{\alpha}(\mathcal{L})$ and the bilinear Bochner-Riesz means $\mathcal{B}^{\alpha}$ associated with the Grushin operator $\mathcal{L}$ on $\mathbb{R}^d$. The main novelty of our results lies in the fact that the smoothness parameter $\alpha$ is expressed in terms of the topological dimension $d$ of the underlying space, rather than its homogeneous dimension. As applications, we also establish $L^p$-boundedness of the spherical type maximal functions and local smoothing estimates for the Grushin operator.
\end{abstract}

\maketitle

\setcounter{tocdepth}{1}
\tableofcontents

\section{Introduction}
For $d_1, d_2 \in \mathbb{N}$, let $d=d_1+d_2$. On $\mathbb{R}^d$, the Grushin operator is defined by
\begin{align*}
    \mathcal{L} &= -\Delta_{x'} - |x'|^2 \Delta_{x''} ,
\end{align*}
where $x=(x',x'')\in \mathbb{R}^{d_1} \times \mathbb{R}^{d_2}$, $|x'|$ is the Euclidean norm of $x'$ and $\Delta_{x'}$, $\Delta_{x''}$ are the Euclidean Laplacian on $\mathbb{R}^{d_1}$, $\mathbb{R}^{d_2}$ respectively. The Grushin operator $\mathcal{L}$ turn out to be positive and essentially self-adjoint on $L^2(\mathbb{R}^d)$ with respect to the Lebesgue measure on $\mathbb{R}^d$. Consequently, using the functional calculus of the Grushin operator, for any bounded Borel function $F : \mathbb{R} \to \mathbb{C}$, the multiplier operator $F(\mathcal{L})$ associated with the Grushin operator $\mathcal{L}$ is defined by
\begin{align}
\label{Linear spectral multiplier}
    F(\mathcal{L}) f(x) &= \frac{1}{(2\pi)^{d_2}} \int_{\mathbb{R}^{d_2}} \sum_{k=0}^{\infty} F([k]|\lambda|) P_k^{\lambda}f^{\lambda}(x') \, e^{i \lambda \cdot x''} \, d\lambda ,
\end{align}
for $f \in \mathcal{S}(\mathbb{R}^d)$, where $[k] := 2k+d_1$ and
\begin{align*}
    f^{\lambda}(x') = \int_{\mathbb{R}^{d_2}} f(x',x'') e^{-i \lambda \cdot x''} \, dx'' ,
\end{align*}
denote the Fourier transform of $f$ with respect to the second variable, and $P_k^{\lambda}$ denote the projection of $L^2(\mathbb{R}^{d_1})$ onto the $k$-th eigen space associated to the eigen value $[k]|\lambda|$ of the scaled Hermite operator $H(\lambda):= (-\Delta_{x'} + |x'|^2 |\lambda|^2)$ for $\lambda \neq 0$. For more details, see \cite{Martini_Sikora_Grushin_2012, Niedorf_Grushin_2022}.

\medskip
In view of the spectral theorem, the necessary and sufficient condition for the operator $F(\mathcal{L})$ to be $L^2(\mathbb{R}^d)$-bounded is that the corresponding multiplier function $F$ is bounded on $\mathbb{R}$. However for $p \neq 2$, it is known that only boundedness of the multiplier function $F$ is not sufficient to get the $L^p(\mathbb{R}^d)$-boundedness of $F(\mathcal{L})$, and depending on the singularity of $F$ one needs extra smoothness assumption on it, see \cite{Martini_Muller_Grushin_2014, Niedorf_Grushin_2022}. In particular, if the multiplier function $F$ has singularity on a sphere of radius $R$ for some $R>0$, that is, if we take $F(\eta)=(1-\eta/R^2)_{+}^{\alpha}$ for $\alpha \geq 0$, where $(r)_+ = \max\{r, 0\}$ for $r>0$, then the corresponding multiplier operator turned out to be the well known Bochner-Riesz multiplier associated with the Grushin operator.

\subsection{Linear Bochner-Riesz means for Grushin operator}
For $\alpha \geq 0$ and $R>0$, the Bochner-Riesz operator associated with the Grushin operator is defined by
\begin{align*}
    S_R^{\alpha}(\mathcal{L}) f(x) &= \frac{1}{(2\pi)^{d_2}} \int_{\mathbb{R}^{d_2}} \sum_{k=0}^{\infty} \left(1-\frac{[k]|\lambda|}{R^2} \right)_{+}^{\alpha} P_k^{\lambda}f^{\lambda}(x') \, e^{i \lambda \cdot x''} \, d\lambda .
\end{align*}
One of the most interesting question regarding the Bochner-Riesz multiplier for Grushin operator is, to find the sharp range of the smoothness parameter $\alpha$ so that the corresponding Bochner-Riesz multiplier $S_R^{\alpha}(\mathcal{L})$ extends to a bounded operator on $L^p(\mathbb{R}^d)$ for $p\neq 2$. In fact, this problem is related to the dimension of the underlying space. For Grushin operator there are two notions of dimension, one is called the homogeneous dimension, denoted by $Q:=d_1 + 2d_2$, and the other is topological dimension, denoted by $d:=d_1+d_2$. Note that $Q$ is strictly larger than $d$. For sub-elliptic operators the smoothness parameter for sharp spectral multiplier results are often expressed in terms of the topological dimension rather than the homogeneous dimension of the underlying space. Proving this kind of sharp multiplier has a long history, and goes back to the first work of M\"uller-Stein \cite{Muller_Stein_Spectral_Multiplier-Heisenberg_1994} and Hebisch \cite{Hebisch_Spectral_Multiplier_Heisenberg_1993} in case of Heisenberg-type groups. For Grushin operator the $L^p$-boundedness of $S_R^{\alpha}(\mathcal{L})$ has been well studied, see \cite{Martini_Sikora_Grushin_2012, Martini_Muller_Grushin_2014, Chen_Ouhabaz_Grushin_2016, Niedorf_Grushin_2022}. In fact, the following sharp result is known.

For $d_1, d_2 \in \mathbb{N}$, let us set
\begin{align*}
    \mathfrak{p}_{d_1, d_2} &:= \min\left\{\frac{2d_1}{d_1+2}, \frac{2(d_2+1)}{d_2+3} \right\} .
\end{align*}
We often call $\mathfrak{p}_{d_1, d_2}$ and its H\"older's conjugate $\mathfrak{p}_{d_1, d_2}'$ to be the Stein-Tomas exponent associated with the Grushin operator. For $p \in [1, \infty]$ and $m \in \mathbb{N}$, let us also set
\begin{align*}
    \alpha_m(p) &:= \max\{m|\tfrac{1}{p}-\tfrac{1}{2}|-\tfrac{1}{2}, 0\} .
\end{align*}

\begin{theorem}[{\cite[Theorem 2]{Martini_Muller_Grushin_2014}, \cite[Theorem 1.2]{Niedorf_Grushin_2022}}]
\label{Theorem: Bochner-Riesz old result}
The Bochner-Riesz operator $S_R^{\alpha}(\mathcal{L})$ is bounded on $L^p(\mathbb{R}^d)$, whenever
\begin{enumerate}[label={\rm(\arabic*)}]
    \item $\alpha>\frac{d-1}{2}$ and $p \in [1, \infty]$.
    \item $\alpha>\alpha_d(p)$ and $p \in [1, \mathfrak{p}_{d_1, d_2}] \cup [\mathfrak{p}_{d_1, d_2}', \infty]$.
\end{enumerate}
    Moreover, the range of $\alpha$ is also optimal in the corresponding range of $p$.
\end{theorem}

In the above theorem, it is important to note the appearance of the topological dimension $d$ in the expression of smoothness parameter $\alpha$ for the sharp $L^p$-bounds for the Bochner-Riesz multipliers associated to $\mathcal{L}$. Note that the part (1) tells us that for any $\alpha$ bigger than $(d-1)/2$ the boundedness hold for all $p \in [1,\infty]$. The exponent $(d-1)/2$ is sharp in this case and sometimes called \emph{critical index} for the Bochner-Riesz means associated with the Grushin operator. While part (2) asks that given any $p \in [1, \infty]$, what is the minimum smoothness exponent needed (depending on $p$) in order to obtain the required sharp $L^p$-boundedness. This type of problems are also known as \emph{$p$-specific type} of boundedness problem. The above theorem gives information about the $L^p$-norm convergence of the Bochner-Riesz means $S_R^{\alpha}(\mathcal{L})$. One can analogously ask, what about the pointwise almost everywhere (often abbreviated as a.e.) convergence of $S_R^{\alpha}(\mathcal{L})$, that is, for $f \in L^p(\mathbb{R}^d)$ what is sharp range of the smoothness parameter $\alpha$ needed, so that, as $R \to \infty$, it hold $S_R^{\alpha}(\mathcal{L})f(x) \to f(x)$ a.e. $x \in \mathbb{R}^d$. In order to study this question, one naturally lead to consider the maximal operator corresponding to the Bochner-Riesz multiplier $S_R^{\alpha}(\mathcal{L})$. 

The maximal Bochner-Riesz operator associated with the Grushin operator is defined by
\begin{align*}
    S_*^{\alpha}(\mathcal{L})f(x) &= \sup_{R>0} |S_R^{\alpha}(\mathcal{L})f(x)| .
\end{align*}
Here we are interested in the $L^p(\mathbb{R}^d)$-boundedness of $S_*^{\alpha}(\mathcal{L})$. In this direction, the following is our main result.

\begin{theorem}
\label{Theorem: Maximal Bochner-Riesz Grushin}
Let $1<p\leq \infty$. Then the following estimate holds
\begin{align*}
    \|S_*^{\alpha}(\mathcal{L})f\|_{L^p(\mathbb{R}^d)} &\leq C \|f\|_{L^p(\mathbb{R}^d)} ,
\end{align*}
whenever
\begin{enumerate}[label={\rm(\arabic*)}]
    \item $\alpha>\alpha_d(p)$ and $\mathfrak{p}_{d_1, d_2}' \leq p \leq \infty$.
    \item $\alpha> \frac{\frac{1}{2}-\frac{1}{p}}{\frac{1}{2}-\frac{1}{\mathfrak{p}_{d_1, d_2}'}} \alpha_d(\mathfrak{p}_{d_1, d_2}')$ and $2<p<\mathfrak{p}_{d_1, d_2}'$.
    \item $\alpha>d(\frac{1}{p}-\frac{1}{2})$ and $1<p\leq 2$.
\end{enumerate}
    Moreover, at $p=2$ and in $\mathrm{(1)}$, the range of $\alpha$ is also optimal in the corresponding range of $p$.
\end{theorem}

Let us mention that in the Euclidean context, there has been lot of research conducted regarding the boundedness of maximal Bochner-Riesz means on $\mathbb{R}^n$. When $n=2$ and $p \geq 2$, Carbery \cite{Carbery_Maximal_Bochner_Riesz_R2_case_1983} proved the complete sharp range for $L^p$-boundedness of maximal Bochner-Riesz means. While for $n\geq 3$ and $p >2$, only partial results are known, see \cite{Christ_almost_Everywhere_Bochner_Riesz_1985, Seeger_Maximal_Fourier_Mult_1986, Sanghyuk_Lee_Improved_Bochner-Riesz_2004, Gan_Oh_Wu_New_Bound_higher_dimension_2025}. Christ \cite{Christ_almost_Everywhere_Bochner_Riesz_1985} and Seeger \cite{Seeger_Maximal_Fourier_Mult_1986} independently proved the result in the \emph{Stein-Tomas restriction range}. Since in the above Theorem \ref{Theorem: Maximal Bochner-Riesz Grushin}, we are also getting result in the Stein-Tomas range for the Grushin operator, our result can be seen as an analogue of \cite{Christ_almost_Everywhere_Bochner_Riesz_1985, Seeger_Maximal_Fourier_Mult_1986}, where the Euclidean dimension $n$ of $\mathbb{R}^n$ is replaced by the topological dimension $d$ of the underlying space $\mathbb{R}^d$.

On the other hand, for the range $1<p<2$, there has been very little progress made for maximal Bochner-Riesz means on $\mathbb{R}^n$. Unlike the Bochner-Riesz means, the necessary range for maximal Bochner-Riesz means is not symmetric for $p>2$ and $p<2$, additional necessary condition was proved by Tao \cite{Tao_Bochner_Riesz_P_less_2_case_1998}. For the positive result when $n=2,3$, see \cite{Tao_Maximal_Bochner_Riesz_Plane_2002, Li_Wu_Maximal_Bochner_Riesz_2020, Gan_Wu_Maximal_Bochner_Riesz_2025}. 

\medskip
As an immediate corollary of the above theorem we also obtain the pointwise almost convergence of the Bochner-Riesz means $S_R^{\alpha}(\mathcal{L})$. In fact, we have the following result.

\begin{corollary}
\label{Corollary: Pointwise convergence Grushin}
Let $\alpha$ and $p$ be as in Theorem \ref{Theorem: Maximal Bochner-Riesz Grushin}. Then for $f \in L^p(\mathbb{R}^d)$
\begin{align*}
    \lim_{R \to \infty} S_R^{\alpha}(\mathcal{L})f(x) &= f(x) \qquad \text{a.e.} \quad x \in \mathbb{R}^d . 
\end{align*}
    
\end{corollary}

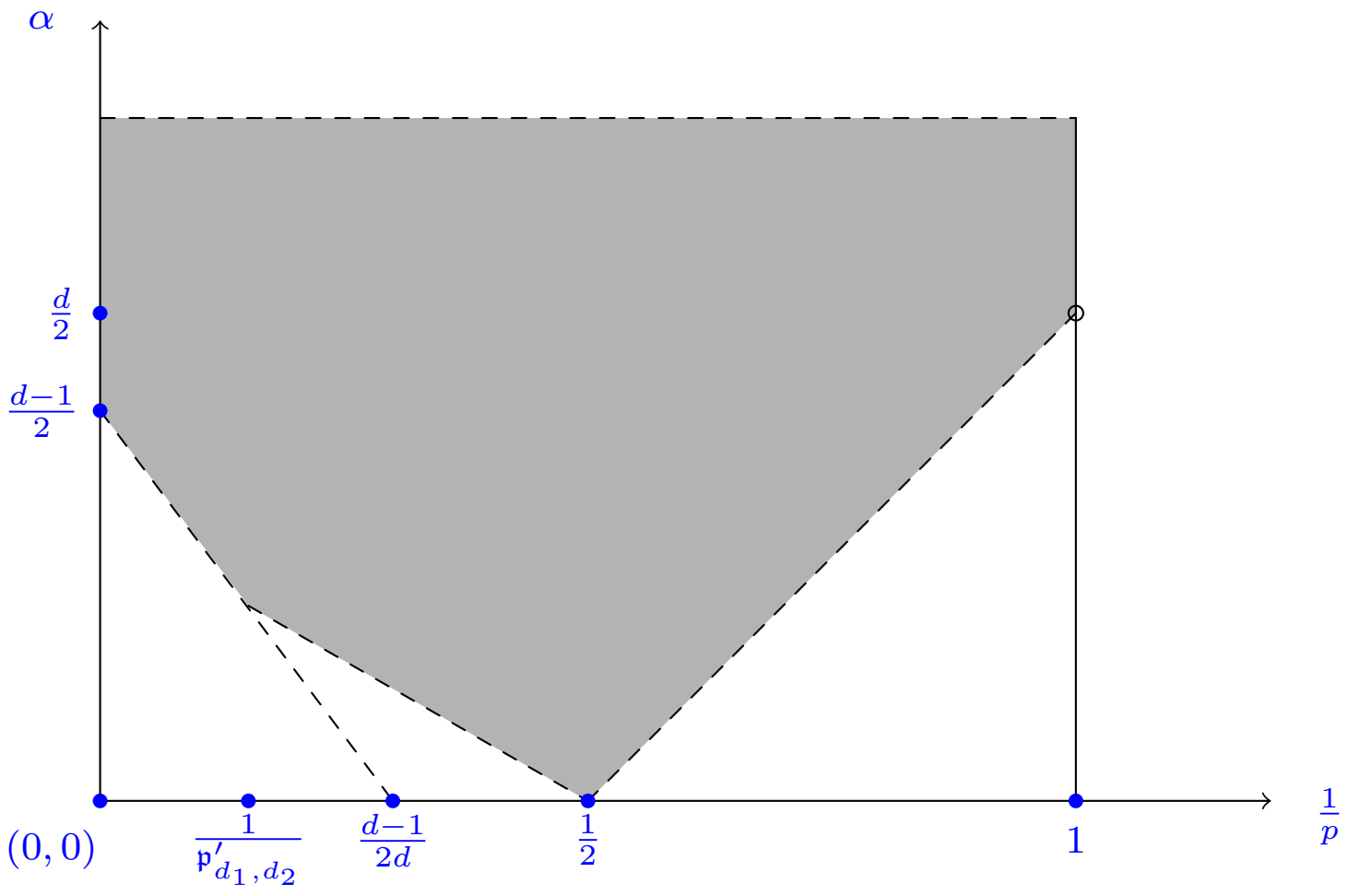
\begin{figure}[!ht]
\begin{centering}
\definecolor{qqqqff}{rgb}{0,0,1}
\begin{tikzpicture}[line cap=round,line join=round,x=1.4cm,y=0.7cm]
\fill[color=black,fill=black,fill opacity=0.3] (0,4) -- (0.76,2) -- (2.5,0) -- (5,5) -- (5,7) -- (0,7) -- cycle;
\draw [dashed](0,4)-- (1.5,0);
\draw [dashed](0.76,2)-- (2.5,0);
\draw [dashed](5,5)-- (2.5,0);
%\draw [-] (0,4) -- (4,0);
%\draw [-] (0,6) -- (5,0);
%\draw [-] (0,4) -- (5,0);
\draw [->] (0,0) -- (6,0);
\draw [->] (0,0) -- (0,8);
\draw [-](5,0)-- (5,7);
\draw [dashed](0,7)-- (5,7);
\begin{scriptsize}
\fill [color=qqqqff] (0,0) circle (1.5pt);
\fill [color=qqqqff] (0,5) circle (1.5pt);
\draw [] (5,5) circle (1.5pt);
\fill [color=qqqqff] (5,0) circle (1.5pt);
\fill [color=qqqqff] (2.5,0) circle (1.5pt);
\fill [color=qqqqff] (1.5,0) circle (1.5pt);
\fill [color=qqqqff] (0.76,0) circle (1.5pt);
\fill [color=qqqqff] (0,4) circle (1.5pt);
\draw[color=qqqqff] (-0.3,4) node {$\frac{d-1}{2}$};
\draw[color=qqqqff] (-0.2,5) node {$\frac{d}{2}$};
\draw[color=qqqqff] (2.5,-0.4) node {$\frac{1}{2}$};
\draw[color=qqqqff] (5.0,-0.4) node {$1$};
\draw[color=qqqqff] (0.76,-0.5) node {$\frac{1}{\mathfrak{p}_{d_1, d_2}'}$};
\draw[color=qqqqff] (1.5,-0.4) node {$\frac{d-1}{2d}$};
\draw[color=qqqqff] (-0.25,-0.5) node {$(0,0)$};
\draw[color=qqqqff] (6.3,-0.16) node {$\frac{1}{p}$};
\draw[color=qqqqff] (-0.3,8) node {$\alpha$};
\end{scriptsize}
\end{tikzpicture}
        \caption{Black shaded region describes the $L^p(\mathbb{R}^d)$ boundedness of $S^{\alpha}_{*}(\mathcal{L})$ and pointwise convergence of $S^{\alpha}_{R}(\mathcal{L})f(x)$ as $R \to \infty$ (see Theorem \ref{Theorem: Maximal Bochner-Riesz Grushin}, Corollary \ref{Corollary: Pointwise convergence Grushin}).}
        \label{Figure: Linear pointwise convergence}
\end{centering}        
\end{figure}

In order to study the maximal Bochner-Riesz operator one naturally lead to consider the square function corresponding to the Bochner-Riesz operator. In the Euclidean setting, Bochner-Riesz square function was first introduced by Stein \cite{Stein_Summability_Fourier-Series_1958}, to study the pointwise behavior of Fourier series. There they also proved the $L^p$-boundedness of the Bochner-Riesz square function for $p=2$. After that this problem has been studied by many mathematicians depending on the range of $p$, whether it is bigger than $2$ or less than $2$. For the range $1<p<2$, see \cite{Sunouchi_Littlewood_Paley_1967, Igari_Kuratsubo_Lp_multipliers_1971}, while for the range $p>2$, one can see \cite{Christ_almost_Everywhere_Bochner_Riesz_1985, Seeger_Maximal_Fourier_Mult_1986, Lee_Roger_Seeger_Improved_Stein_Square_Function_2012, Lee_Square_Function_to_Bochner_Riesz_2018, Gan_Oh_Wu_New_Bound_higher_dimension_2025}. Not only on the pointwise almost everywhere convergence, Stein's square functions has various applications to other related problems also, for more details see \cite{Lee_Roger_Seeger_Improved_Stein_Square_Function_2012, Carbery_Maximal_Radial_Fourier_Mult_1985, Carbery_Gasper_Trebels_Radial_Fourier_Mult_1984, Lee_Roger_Seeger_Square_Function_Maximal_Fourier_Mult_2014}.

Consider the Bochner-Riesz square function associated with the Grushin operator defined by
\begin{align*}
    \mathfrak{S}^{\alpha}(\mathcal{L})f(x) &= \left(\int_0^{\infty} \left|\frac{\partial}{\partial t} S_t^{\alpha}(\mathcal{L})f(x) \right|^2 t \, dt \right)^{1/2} .
\end{align*}

Here in this paper, our another aim is to prove analogue of the Euclidean $L^p$-boundedness results for the Bochner-Riesz square function \cite{Sunouchi_Littlewood_Paley_1967, Christ_almost_Everywhere_Bochner_Riesz_1985, Seeger_Maximal_Fourier_Mult_1986} in the context of Grushin operator with smoothness parameter $\alpha$ possibly expressed in terms of the topological dimension $d$ of the underlying space. Indeed, regarding the $L^p$-boundedness of the square function $\mathfrak{S}^{\alpha}(\mathcal{L})$ the following is our main result.

\begin{theorem}
\label{Theorem: Stein square function Grushin}
Let $1<p<\infty$. Then the following estimate holds
\begin{align*}
    \|\mathfrak{S}^{\alpha}(\mathcal{L})f\|_{L^p(\mathbb{R}^d)} &\leq C \|f\|_{L^p(\mathbb{R}^d)} ,
\end{align*}
whenever
\begin{enumerate}[label={\rm(\arabic*)}]
    \item $\alpha>\alpha_d(p)+\frac{1}{2}$ and $\mathfrak{p}_{d_1, d_2}' \leq p <\infty$.
    \item $\alpha> \frac{\frac{1}{2}-\frac{1}{p}}{\frac{1}{2}-\frac{1}{\mathfrak{p}_{d_1, d_2}'}} \alpha_d(\mathfrak{p}_{d_1, d_2}')+\frac{1}{2}$ and $2< p<\mathfrak{p}_{d_1, d_2}'$.
    \item $\alpha>d(\frac{1}{p}-\frac{1}{2})+\frac{1}{2}$ and $1<p\leq 2$.
\end{enumerate}
Moreover, if $\alpha>\frac{d+1}{2}$, then $\mathfrak{S}^{\alpha}(\mathcal{L})$ is of weak type $(1,1)$, that is, there exists $C>0$ such that for all $\lambda>0$ and all $f \in L^1(\mathbb{R}^d)$,
\begin{align*}
    \Big|\Big\{x \in \mathbb{R}^d : \mathfrak{S}^{\alpha}(\mathcal{L})f(x)> \lambda \Big\}\Big| &\leq \frac{C}{\lambda} \|f\|_{L^1(\mathbb{R}^d)} .
\end{align*}
    
\end{theorem}

\subsection{Bilinear Bochner-Riesz means for Grushin operator}
The study of Bochner-Riesz means has close connection with the convergence of partial sum operator of the Fourier series. Analogously, in order to understand the convergence of product of two Fourier series, first it is convenient to study the corresponding bilinear Bochner-Riesz operator. Recently, on $\mathbb{R}^n$ this problem has attracted attention to lot of mathematicians, see \cite{Grafakos_Li_Disc_Multiplier_2006, Diestel_Grafakos_Ball_multiplier_problem_2007, Bernicot_Grafakos_Song_Yan_Bilinear_Bochner_Riesz_2015, Liu_Wang_Bilinear_Bochner_Riesz_Non_Banach_2020, Jeong_Lee_Vargas_Bilinear_Bochner_Riesz_2018, Jotsaroop_Shrivastava_Maximal_Bochner_Riesz_2022}. Outside the Euclidean settings, the bilinear Bochner-Riesz means also has been studied, see \cite{Bagchi_Molla_Singh_Bilinear_Metivier_2026, Bagchi_Molla_Singh_Bilinear_Grushin, Singh_Steins_Square_function_2026, Wang_Wang_Riesz_means_Htype_groups_2024}. In this subsection, we consider the bilinear analogue of the Bochner-Riesz means associated with the Grushin operator. 

For $\alpha, R>0$, the bilinear Bochner-Riesz means associated with the Grushin operator is defined by
\begin{align}
\label{Bilinear Bochner-Riesz operator definition with R}
    \mathcal{B}_R^{\alpha}(f,g)(x) &= \frac{1}{(2\pi)^{2 d_2}} \int_{\mathbb{R}^{d_2}} \int_{\mathbb{R}^{d_2}} e^{i (\lambda_1 + \lambda_2) \cdot x''} \sum_{k_1, k_2=0}^{\infty} \left(1-\frac{[k_1]|\lambda_1|+[k_2]|\lambda_2|}{R^2} \right)_{+}^{\alpha} \\
    &\nonumber \hspace{7cm} P_{k_1}^{\lambda_1}f^{\lambda_1}(x') P_{k_2}^{\lambda_2}g^{\lambda_2}(x') \,  d\lambda_1 \,  d\lambda_2 ,
\end{align}
for $f,g \in \mathcal{E}(\mathbb{R}^d)$, where $\mathcal{E}(\mathbb{R}^d) := \cup_{l \in \mathbb{N}} \mathcal{E}_l(\mathbb{R}^d)$, and each $\mathcal{E}_l(\mathbb{R}^d)$ is defined as follows
\begin{align*}
    \mathcal{E}_l(\mathbb{R}^d) = \{ f \in L^2(\mathbb{R}^d) : f^{\lambda}(x')= \sum_{|\mu|\leq l} C(\lambda, \mu) \Phi_{\mu}^{\lambda}(x'), \  \text{for a bounded function}\  C(\lambda, \mu)\\ \text{which is compactly supported in}\ \lambda\text{-variable} \}.
\end{align*}
Using spectral theorem one can easily show that $\mathcal{E}(\mathbb{R}^d)$ is dense in $L^2(\mathbb{R}^d)$ (see \cite{Bagchi_Garg_Grushin_2024}).

Here we are interested in the $L^{p_1}(\mathbb{R}^d) \times L^{p_2}(\mathbb{R}^d) \to L^p(\mathbb{R}^d)$ boundedness of $\mathcal{B}_R^{\alpha}$ with smoothness parameter possibly expressed in terms of the topological dimension $d$ of the underlying space. This type of problem has been recently considered in \cite{Bagchi_Molla_Singh_Bilinear_Grushin} by the author and his collaborators. In fact, the following boundedness result has been proved.

\begin{theorem}[{\cite[Theorem 1.2]{Bagchi_Molla_Singh_Bilinear_Grushin}}]
\label{Theorem: Bilinear Bochner-Riesz Grushin previous theorem}
Let $1\leq p_1, p_2 \leq \infty$ with $1/p = 1/p_1 +1/p_2$. Set $D=\max\{d_1+d_2, 2d_2\}$ and $\mathfrak{D} = \min\{D, d_1+d_2+1\}$. Then $\mathcal{B}_R^{\alpha}$ is bounded from $L^{p_1}(\mathbb{R}^d) \times L^{p_2}(\mathbb{R}^d)$ to $L^{p}(\mathbb{R}^d)$ provided that $p_1, p_2, p$ and $\alpha> \alpha(p_1, p_2)$ satisfy one of the following conditions:
\begin{enumerate}[label={\rm(\arabic*)}]
    \item (Region I) $2 \leq p_1, p_2 < \infty$, $1\leq p \leq 2$ and $\alpha(p_1, p_2)= (d-1)(1-\frac{1}{p})$.
    \item (Region II) $2 \leq p_1, p_2, p < \infty$ and $\alpha(p_1, p_2)= \frac{d-1}{2} + d(\frac{1}{2}-\frac{1}{p})$.
    \item (Region III) $2 \leq p_2 \leq \infty$, $1\leq p_1, p \leq 2$ and $\alpha(p_1, p_2)= Q(\frac{1}{p_1}-\frac{1}{2})+(d-1)(1-\frac{1}{p})$.
    \item (Region III) $2 \leq p_1 \leq \infty$, $1\leq p_2, p \leq 2$ and $\alpha(p_1, p_2)= Q(\frac{1}{p_2}-\frac{1}{2})+(d-1)(1-\frac{1}{p})$.
    \item (Region IV) $1\leq p_1 \leq 2 \leq p_2 \leq \infty$, $0<p\leq 1$ and $\alpha(p_1, p_2)= \mathfrak{D}(\frac{1}{p}-1)+Q(\frac{1}{2}-\frac{1}{p_2})$.
    \item (Region IV) $1\leq p_2 \leq 2 \leq p_1 \leq \infty$, $0<p \leq 1$ and $\alpha(p_1, p_2)= \mathfrak{D}(\frac{1}{p}-1)+Q(\frac{1}{2}-\frac{1}{p_1})$.
    \item (Region V) $1\leq p_1, p_2 \leq 2$ and $\alpha(p_1, p_2)= \mathfrak{D}(\frac{1}{p}-1)$.
\end{enumerate}
\end{theorem}

\begin{figure}[!ht]
\begin{centering}
\definecolor{qqqqff}{rgb}{0,0,1}
\begin{tikzpicture}[line cap=round,line join=round,x=0.8cm,y=0.8cm]
%\clip(-8.08,-9.17) rectangle (25.07,9.24);
\draw (6,6)-- (0,6);
\draw (6,0)-- (6,6);
\draw (0,3)-- (6,3);
\draw [->] (0,0) -- (8,0);
\draw [->] (0,0) -- (0,7.5);
\draw (3,6)-- (3,3);
\draw (0,6)-- (6,0);
\draw (3,3)-- (3,0);
\draw (0,3)-- (3,0);
%\draw (0,0)-- (3,3);
\begin{scriptsize}
\fill [color=qqqqff] (0,0) circle (1.5pt);
\draw[color=qqqqff] (1,-.5) node {$\alpha>d-\frac{1}{2}$};
\fill [color=qqqqff] (0,6) circle (1.5pt);
\draw[color=qqqqff] (0.8,6.5) node {$\alpha > \frac{Q}{2}$};
\fill [color=qqqqff] (6,6) circle (1.5pt);
\draw[color=qqqqff] (6.19,6.5) node {$\alpha>\mathfrak{D}$};
\fill [color=qqqqff] (6,0) circle (1.5pt);
\draw[color=qqqqff] (6.9,0.4) node {$\alpha>\frac{Q}{2}$};
\fill [color=qqqqff] (3,0) circle (1.5pt);
\draw[color=qqqqff] (4.2,-0.5) node {$\alpha>\frac{d-1}{2}$};
\fill [color=qqqqff] (3,6) circle (1.5pt);
\draw[color=qqqqff] (3.3,6.5) node {$\alpha>\frac{\mathfrak{D}}{2}$};
\fill [color=qqqqff] (0,3) circle (1.5pt);
\draw[color=qqqqff] (-1,3.7) node {$\alpha>\frac{d-1}{2}$};
\fill [color=qqqqff] (3,3) circle (1.5pt);
\draw[color=qqqqff] (3.7,3.33) node {$\alpha>0$};
\fill [color=qqqqff] (6,3) circle (1.5pt);
\draw[color=qqqqff] (7,2.8) node {$\alpha>\frac{\mathfrak{D}}{2}$};
\fill [color=qqqqff] (6,-0.5) circle (0pt);
\draw[color=qqqqff] (6.0,-0.38) node {$1$};
\fill [color=qqqqff] (3,-0.5) circle (0pt);
\draw[color=qqqqff] (2.9,-0.48) node {$\frac{1}{2}$};
\fill [color=qqqqff] (-0.25,-0.42) circle (0pt);
\draw[color=qqqqff] (-0.25,-0.28) node {$O$};
\fill [color=qqqqff] (-0.5,3) circle (0pt);
\draw[color=qqqqff] (-0.38,3.0) node {$\frac{1}{2}$};
\fill [color=qqqqff] (-0.5,6) circle (0pt);
\draw[color=qqqqff] (-0.38,6.0) node {$1$};
\fill [color=qqqqff] (8.5,-0.5) circle (0pt);
\draw[color=qqqqff] (8.5,-0.16) node {$\frac{1}{p_1}$};
\fill [color=qqqqff] (-0.5,8.5) circle (0pt);
\draw[color=qqqqff] (-0.58,7.5) node {$\frac{1}{p_2}$};
\draw[color=qqqqff] (2.3,2.1) node {$I$};
\draw[color=qqqqff] (1.0,1.0) node {$II$};
\draw[color=qqqqff] (4.1,1.0) node {$III$};
\draw[color=qqqqff] (1.0,4.1) node {$III$};
\draw[color=qqqqff] (4.7,2.1) node {$IV$};
\draw[color=qqqqff] (2.3,4.7) node {$IV$};
\draw[color=qqqqff] (4.7,4.7) node {$V$};
\end{scriptsize}
\end{tikzpicture}
        \caption{Here $O=(0,0)$, and $\alpha>\alpha(p_1, p_2)$ represents that $\mathcal{B}_R^{\alpha}$ is bounded from $L^{p_1}(\mathbb{R}^d) \times L^{p_2}(\mathbb{R}^d) \to L^p(\mathbb{R}^d)$ for all $\alpha>\alpha(p_1, p_2)$ (see Theorem \ref{Theorem: Bilinear Bochner-Riesz Grushin previous theorem}).}
        \label{Figure: Grushin picture}
\end{centering}        
\end{figure}
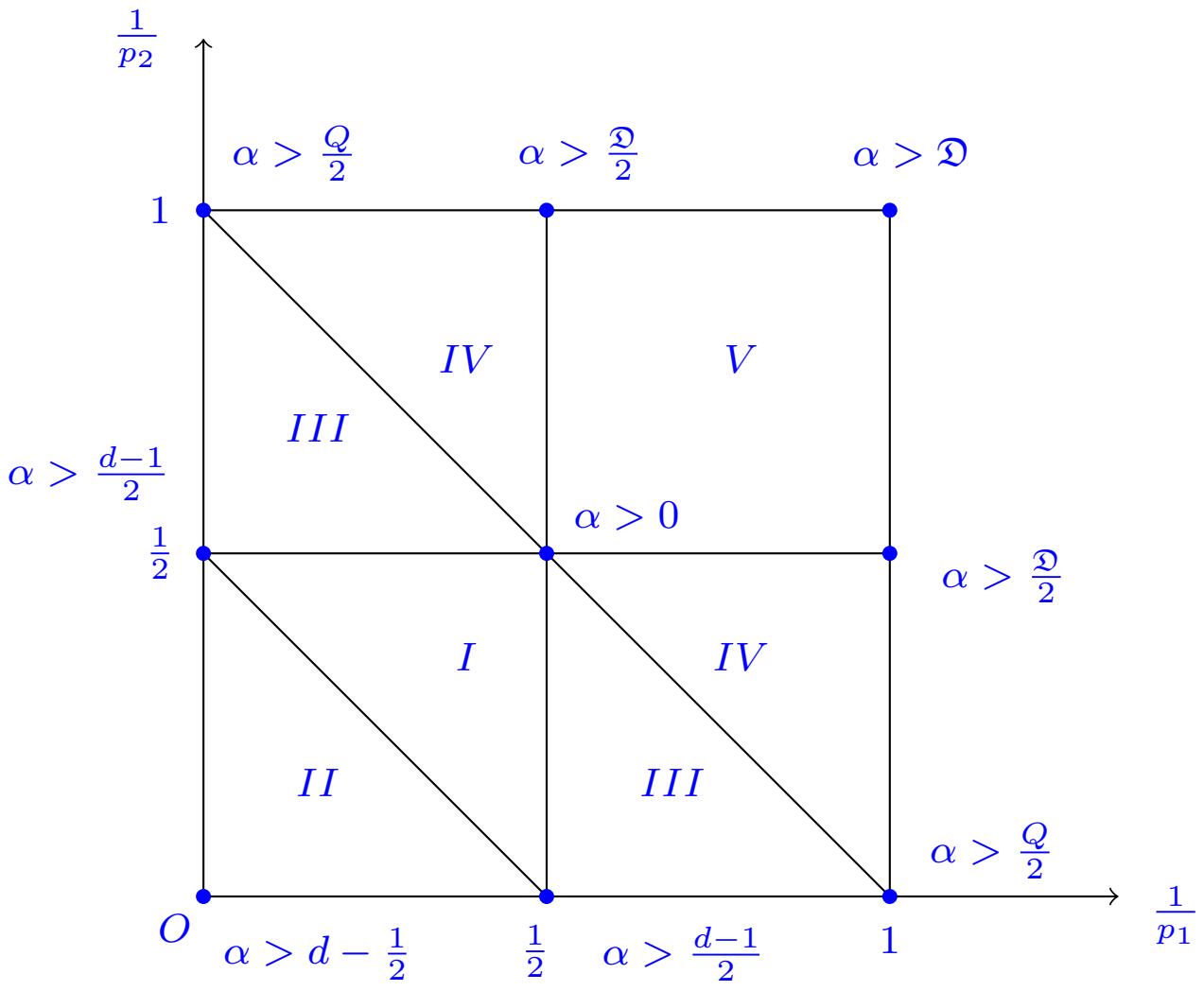

In this paper, we show that the above Theorem \ref{Theorem: Bilinear Bochner-Riesz Grushin previous theorem} can be improved further when $2 \leq p_1, p_2 <\infty$, that is, in the region $I$ and $II$. In \cite{Bagchi_Molla_Singh_Bilinear_Grushin}, the above theorem for the range $2 \leq p_1, p_2 \leq \infty$ was obtained using bilinear real interpolation between the points $(p_1, p_2, p)=(2,2,1)$, $(2, \infty, 2)$, $(\infty, 2, 2)$ and $(\infty, \infty, \infty)$. And the proof of the bilinear Bochner-Riesz means at this particular points was obtain using ``\emph{linear and bilinear weighted Plancherel estimates}". However here using the ``\emph{restriction type estimates}" (Proposition \ref{Proposition: Restriction Estimate}) we are able to further lower the range of the smoothness parameter $\alpha$ in the range $2 \leq p_1, p_2 <\infty$. Before we state our main result, let us define some notation first.

For $\Upsilon>0$, $m \in \mathbb{N}$, define 
\begin{align}
\label{Bilinear smoothness index}
\alpha_{*}(p_1, p_2, m, \Upsilon) =
    \left\{ \begin{array}{ll}
        \medskip
        \alpha_m(p_1) + \alpha_m(p_2) , & \quad \Upsilon \leq p_1, p_2 \leq \infty \hspace{1.6cm} [\text{Region}\  R_1(p_s)] \\ 
        \medskip
        \frac{2-2 p_1^{-1}-2 p_2^{-1}}{1-2 \Upsilon^{-1}}\alpha_m(\Upsilon) , & \quad 2\leq p_1, p_2 \leq \Upsilon \hspace{1.8cm} [\text{Region}\  R_2(p_s)] \\
        \medskip
        \alpha_m(p_2) + \alpha_m(\Upsilon) \frac{1-2 p_1^{-1}}{1-2 \Upsilon^{-1}} , & \quad 2 \leq p_1 < \Upsilon \leq p_2 \leq \infty \hspace{0.55cm} [\text{Region}\  R_3(p_s)] \\
        \medskip
        \alpha_m(p_1) + \alpha_m(\Upsilon) \frac{1-2 p_2^{-1}}{1-2 \Upsilon^{-1}} , & \quad 2 \leq p_2 < \Upsilon \leq p_1 \leq \infty \hspace{0.55cm} [\text{Region}\  R_3(p_s)].
    \end{array} \right.
\end{align}

The following is our main result regarding the $L^{p_1}(\mathbb{R}^d) \times L^{p_2}(\mathbb{R}^d) \to L^p(\mathbb{R}^d)$ boundedness of the bilinear Bochner-Riesz means $\mathcal{B}_R^{\alpha}$.

\begin{theorem}
\label{Theorem: Bochner-Riesz main theorem Grushin}
Let $2 \leq p_1, p_2 < \infty$ with $1/p=1/p_1 +1/p_2$. Then $\mathcal{B}_R^{\alpha}$ is bounded from $L^{p_1}(\mathbb{R}^d) \times L^{p_2}(\mathbb{R}^d)$ to $L^{p}(\mathbb{R}^d)$ whenever $\alpha> \alpha_*(p_1, p_2, d, \mathfrak{p}_{d_1, d_2}')$.
\end{theorem}

\begin{figure}[!ht]
\begin{centering}
\definecolor{qqqqff}{rgb}{0,0,1}
\begin{tikzpicture}[line cap=round,line join=round,x=0.7cm,y=0.7cm]
%\clip(-8.08,-9.17) rectangle (25.07,9.24);
 \fill[color=black,fill=black,fill opacity=0.3] (0,4.5) -- (4.5,4.5) -- (4.5,0) -- (0,0) -- cycle;
 \fill[color=red,fill=red,fill opacity=0.3] (0,6) -- (4.5,6) -- (4.5,4.5) -- (0,4.5) -- cycle;
 \fill[color=red,fill=red,fill opacity=0.3] (6,0) -- (6,4.5) -- (4.5,4.5) -- (4.5,0) -- cycle;
 \fill[color=brown,fill=brown,fill opacity=0.5] (6,6) -- (6,4.5) -- (4.5,4.5) -- (4.5,6) -- cycle;
\draw (6,6)-- (0,6);
\draw (6,0)-- (6,6);
\draw (0,4.5)-- (6,4.5);
\draw (4.5,0)-- (4.5,6);
\draw [->] (6,0) -- (8,0);
\draw [->] (0,6) -- (0,7.5);
\draw [dashed](0,0)-- (6,0);
\draw [dashed](0,0)-- (0,6);
\begin{scriptsize}
\draw [] (0,0) circle (1.5pt);
\draw[color=qqqqff] (-1.3,0.3) node {$\alpha>d-1$};
\draw [] (0,6) circle (1.5pt);
\draw[color=qqqqff] (3.45,0.5) node {$\alpha > \alpha_d(\mathfrak{p}_{d_1, d_2}')+\alpha_d(\infty)$};
\draw[color=qqqqff] (-0.4,3.7) node {$\alpha > \alpha_d(\mathfrak{p}_{d_1, d_2}')+\alpha_d(\infty)$};
\fill [color=qqqqff] (6,6) circle (1.5pt);
\draw[color=qqqqff] (6.7,6.3) node {$\alpha>0$};
\draw [] (6,0) circle (1.5pt);
\draw[color=qqqqff] (7.5,4.5) node {$\alpha>\alpha_d(\mathfrak{p}_{d_1, d_2}')$};
\draw [] (4.5,0) circle (1.5pt);
\draw[color=qqqqff] (7,0.5) node {$\alpha>\frac{d-1}{2}$};
\fill [color=qqqqff] (4.5,6) circle (1.5pt);
\draw[color=qqqqff] (4,6.5) node {$\alpha>\alpha_d(\mathfrak{p}_{d_1, d_2}')$};
\draw [] (0,4.5) circle (1.5pt);
\draw[color=qqqqff] (-1.5,5.9) node {$\alpha>\frac{d-1}{2}$};
\fill [color=qqqqff] (4.5,4.5) circle (1.5pt);
\draw[color=qqqqff] (4.1,4) node {$\alpha>2\alpha_d(\mathfrak{p}_{d_1, d_2}')$};
\fill [color=qqqqff] (6,4.5) circle (1.5pt);
\fill [color=qqqqff] (6,-0.5) circle (0pt);
\draw[color=qqqqff] (6.0,-0.5) node {$\frac{1}{2}$};
\fill [color=qqqqff] (3,-0.5) circle (0pt);
\draw[color=qqqqff] (4.5,-0.5) node {$\frac{1}{\mathfrak{p}_{d_1, d_2}'}$};
\fill [color=qqqqff] (-0.25,-0.42) circle (0pt);
\draw[color=qqqqff] (-0.25,-0.5) node {$(0,0)$};
\fill [color=qqqqff] (-0.5,3) circle (0pt);
\draw[color=qqqqff] (-0.7,4.5) node {$\frac{1}{\mathfrak{p}_{d_1, d_2}'}$};
\fill [color=qqqqff] (-0.5,6) circle (0pt);
\draw[color=qqqqff] (-0.38,6.0) node {$\frac{1}{2}$};
\fill [color=qqqqff] (8.5,-0.5) circle (0pt);
\draw[color=qqqqff] (8.5,-0.16) node {$\frac{1}{p_1}$};
\fill [color=qqqqff] (-0.5,8.5) circle (0pt);
\draw[color=qqqqff] (-0.58,7.5) node {$\frac{1}{p_2}$};
\draw[color=qqqqff] (2.3,2.1) node {$R_1(\mathfrak{p}_{d_1, d_2}')$};
\draw[color=qqqqff] (5.25,2.1) node {\rotatebox[]{-85}{$R_3(\mathfrak{p}_{d_1, d_2}')$}};
\draw[color=qqqqff] (2.3,5.25) node {$R_3(\mathfrak{p}_{d_1, d_2}')$};
\draw[color=qqqqff] (5.25,5.25) node {\rotatebox[]{50}{$R_2(\mathfrak{p}_{d_1, d_2}')$}};
\end{scriptsize}
\end{tikzpicture}
\begin{tikzpicture}[line cap=round,line join=round,x=0.7cm,y=0.7cm]
\fill[color=black,fill=black,fill opacity=0.3] (0,7) -- (5,7) -- (5,0) -- (2.5,2.5) -- (0,6) -- cycle;
\fill[color=green,fill=green,fill opacity=0.3] (0,6) -- (2.5,2.5) -- (5,0) -- (3.5,0.8) -- (0,5) -- cycle;
\draw [dashed](0,6)-- (2.5,2.5);
\draw [dashed](2.5,2.5)-- (5,0);
\draw [dashed](0,5)-- (3.5,0.8);
\draw [dashed](3.5,0.8)-- (5,0);
\draw [->] (0,0) -- (6,0);
\draw [->] (0,0) -- (0,7.5);
\draw [dashed](5,0)-- (5,7);
\draw [dashed](0,7)-- (5,7);
\begin{scriptsize}
\fill [color=qqqqff] (0,0) circle (1.5pt);
\fill [color=qqqqff] (0,6) circle (1.5pt);
\fill [color=qqqqff] (5,0) circle (1.5pt);
\fill [color=qqqqff] (2.5,0) circle (1.5pt);
\fill [color=qqqqff] (0,2.5) circle (1.5pt);
\draw [] (0,5) circle (1.5pt);
\fill [color=qqqqff] (3.5,0.8) circle (1.5pt);
\fill [color=qqqqff] (2.5,2.5) circle (1.5pt);
\fill [color=qqqqff] (0,0.8) circle (1.5pt);
\fill [color=qqqqff] (3.5,0) circle (1.5pt);
\draw[color=qqqqff] (-0.8,6) node {$d-\frac{1}{2}$};
\draw[color=qqqqff] (-0.8,5) node {$d-1$};
\draw[color=qqqqff] (-0.7,2.5) node {$\frac{d-1}{2}$};
\draw[color=qqqqff] (-1.2,0.8) node {$2\alpha_d(\mathfrak{p}_{d_1, d_2}')$};
\draw[color=qqqqff] (5.0,-0.5) node {$\frac{1}{2}$};
\draw[color=qqqqff] (2.5,-0.5) node {$\frac{1}{4}$};
\draw[color=qqqqff] (3.5,-0.5) node {$\frac{1}{\mathfrak{p}_{d_1, d_2}'}$};
\draw[color=qqqqff] (-0.25,-0.5) node {$(0,0)$};
\draw[color=qqqqff] (6.5,-0.16) node {$\frac{1}{p_0}$};
\draw[color=qqqqff] (-0.58,7.5) node {$\alpha$};
\end{scriptsize}
\end{tikzpicture}
        \caption{Left hand side picture represents that $\mathcal{B}_R^{\alpha}$ is bounded on $L^{p_1}(\mathbb{R}^d) \times L^{p_2}(\mathbb{R}^d) \to L^p(\mathbb{R}^d)$ for $\alpha>\alpha_*(p_1, p_2, d, \mathfrak{p}_{d_1, d_2}')$ (see Theorem \ref{Theorem: Bochner-Riesz main theorem Grushin}). Right hand side picture tells about the boundedness of $\mathcal{B}_R^{\alpha}$ on $L^{p_0}(\mathbb{R}^d) \times L^{p_0}(\mathbb{R}^d) \to L^{p_0/2}(\mathbb{R}^d)$. Black region denotes the previously known result (see Theorem \ref{Theorem: Bilinear Bochner-Riesz Grushin previous theorem}), while green region denote the extended range proved in Theorem \ref{Theorem: Bochner-Riesz main theorem Grushin}.}
        \label{Figure: New Metivier picture}
\end{centering}        
\end{figure}
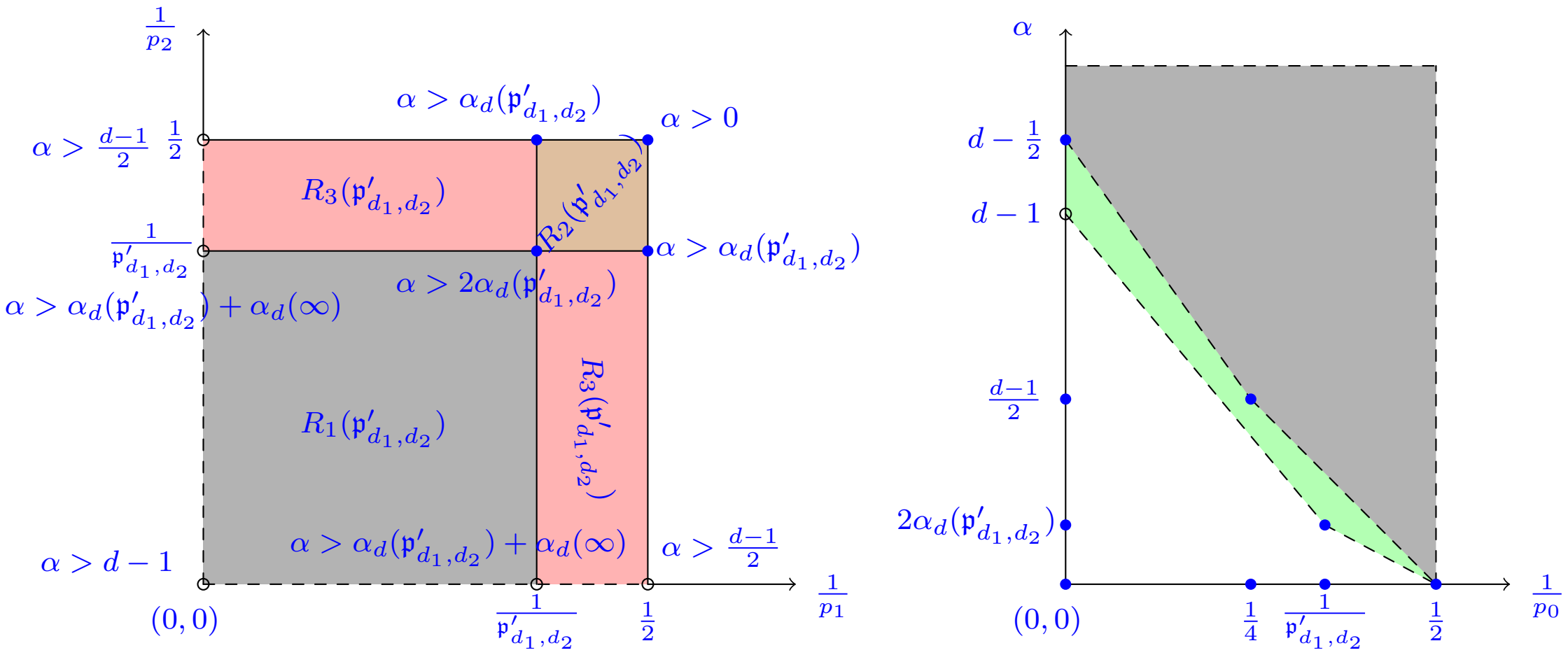

\subsection{Applications}
In the following we provide some of the applications of $L^p$-boundedness of the Bochner-Riesz square functions associated with the Grushin operator.

\subsubsection{\textbf{Spherical type maximal functions associated with the Grushin operator:}}
On $\mathbb{R}^n$, consider the generalized spherical mean operator given by
\begin{align*}
    \widehat{A_t^{\beta} f}(\xi) &= m_{\beta}(t |\xi|) \widehat{f}(\xi) ,
\end{align*}
where for $\beta \in \mathbb{R}$,
\begin{align*}
    m_{n, \beta}(s) &= 2^{\beta+n/2-1} \Gamma(\beta+n/2) \frac{J_{\beta+n/2-1}(s)}{s^{\beta+n/2-1}}, \qquad s>0 ,
\end{align*}
and $J_{\nu}$ denotes the Bessel function of the first kind of order $\nu$. Since Bessel functions $J_{\nu}$ are even defined for complex values of $\nu$, for $t>0$, the above operator $A_t^{\beta}$ can be extended meromorphically to all complex numbers $\beta$ with poles at $\beta=n/2$, $n/2-1$, $n/2-2$, $\ldots$. When $\beta>0$, the operator $A_t^{\beta}$ can be written as
\begin{align*}
    A_t^{\beta}f(x) &= \frac{\Gamma(\beta+n/2)}{\pi^{n/2} \Gamma(\beta)} \int_{|y|<1} (1-|y|^2)^{\beta-1} f(x-ty) \, dy .
\end{align*}
Associated to $A_t^{\beta}$, consider the generalized spherical maximal operator on $\mathbb{R}^n$ given by
\begin{align*}
    \mathcal{M}^{\beta}f(x) &= \sup_{t>0} |A_t^{\beta}f(x)| .
\end{align*}
For $\beta=0$, in the distribution sense one recover the Stein's spherical maximal function
\begin{align*}
    \mathcal{M}_{\mathrm{sph}}f(x) &= \sup_{t>0} |A_t f(x)| ,
\end{align*}
where $A_t$ denotes the standard spherical means given by
\begin{align*}
    A_t f(x) &:= A_t^{0}f(x) = \int_{S^{n-1}} f(x-t \omega) \, d\sigma(\omega) ,
\end{align*}
where $\sigma$ denotes the standard normalized surface measure on $S^{n-1}$.

The study of $L^p$-boundedness of $\mathcal{M}^{\beta}$ was initiated in the work of Stein \cite{Stein_Spherical_Means_1976} and subsequently developed by various other mathematicians, see \cite{Bourgain_Averages_in_Plane_1986, Mockenhoupt_Seeger_Sogge_Circular_Maximal_1992, Miao_Yang_Zheng_Maximal_2017}. In fact, Stein proved the following result.

\begin{theorem}[{\cite[Theorem 2]{Stein_Spherical_Means_1976}}]
\label{Theorem: Stein spherical maximal function}
The following estimate hold
\begin{align*}
    \|\mathcal{M}^{\beta}f\|_{L^p(\mathbb{R}^n)} &\leq C \|f\|_{L^p(\mathbb{R}^n)} ,
\end{align*}
whenever
\begin{enumerate}[label={\rm(\arabic*)}]
    \item $\beta>1-n+\frac{n}{p}$ and $1<p\leq 2$.
    \item $\beta>\frac{2-n}{p}$ and $2 \leq p \leq \infty$.
\end{enumerate}
    Consequently, for $n \geq 3$, the Stein's spherical maximal function $\mathcal{M}_{\mathrm{sph}}$ is bounded on $L^p(\mathbb{R}^n)$ whenever $\frac{n}{n-1}<p \leq \infty$. Moreover, the result is also sharp.
\end{theorem}

\medskip
Analogous to the Euclidean settings, we define the generalized spherical type means associated with the Grushin operator by
\begin{align*}
    A_t^{\beta}(\mathcal{L})f(x) &= m_{d, \beta}(t \sqrt{\mathcal{L}})f(x) ,
\end{align*}
where $d=d_1 + d_2$ and,
\begin{align}
\label{Definition of m d beta}
    m_{d, \beta}(s) &= 2^{\beta+d/2-1} \Gamma(\beta+d/2) \frac{J_{\beta+d/2-1}(s)}{s^{\beta+d/2-1}}, \qquad s>0 ,
\end{align}
Corresponding to this generalized spherical type means the generalized spherical type maximal functions associated with the Grushin operator on $\mathbb{R}^d$ is defined by
\begin{align*}
    \mathcal{M}^{\beta}(\mathcal{L})f(x) &= \sup_{t>0} |A_t^{\beta}(\mathcal{L})f(x)| .
\end{align*}
We also define the square function corresponding to the generalized spherical type means associated with the Grushin operator by
\begin{align*}
     \mathcal{G}^{\beta}(\mathcal{L}) f(x) &= \left(\int_0^{\infty} \left|\frac{\partial}{\partial t} A_t^{\beta}(\mathcal{L})f(x) \right|^2 t \, dt \right)^{1/2} .
\end{align*}

We have the following result, which provides pointwise equivalence between square function of the Bochner-Riesz means and generalized spherical type means associated with the Grushin operator.

\begin{theorem}
\label{Theorem: Boundedness of spherical maximal function Grushin}
Let $\alpha>0$ and $\beta=\alpha-d/2+1$. Then, for $f \in \mathcal{S}(\mathbb R^d)$,
\begin{align*}
    \mathcal{G}^{\beta}(\mathcal{L}) f(x) &\sim \mathfrak{S}^{\alpha}(\mathcal{L}) f(x), \qquad x\in\mathbb R^d.
\end{align*}
More precisely, there exist constants $C_1 , C_2>0$, such that
\begin{align*}
    C_1 \, \mathfrak{S}^{\alpha}(\mathcal{L}) f(x) &\leq \mathcal{G}^{\beta} (\mathcal{L})f(x) \leq C_2 \, \mathfrak{S}^{\alpha}(\mathcal{L}) f(x) ,
\end{align*}
for every $x \in \mathbb R^d$.
    
\end{theorem}

Let us remark that, our result can be seen as an analogue of the Euclidean result obtained by Sunouchi (in one dimension) \cite{Sunouchi_Littlewood_Paley_Marcinkiewicz_1984} and by Kaneko-Sunouchi (in higher dimension) \cite{Kaneko_Sunouchi_Littlewood_Higher_dim_1985}. Consequently, in view of the above Theorem \ref{Theorem: Boundedness of spherical maximal function Grushin} and Theorem \ref{Theorem: Stein square function Grushin}, one can also deduce the $L^p(\mathbb{R}^d)$-boundedness of $\mathcal{G}^{\beta}(\mathcal{L})$. 

Analogous to Theorem \ref{Theorem: Stein spherical maximal function}, we also obtain the following $L^p$-boundedness result of the maximal function associated with the generalized spherical type means of the Grushin operator.

\begin{theorem}
\label{Theorem: Maximal spherical means Grushin}
Let $1<p<\infty$ and $\sigma \geq 0$. Then the following estimate holds
\begin{align*}
    \|\mathcal{M}^{\sigma}(\mathcal{L})f\|_{L^p(\mathbb{R}^d)} &\leq C \|f\|_{L^p(\mathbb{R}^d)} ,
\end{align*}
whenever
\begin{enumerate}[label={\rm(\arabic*)}]
    \item $\sigma >\alpha_d(p)-\frac{d}{2}+1$ and $\mathfrak{p}_{d_1, d_2}' \leq p <\infty$.
    \item $\sigma > \frac{\frac{1}{2}-\frac{1}{p}}{\frac{1}{2}-\frac{1}{\mathfrak{p}_{d_1, d_2}'}} \alpha_d(\mathfrak{p}_{d_1, d_2}')-\frac{d}{2}+1$ and $2< p<\mathfrak{p}_{d_1, d_2}'$.
    \item $\sigma >1-d+\frac{d}{p}$ and $1<p\leq 2$.
\end{enumerate}
\end{theorem}

\begin{remark}
Let us make few remarks.
\begin{enumerate}[label={\rm(\alph*)}]
    \item As a consequence of the above Theorem \ref{Theorem: Maximal spherical means Grushin}, for $f \in L^p(\mathbb{R}^d)$, one can also obtain the pointwise almost everywhere convergence of $A_t^{\sigma}(\mathcal{L})f$ as $t \to 0$.
    \item Let $d_1 \geq 3$ and $d_2 \geq 2$. In the above theorem, the three conditions can also be written as
    \begin{enumerate}[label={\rm(\arabic*)}]
    \item $\frac{d}{d-1+\sigma}<p<\frac{2d}{1-2\sigma}$ and $0\leq \sigma < \frac{1}{2}$.
    \item $\frac{d}{d-1+\sigma}<p< \infty$ and $\frac{1}{2}\leq \sigma<1$.
    \item $1<p<\infty$ and $\sigma \geq 1$.
\end{enumerate}
    \item When $\sigma=0$, we only get the $L^p$-boundedness of $\mathcal{M}^{0}(\mathcal{L})$ for the range $\frac{d}{d-1}<p<2d$.
\end{enumerate}
    
\end{remark}

\subsubsection{\textbf{Local smoothing estimates for the fractional Schr\"odinger operator associated with the Grushin operator:}}

For $a>0$, consider the fractional Schr\"odinger operator associated with the Grushin operator by
\begin{align*}
    i \partial_t u(x,t) + \mathcal{L}^{a/2} u(x,t) &= 0 \quad \text{with} \quad u(x,0) = f(x) .
\end{align*}
Consequently, the solution $u : \mathbb{R}^d \times \mathbb{R} \to \mathbb{C}$ of the above equation can be written as
\begin{align*}
    u(x,t) &= e^{i t \mathcal{L}^{a/2}}f(x) .
\end{align*}
In case of $a=1$ and $a=2$, the above operator $e^{i t \mathcal{L}^{a/2}}$ corresponds to the Schr\"odinger and wave operator associated with the Grushin operator.

For $\beta \geq 0$, let $L^p_{\beta}(\mathbb{R}^d)$ denote the inhomogeneous Sobolev space associated with $\mathcal{L}$, with the corresponding norm given by
\begin{align*}
    \|f\|_{L^p_{\beta}(\mathbb{R}^d)} &= \|(I+\mathcal{L})^{\beta/2}f\|_{L^p(\mathbb{R}^d)} .
\end{align*}

Then we have the following $L^p(\mathbb{R}^d ; L^q(I))$ mixed norm estimate for the fractional Schr\"odinger operator for $\mathcal{L}$.
\begin{theorem}
\label{Theorem: Local smoothing in Grushin setup}
Let $\mathfrak{p}_{d_1, d_2}' \leq p<\infty$, $a \in (0, \infty)$, $I$ be a compact interval and $2 \leq q \leq \infty$. Then
\begin{align*}
    \left\|\left( \int_I |e^{i t \mathcal{L}^{a/2}} f|^q \, dt \right)^{1/q} \right\|_{L^p(\mathbb{R}^d)} &\leq C \|f\|_{L^p_{\alpha}(\mathbb{R}^d)} \quad \text{whenever} \quad \alpha>a \left[d \left(\frac{1}{2}-\frac{1}{p} \right)-\frac{1}{q} \right] .
\end{align*}
    
\end{theorem}

Note when $p=q$, the above result provides the local smoothing estimate for the fractional Schr\"odinger operator in Grushin setup. Moreover, for $a=1$, this corresponds to the local smoothing estimate for the wave operator associated with the Grushin operator. In the Euclidean setup, analogous result was also very well studied, see \cite[Corollary 1.5]{Gan_Oh_Wu_New_Bound_higher_dimension_2025}, \cite[Theorem 6.1]{Lee_Roger_Seeger_Improved_Stein_Square_Function_2012}.

\medskip
\noindent \textbf{Plan of the paper:}
In Section \ref{Section: Preliminaries} we discuss various properties of Carnot-Carath\'eodory distance, sub-Riemannian balls, maximal functions, Littlewood-Paly inequality and bilinear spectral multipliers. We also discuss $L^1$, $L^2$, $L^{\infty}$-kernel estimates and restriction type estimates for the Grushin operators. In Section \ref{Section: Square function estimate} we study $L^p$-boundedness of various square functions: local global and discrete square function with localized frequency, this will play crucial role in proving our main results. Section \ref{Section: Maximal and square function} is devoted to the proof of Theorem \ref{Theorem: Maximal Bochner-Riesz Grushin} and \ref{Theorem: Stein square function Grushin}. While in Section \ref{Section: Bilinear Bochner-Riesz means} we focus on proving Theorem \ref{Theorem: Bochner-Riesz main theorem Grushin}. As an application of $L^p$-boundedness of square function estimates, in Section \ref{Section: Applications} we prove Theorem \ref{Theorem: Stein square function Grushin}, \ref{Theorem: Stein spherical maximal function} and \ref{Theorem: Local smoothing in Grushin setup}. Finally, in Appendix \ref{Appendix} we show how to prove global square function estimate from the corresponding local one.

\medskip
\noindent \textbf{Notations:}
Throughout the paper we uses standard notation. Denote $\mathbb{N}_0 =\mathbb{N} \cup \{0\}$. We always use the notation $C$ to denote same positive constants that are independent of the main parameters involved but whose values may change from line to line. We write $A \lesssim B$ if there is a universal constant $C>0$ such that $A \leq C B$ and $A \sim B$ if $A \lesssim B$
and $B\lesssim A$. Whenever the implicit constant depends on $\epsilon$, we write $A \lesssim_{\epsilon} B$. For $R>0$ and any function $F$ on $\mathbb{R}$, define $\delta_R F(\eta)=F(R\eta)$. For any measurable set $E \subseteq \mathbb{R}^n$, we write $\chi_E$ to denote the characteristic function over the set $E$. $\mathcal{S}(\mathbb{R}^d)$ and $C_c^{\infty}(\mathbb{R}^d)$ denote the space of Schwarts class and compactly supported smooth functions on $\mathbb{R}^d$.

\section{Preliminaries and Kernel estimates}
\label{Section: Preliminaries}
In this section we first collect some preliminary details on Grushin operator, Carnot-Carath\'eodory distance, sub-Riemannian balls, weight function and maximal functions. Moreover, we also discuss $L^1$, $L^2$ and pointwise kernel estimates as well as restriction type estimates for the Grushin operator.

For any point $x=(x', x'') \in \mathbb{R}^{d_1} \times \mathbb{R}^{d_2}$, we write $x_k'$ and $x_j''$ to denote the $k$th and $j$th component of $x'$ and $x''$ respectively, where $k \in \{1, \ldots, d_1\}$ and $j \in \{1, \ldots, d_2\}$. Recall that, the Grushin operator is defined by
\begin{align*}
    \mathcal{L} &= -\Delta_{x'} - |x'|^2 \Delta_{x''} .
\end{align*}

For $\mu \in \mathbb{N}_0^{d_1}$, the $\mu$-th Hermite function on $\mathbb{R}^{d_1}$ is given by $ \Phi_{\mu}(x') := \prod_{j=1}^{d_1} h_{\mu_j}(x'_j)$, where $h_l$ are the one dimensional $l$-th Hermite functions for $l \in \mathbb{N}_0$. It is known that Hermite functions are eigenfunctions of the Hermite operator $H=-\Delta+|x|^2$ on $\mathbb{R}^{d_1}$ with the corresponding eigenvalue $(2|\mu|+d_1)$. For $\lambda \neq 0$, the scaled Hermite functions on $\mathbb{R}^{d_1}$ are defined by $\Phi_{\mu}^{\lambda}(x') := |\lambda|^{d_1/4} \Phi_{\mu}(|\lambda|^{1/2}x')$. They form an orthonormal basis of $L^2(\mathbb{R}^{d_1})$ and also known to be eigenfunctions of the scaled Hermite operator $H(\lambda):= (-\Delta_{x'} + |x'|^2 |\lambda|^2)$, that is, they satisfies
\begin{align}
\label{Eigen functions of scaled Hermite operator}
    H(\lambda) \Phi_{\mu}^{\lambda}(x') &= (2|\mu|+d_1)|\lambda| \Phi_{\mu}^{\lambda}(x') .
\end{align}
Recall that we have set $[k]:=(2k+d_1)$. Associated to the eigenvalue $[k]|\lambda|$, the $k$-th projection of $L^2(\mathbb{R}^{d_1})$ onto the eigenspace is given by 
\begin{align*}
    P_k^{\lambda}f(x') = \sum_{|\mu|=k} \langle f, \Phi_{\mu}^{\lambda} \rangle \Phi_{\mu}^{\lambda}(x') .
\end{align*}
Let $\mathcal{K}_{F(\mathcal{L})}(x,y)$ denote the integral kernel associated to the spectral multiplier $F(\mathcal{L})$ as defined in \eqref{Linear spectral multiplier}. Then it is given by (see \cite[Lemma 3.1]{Niedorf_Grushin_2022})
\begin{align*}
    \mathcal{K}_{F(\mathcal{L})}(x,y) &= \frac{1}{(2\pi)^{d_2}} \int_{\mathbb{R}^{d_2}} e^{i (x''-y'') \cdot \lambda} \sum_{k=0}^{\infty} F([k]|\lambda|) \sum_{|\mu|=k} \Phi_{\mu}^{\lambda}(x') \Phi_{\mu}^{\lambda}(y') \, d\lambda .
\end{align*}
Let us also set $T_j = -i \partial_{x_j''}$, and define
\begin{align*}
    T &:= (|T_1|^2 + \cdots + |T_{d_2}|^2)^{1/2} = (-\Delta_{x''})^{1/2} .
\end{align*}
It is known that $\mathcal{L}$ and $T$ commutes strongly, that is, there spectral resolutions commute, and hence they also admit a joint functional calculus, see \cite{Martini_Sikora_Grushin_2012}. Consequently, for any bounded Borel function $G : \mathbb{R} \times \mathbb{R} \to \mathbb{C}$, one can define $G(\mathcal{L}, T)$.

Let $\varrho$ denote the Carnot-Carath\'eodory distance associated with the Grushin operator $\mathcal{L}$. Then for all $x,y \in \mathbb{R}^d$,
\begin{align}
\label{Distance equivalent expression}
    \varrho(x,y) \sim |x'-y'| + \left\{ \begin{array}{ll}
       \frac{|x''-y''|}{|x'|+|y'|}  & \quad \text{if}\quad |x''-y''|^{1/2} \leq |x'|+ |y'| \\
      |x''-y''|^{1/2}   & \quad \text{if}\quad  |x''-y''|^{1/2} \geq |x'|+ |y'| .
    \end{array} \right.
\end{align}
On $\mathbb{R}^d$, we have the family of non-isotropic dilation $\{\delta_t\}_{t>0}$ given by 
\begin{align}
\label{Dilation on Grushin}
    \delta_t(x', x'') &= (tx', t^2x'') .
\end{align}
For $R>0$, the distance $\varrho$ become homogeneous with respect to the non-isotropic dilation $\delta_R$ (see \cite[Proposition 3]{Martini_Sikora_Grushin_2012}), that is, it satisfies
\begin{align}
\label{Dilation effect on distance}
    \varrho(\delta_R x, \delta_R y) &= R \, \varrho(x,y) .
\end{align}
Let $B:= B(x, R)$ denote the ball of radius $R>0$ and centered at $x \in \mathbb{R}^d$ with respect to the distance $\varrho$. Also let $|B|=|B(x, R)|$ denote the Lebesgue measure of the ball $B= B(x, R)$, then it satisfies (\cite[Proposition 3]{Martini_Sikora_Grushin_2012})
\begin{align}
\label{Ball volume}
    |B(x, R)| \sim R^{d} \max\{R, |x'|\}^{d_2} .
\end{align}
Moreover, for all $\tau \geq 0$,
\begin{align}
\label{Doubling property}
    |B(x, \tau R)| &\leq C (1+\tau)^Q |B(x,R)| .
\end{align}
Let us mention one important property of the ball $B(x, R)$, which will be used later in our paper. From \cite[Proposition 2.1 (3)]{Niedorf_Grushin_2022}, for all $(x', x'') \in \mathbb{R}^{d_1} \times \mathbb{R}^{d_2}$, there exists a constant $C>0$ such that
\begin{align}
\label{Decomposition of balls for small radius}
    B((x', x''), R) \subseteq B^{|\cdot|_{d_1}}(x', R) \times B^{|\cdot|_{d_2}}(x'', C R^2) \quad \text{whenever} \quad |x'| \leq 4R ,
\end{align}
where $B^{|\cdot|_n} := B^{|\cdot|_n}(y, R)$ denotes the ball of radius $R$ and centered at $y$ with respect to Euclidean distance of $\mathbb{R}^n$.

For $R>0$, let us introduce the following weight function $w_R : \mathbb{R}^d \times \mathbb{R}^d \to [0, \infty)$ given by
\begin{align}
\label{Definition of weight}
    w_R(x,y) = \frac{R^2 |x''-y''|}{1+R |y'|} .
\end{align}
When $R=1$, we simply write $w = w_1$.

Then we have the following integrability properties of the distance and weight function.

\begin{lemma}
\label{Lemma: distance weight integral}
    Let $R> 0$. Suppose $0\leq \gamma <d_2$ and $\beta+2\gamma> Q$. Then for all $x \in \mathbb{R}^d$, we have
    \begin{align*}
        \int_{\mathbb{R}^d} \frac{dy}{(1 + R \varrho(x, y))^{\beta} (1+w_R(x,y))^{\gamma}} &\leq C\, |B(x, R^{-1})| .
    \end{align*}
\end{lemma}

\begin{proof}
From \cite[Lemma 13]{Martini_Muller_Grushin_2014} for all $x \in \mathbb{R}^d$ with $0\leq \gamma <d_2$ and $\beta+2\gamma> Q$, we have
\begin{align*}
    |B(x, 1)|^{-1} \int_{\mathbb{R}^d} \frac{dy}{(1 + \varrho(x, y))^{\beta} (1+w(x,y))^{\gamma}} &\leq C .
\end{align*}
In particular taking $x$ to be $\delta_R x$, making the change of variable $y \mapsto \delta_R y$ and using \eqref{Dilation effect on distance}, the left hand side of the above inequality is equals to
\begin{align*}
    & |B(\delta_R x, 1)|^{-1} R^{Q} \int_{\mathbb{R}^d} \frac{dy}{(1 + \varrho(\delta_R x, \delta_R y))^{\beta} (1+w(\delta_R x, \delta_R y))^{\gamma}} \\
    &= \max\{|x'|, R^{-1}\}^{-d_2} R^{d_1+d_2} \int_{\mathbb{R}^d} \frac{dy}{(1 + R \varrho(x, y))^{\beta} (1+w_R(x, y))^{\gamma}} .
\end{align*}
Consequently, in view of \eqref{Ball volume} and from the above observation the lemma follows.
\end{proof}

\begin{lemma}[{\cite[Lemma 2.3]{Molla_Singh_Commutator_Grushin}}]
\label{Lemma: Outside distance}
Let $R,r>0$. Then for any $N>Q$ we have
\begin{align*}
    \int_{\varrho(x,y) \geq r} \frac{dy}{(1+R \varrho(x,y))^N} &\leq C R^{-N} r^{-N} |B(x, r)| .
\end{align*}
    
\end{lemma}

Now we discuss about the weighted Plancherel estimates for Grushin operator, which are almost essential for proving sharp spectral multiplier theorems, see \cite{Martini_Sikora_Grushin_2012, Martini_Muller_Grushin_2014}. But here we will use this type of estimates to prove weak type $(1,1)$ boundedness for the square function $\mathfrak{S}^{\alpha}(\mathcal{L})$ with smoothness threshold expressed in terms of the topological dimension $d$.

\begin{proposition}
\label{Prop: Weighted Plancherel using weight and distance Grushin}
Let $F: \mathbb{R} \to \mathbb{C}$ be a bounded Borel function supported in $[R/2, 2R]$. Then for all $\beta \geq 0$, all $\epsilon, R>0$, all $0\leq \gamma <d_2/2$ we have
    \begin{align*}
        \left(\int_{\mathbb{R}^d} | (1+R \, \varrho(x,y))^{\beta} (1+ w_R(x,y))^{\gamma} \mathcal{K}_{F(\sqrt{\mathcal{L}})}(x,y)|^2 \, dx \right)^{1/2} &\leq C |B(y, R^{-1})|^{-1/2} \|F(R \cdot)\|_{L^2_{\beta+\gamma+\epsilon}} .
    \end{align*}
\end{proposition}

\begin{proof}
Note that $\delta_R F$ is supported on $[1/2,2]$. Therefore applying \cite[Proposition 14]{Martini_Muller_Grushin_2014} for $0\leq \gamma <d_2/2$ and almost every $y \in \mathbb{R}^d$ we get
\begin{align*}
    |B(y, 1)|^{1/2} \left(\int_{\mathbb{R}^d} | (1+\varrho(x,y))^{\beta} (1+ w(x,y))^{\gamma} \mathcal{K}_{(\delta_R F)(\sqrt{\mathcal{L}})}(x,y)|^2 \, dx \right)^{1/2} &\leq C \|\delta_R F\|_{L^2_{\beta+\gamma+\epsilon}} .
\end{align*}
In particular, taking $y$ to be $\delta_R y$ and making change of variable $x \mapsto \delta_R x$, $\lambda \mapsto \lambda R^{-2}$ and using \eqref{Dilation effect on distance}, the left hand side of the above inequality is equal to
\begin{align*}
    & |B(\delta_R y, 1)| \int_{\mathbb{R}^d} | (1+\varrho(x,\delta_R y))^{\beta} (1+ w(x,\delta_R y))^{\gamma} \mathcal{K}_{(\delta_R F)(\sqrt{\mathcal{L}})}(x, \delta_R y)|^2 \, dx \\
    &= \frac{R^Q \max\{1, R|y'|\}^{d_2}}{(2\pi)^{2 d_2}} \int_{\mathbb{R}^d} \Bigl| (1+\varrho(\delta_R x,\delta_R y))^{\beta} (1+ w(\delta_R x,\delta_R y))^{\gamma} \, \int_{\mathbb{R}^{d_2}} e^{i R^2(x'' - y'') \cdot \lambda} \\
     & \hspace{6cm} \sum_{k=0} ^{\infty} F(R\sqrt{(2k+d_1)|\lambda|}) \sum_{|\mu|= k} \Phi_{\mu} ^{\lambda} (R x') \Phi_{\mu} ^{\lambda} (R y')\, d\lambda  \Bigr|^2 \ dx \\
     &= \frac{R^{d_1-2d_2} \max\{1, R|y'|\}^{d_2}}{(2\pi)^{2 d_2}} \int_{\mathbb{R}^d} \Bigl| (1+R \varrho(x, y))^{\beta} (1+ w_R(x, y))^{\gamma} \, \int_{\mathbb{R}^{d_2}} e^{i (x'' - y'') \cdot \lambda} \\
     & \hspace{5cm} \sum_{k=0} ^{\infty} F(\sqrt{(2k+d_1)|\lambda|}) \sum_{|\mu|= k} \Phi_{\mu} ^{R^{-2}\lambda} (Rx') \Phi_{\mu}^{R^{-2}\lambda} (Ry')\, d\lambda  \Bigr|^2 \ dx \\
     &= |B(y, R^{-1})| \int_{\mathbb{R}^d} | (1+R\, \varrho(x, y))^{\beta} (1+ w_R(x, y))^{\gamma} \mathcal{K}_{F(\sqrt{\mathcal{L}})}(x, y)|^2 \, dx ,
\end{align*}
where we have used the following facts
\begin{align*}
    \max\{1, R|y'|\}^{d_2} \sim R^{d_2} \max\{R^{-1}, |y'| \}^{d_2} ,
\end{align*}
and
\begin{align*}
    \Phi_{\mu}^{R^{-2} \lambda}(R x') &= R^{-d_1/2} \Phi_{\mu}(R^{-1} |\lambda|^{1/2} R x') = R^{-d_1/2} \Phi_{\mu}^{\lambda}(x') .
\end{align*}
    Consequently, the required estimate follows immediately.
\end{proof}

In the above proposition we are concern about about the weighted $L^2$-estimate of the kernel $\mathcal{K}_{F(\sqrt{\mathcal{L}})}(x,y)$. Sometime we also need the pointwise kernel estimates, which is given in the following proposition.

\begin{proposition}[{\cite[Proposition 2.4]{Molla_Singh_Commutator_Grushin}}]
\label{Proposition: Pointwise kernel estimate for linear kernel}
%Let $\Gamma \in \mathbb{N}^{d_1 +d_1 d_2}$. 
Let $R>0$. Suppose $F : \mathbb{R} \to \mathbb{C}$ be bounded Borel function supported in $[0,R]$. Then for all $\beta \geq 0$ and $s> \beta + 1/2$,
\begin{align*}
    \esssup_y |(1+R \varrho(x,y))^{\beta} \mathcal{K}_{F(\sqrt{\mathcal{L}})}(x,y)| &\leq C |B(x, R^{-1})|^{-1} \|F(R \cdot)\|_{L^{\infty}_{s}} \\
   \text{and} \quad \esssup_y |(1+R \varrho(x,y))^{\beta} X_x^{\Gamma} \mathcal{K}_{F(\sqrt{\mathcal{L}})}(x,y)| &\leq C R^{|\Gamma|} \,  |B(x, R^{-1})|^{-1} \|F(R \cdot)\|_{L^{\infty}_{s}} .
\end{align*}
\end{proposition}

Actually, it is possible to replace the condition $s> \beta + 1/2$ in the above proposition by $s> \beta$ by following the method of \cite[Proposition 3.4]{Molla_Singh_Commutators_Metivier}. But in this paper, the above proposition is good enough for us, since here we use the above result only for large values of $\beta$.

\begin{proposition}[{\cite[Proposition 3]{Martini_Muller_Grushin_2014}}]
\label{Proposition: L1 kernel estimate sharp}
Let $R>0$. Suppose $F : \mathbb{R} \to \mathbb{C}$ be bounded Borel function supported in $[R^2,4R^2]$. Then for all $\beta >d/2$,
\begin{align*}
    \esssup_{y \in \mathbb{R}^d} \|\mathcal{K}_{F(\mathcal{L})}(\cdot, y)\|_{L^1} &\leq C \|F(R^2 \cdot)\|_{L^2_{\beta}} .
\end{align*}
    
\end{proposition}

%\medskip
Next we shall discuss about the $(L^p, L^2)$-restriction type estimates for the Grushin operator. Actually, in this paper we also need restriction type estimates for the joint functional calculus of $\mathcal{L}$ and $T$. This estimates will paly a very crucial role later in the proof of weighted $L^2$-estimate for ``\emph{local square function with localized frequency}" (see Lemma \ref{Lemma: Weighted L2 estimate for square function}). In case of Grushin operator for $p>1$, the $L^p \to L^2$ restriction type estimate for the joint functional calculus of $\mathcal{L}$ and $T$ was first proved in \cite[Theorem 3.4]{Niedorf_Grushin_2022} (this result also include $p=1$), while the case $p=1$ actually follows from weighted Plancherel estimates of Martini and M\"uller, see \cite[Lemma 11]{Martini_Muller_Grushin_2014}.

\medskip
Let $\Theta \in C_c^{\infty}(\mathbb{R})$ an even function supported in $[R^2/2, 2R^2]$ for $R>0$, such that it satisfies 
\begin{align}
\label{Definition: Cutoff function theta preli}
    \sum_{M \in \mathbb{Z}} \Theta_{M}(\tau) =1 , \quad \text{where} \quad \Theta_{M}(\tau) = \Theta(2^{M} \tau) .
\end{align}
Also, let $F : \mathbb{R} \to \mathbb{C}$ be a bounded Borel function supported in $ [R/8, 8R]$. Then for $M \in \mathbb{Z}$, we define $F_M : \mathbb{R} \times \mathbb{R} \to \mathbb{C}$ by 
\begin{align}
\label{Introducing theta in multiplier preli}
    F_M(\kappa, \tau) = \left\{ \begin{array}{ll}
        F(\sqrt{\kappa}) \Theta( 2^{M} \tau), & \quad \kappa \geq 0 \\
        0, & \quad \text{otherwise} .
    \end{array} \right.
\end{align}

Consequently, we have the following $(L^p, L^2)$-restriction type estimate for the operator $F_M(\mathcal{L}, T)$ and $F(\sqrt{\mathcal{L}})$.

\begin{proposition}[{\cite[Proposition 2.2]{Molla_Singh_Commutator_Grushin}}]
\label{Proposition: Restriction Estimate}
Suppose $1 \leq p \leq \mathfrak{p}_{d_1, d_2}$. Let $F$ and $F_M$ be as defined above in \eqref{Introducing theta in multiplier preli}. Then
\begin{align*}
%\label{Inequality: Truncated restriction equation 1}
    \| F_M(\mathcal{L}, T) f\|_{L^2(\mathbb{R}^d)} \leq C R^{Q(1/p - 1/2) } 2^{-Md_2(1/p-1/2)} \|F(R\cdot)\|_{L^2(\mathbb{R})} \, \|f\|_{L^p(\mathbb{R}^d)} ,
\end{align*}
and
\begin{align}
\label{Lp L2 restriction estimate}
    \| F(\sqrt{\mathcal{L}}) f\|_{L^2(\mathbb{R}^d)} \leq C R^{Q(1/p - 1/2) } \|F(R\cdot)\|_{L^2(\mathbb{R})} \, \|f\|_{L^p(\mathbb{R}^d)} .
\end{align}
Moreover, for $|y'| > 4s >0 $, 
\begin{align*}
%\label{Inequality: Truncated restriction equation 3}
    \| F(\sqrt{\mathcal{L}}) \chi_{B(y,s)} f\|_{L^2(\mathbb{R}^d)} \leq C R^{d(1/p - 1/2)}  |y'|^{-d_2(1/p - 1/2)} \|F(R\cdot)\|_{L^2(\mathbb{R})}\, \|f\|_{L^p(\mathbb{R}^d)}.
\end{align*}

\end{proposition}

We also need the following version of the weighted Plancherel estimates for the operator $F_M(\mathcal{L}, T)$, with respect to the weight $|x''-y''|^N$ for large enough natural number $N$. The following proposition is essentially proved in \cite[Lemma 11]{Martini_Muller_Grushin_2014}, see also \cite[Lemma 4.4]{Niedorf_Grushin_2022}.

\begin{proposition}[{\cite[Proposition 2.3]{Molla_Singh_Commutator_Grushin}}]
\label{Proposition: Weighted Plancherel in second variable}
  Let $F$ and $F_M$ be as defined above in \eqref{Introducing theta in multiplier preli}. Then for all $N \in \mathbb{N} \cup \{0\}$ and almost all $y \in \mathbb{R}^d$,
\begin{align*}
    \left( \int_{\mathbb{R}^d} \left| |x''-y''|^N \mathcal{K}_{F_M(\mathcal{L}, T)}(x,y)  \right|^2 \ dx  \right)^{1/2} &\leq C R^{Q/2-2N} 2^{M(N-d_2/2)} \|F(R \cdot)\|_{L^2_{N}} .
\end{align*}
\end{proposition}

\medskip
Recall that $B$ and $B^{|\cdot|_n}$ denote the ball with respect to the Carnot-Carath\'eodory and Euclidean distance respectively. Then the Hardy-Littlewood maximal function in the Grushin operator setup is defined by
\begin{align*}
    \mathcal{M}f(x) &= \sup_{B \ni x} \frac{1}{|B|} \int_{B} |f(y)| \, dy .
\end{align*}
We also define a variant of strong Hardy-Littlewood maximal function in the Grushin operator setup by
\begin{align*}
    \mathcal{M}^{|\cdot|}f(x) &= \sup_{B^{|\cdot|_{d_1}} \times B^{|\cdot|_{d_2}} \ni (x', x'')} \frac{1}{|B^{|\cdot|_{d_1}}| |B^{|\cdot|_{d_2}}|} \int_{B^{|\cdot|_{d_1}}} \int_{B^{|\cdot|_{d_2}}} |f(y', y'')| \, dy'' \, dy' .
\end{align*}
For $r>0$, corresponding to the above two maximal functions, we define
\begin{align}
\label{R power maximal function}
    \mathcal{M}_r f(x) := \mathcal{M}(|f|^r)^{1/r}(x) \quad \text{and} \quad  \mathcal{M}_r^{|\cdot|}f(x) := \mathcal{M}^{|\cdot|}(|f|^r)^{1/r}(x) .
\end{align}

Consequently, we have the following boundedness result for the above defined maximal functions.

\begin{lemma}
\label{Lemma: Boundedness of maximal function}
Let $1<p\leq \infty$. Then $\mathcal{M}$ and $\mathcal{M}^{|\cdot|}$ are bounded on $L^p(\mathbb{R}^d)$. Moreover, if $1\leq r<p \leq \infty$, then $\mathcal{M}_r$ and $\mathcal{M}_r^{|\cdot|}$ are also bounded on $L^p(\mathbb{R}^d)$.
    
\end{lemma}

The proof of the above lemma can be completed by adapting the same line of argument as discussed in \cite[Lemma 2.1]{Singh_Steins_Square_function_2026}. For brevity we omit the details here.

\begin{lemma}
\label{Lemma: Distance dominate by maximal}
Let $R>0$. Then for $N>Q$ we have
\begin{align*}
    \frac{1}{|B(x, R)|} \int_{\mathbb{R}^d} \frac{|f(y)|}{(1+R^{-1} \varrho(x,y))^N} \, dy &\leq C \mathcal{M}f(x) .
\end{align*}
    
\end{lemma}

\begin{proof}
Let us write
\begin{align*}
    \frac{1}{|B(x, R)|} \int_{\mathbb{R}^d} \frac{|f(y)|}{(1+R^{-1} \varrho(x,y))^N} \, dy &= \frac{1}{|B(x, R)|} \left(\int_{\varrho(x,y)\leq R} + \int_{\varrho(x,y)>R} \right) \frac{|f(y)|}{(1+R^{-1} \varrho(x,y))^N} \, dy \\
    &=: I + II .
\end{align*}
For $I$, note that
\begin{align*}
    I &\leq \frac{1}{|B(x, R)|} \int_{\varrho(x,y)\leq R} |f(y)| \, dy \leq \mathcal{M}f(x) .
\end{align*}
For the estimate of $II$, similarly as in \cite[\S 2, proof of Lemma 2.4]{Bagchi_Molla_Singh_Bilinear_Grushin} decomposing the integral into annular region for $N>Q$ we obtain
\begin{align*}
    II &\leq \frac{1}{|B(x, R)|} \int_{\varrho(x,y)> R} \frac{|f(y)|}{(1+R^{-1} \varrho(x,y))^N} \, dy \leq C \mathcal{M}f(x) .
\end{align*}
    Combining both we get the lemma.
\end{proof}

Now we prove $L^p$-boundedness of maximal operator corresponding to some nice class of spectral multiplier operators associated with the Grushin operator. 

\begin{lemma}
\label{Lemma: Maximal function bound for smooth multiplier}
Let $F \in C_c^{\infty}(\mathbb{R})$. Define
\begin{align*}
    F^{*}(\mathcal{L})f(x) &= \sup_{t>0} |F(t^{-2}\mathcal{L})f(x)| .
\end{align*}
Then for $1<p \leq \infty$,
\begin{align*}
    \|F^{*}(\mathcal{L})f\|_{L^p} &\leq C \|f\|_{L^p} .
\end{align*}
    
\end{lemma}

\begin{proof}
Using Proposition \ref{Proposition: Pointwise kernel estimate for linear kernel} and Lemma \ref{Lemma: Distance dominate by maximal} we get
\begin{align*}
    |F(\mathcal{L}/t^2)f(x)| &\leq \int_{\mathbb{R}^d} |K_{F(t^{-2}\mathcal{L})}(x,y)| |f(y)| \, dy \\
    &\leq C \frac{1}{|B(x, t^{-2})|} \int_{\mathbb{R}^d} \frac{|f(y)|}{(1+t^2 \varrho(x,y))^{\beta}} \, dy \\
    &\leq C \mathcal{M}f(x) ,
\end{align*}
provided we choose $\beta>Q$.

Now taking $L^p$-norm on both side of the above estimate and applying Lemma \ref{Lemma: Boundedness of maximal function} we obtain the required conclusion.    
\end{proof}

\begin{lemma}
\label{Lemma: Maximal heat semigroup}
Let $1<p\leq \infty$. Then
\begin{align*}
    \Big\|\sup_{t>0} |e^{-t \mathcal{L}}f| \Big\|_{L^p(\mathbb{R}^d)} &\leq C \|f\|_{L^p(\mathbb{R}^d)}.
\end{align*}
    
\end{lemma}

\begin{proof}
Note that for each $t>0$, the Grushin heat semigroup $e^{-t \mathcal{L}}$ is self-adjoint on $L^2(\mathbb{R}^d)$. One can also easily see that it satisfies $\|e^{-t \mathcal{L}}f\|_{L^p} \leq C \|f\|_{L^p}$ for $1\leq p \leq \infty$. Therefore applying Stein's maximal theorem \cite[p. 73, Chapter 3]{Stein_Topics_Harmonic_Analysis_1970} one obtain the required conclusion.
\end{proof}

We also need the following Littlewood-Paley inequality for the Grushin operator, which will be used later in our proofs.

\begin{lemma}
\label{Lemma: Littlewood Paley theory for sub-Laplacian}
Let $\psi \in C_c^{\infty}(\mathbb{R})$ such that it is supported in $[1/2,2]$ and it satisfies
\begin{align*}
    \sum_{m \in \mathbb{Z}} \psi(2^{-m} \eta) = 1, \quad \quad \text{for} \quad \eta>0 .
\end{align*}
Then for $1<p<\infty$ we have
\begin{align}
\label{Equivalence of Littlewood Paley}
    C^{-1} \|f\|_{L^p(\mathbb{R}^d)} \leq  \left\|\left(\sum_{m \in \mathbb{Z}} |\psi(2^{-m}\mathcal{L})f|^2 \right)^{1/2} \right\|_{L^p(\mathbb{R}^d)} \leq C \|f\|_{L^p(\mathbb{R}^d)} .
\end{align}
    
\end{lemma}

\begin{proof}
Since the Grushin operator satisfies \eqref{Lp L2 restriction estimate} for $p=1$, the second inequality in \eqref{Equivalence of Littlewood Paley} follows from combining Proposition 2.5 and Lemma 2.7 of \cite{Chen_Lee_Sikora_Yan_Bochner_Elliptic_2020}. While the first inequality in \eqref{Equivalence of Littlewood Paley} follows from duality.
\end{proof}

Recall that in \eqref{Linear spectral multiplier} we have defined the spectral multiplier operator $F(\mathcal{L})$ associated with the Grushin operator. Here we will define the bilinear analogue of the spectral multipliers.

Let $m$ be a compactly supported smooth function. Set $\mathcal{L}_1 = \mathcal{L} \otimes I$ and $\mathcal{L}_2 = I \otimes \mathcal{L}$. Then the operators $\mathcal{L}_1$ and $\mathcal{L}_2$ commute strongly (see \cite[Lemma 7.24]{Konrad_Unbounded_Selfadjoint_operator_2012}). Thus bivariate spectral theorem (see \cite[Theorem 5.21]{Konrad_Unbounded_Selfadjoint_operator_2012}) allows us to define the operator
\begin{align*}
    & m(\mathcal{L}_1, \mathcal{L}_2)(f \otimes g)(x_1,x_2) \\
    &= \frac{1}{(2\pi)^{2 d_2}} \int_{\mathbb{R}^{d_2}} \int_{\mathbb{R}^{d_2}} e^{i (\lambda_1 \cdot x_1'' + \lambda_2 \cdot x_2'')} \sum_{k_1, k_2=0}^{\infty} m([k_1]|\lambda_1|, [k_2]|\lambda_2|) P_{k_1}^{\lambda_1}f^{\lambda_1}(x_1') P_{k_2}^{\lambda_2} g^{\lambda_2}(x_2') \ d\lambda_1 \ d\lambda_2 .
\end{align*}

For $f,g \in \mathcal{E}(\mathbb{R}^d)$, one can see that the above operator is well-defined on $\mathbb{R}^d \times \mathbb{R}^d$. Moreover, by Lebesgue dominated convergence theorem, $m(\mathcal{L}_1, \mathcal{L}_2)(f \otimes g)(x_1,x_2)$ is in fact continuous on $\mathbb{R}^d \times \mathbb{R}^d$. In particular, evaluating along the diagonal (that is, $x_1=x_2=x$) one define the bilinear spectral multiplier as
\begin{align}
\label{Bilinear spectral multiplier}
    \mathcal{B}_{m}(f,g)(x) &= m(\mathcal{L}_1, \mathcal{L}_2)(f \otimes g)(x,x) .
\end{align}
Note that, for $\alpha, R>0$, if we take $m(\eta_1, \eta_2)= (1-\frac{\eta_1 +\eta_2}{R})_{+}^{\alpha}$ in \eqref{Bilinear spectral multiplier}, then one obtain the bilinear Bochner-Riesz operator as defined in \eqref{Bilinear Bochner-Riesz operator definition with R}.

For nice class of bilinear spectral multipliers we have the following boundedness result.

\begin{lemma}
\label{Lemma: Pointwise kernel estimate for Bj}
Let $j\geq 0$ and $\kappa \in \mathbb{R}$. Suppose $m_{j, \kappa} \in C_c^{\infty}([0,2]^2)$ such that for $\beta_1, \beta_2 \in \mathbb{N}_0$ and large positive integer $N$, it satisfies
\begin{align}
\label{Pointwise assumption on m func}
    |\partial_{\eta_1}^{\beta_1} \partial_{\eta_2}^{\beta_2} m_{j, \kappa}(\eta_1, \eta_2)| &\leq C (1+|\kappa|)^{N} 2^{j(\beta_1+\beta_2)} ,
\end{align}
for $0\leq \beta_1+\beta_2 \leq N$. Then
\begin{align}
\label{Pointwise bilinear estimate in maximal funct}
     |\mathcal{B}_{m_{j, \kappa}}(f,g)(x)| &\leq C (1+|\kappa|)^N 2^{2jQ} \mathcal{M}f(x) \mathcal{M}g(x) ,
\end{align}
for some constant $C>0$, independent of $j$.

Moreover, for $p_1, p_2 >1$ with $1/p_1 +1/p_2 = 1/p$, we have 
\begin{align}
\label{Norm estimate inside the lemma}
     \|\mathcal{B}_{m_{j, \kappa}}(f,g)\|_{L^p(\mathbb{R}^d)} &\leq C \, (1+|\kappa|)^N 2^{2 j Q} \|f\|_{L^{p_1}(\mathbb{R}^d)} \|g\|_{L^{p_2}(\mathbb{R}^d)} .
\end{align}

\end{lemma}

\begin{proof}
Since the proof of the above lemma is very similar to \cite[Lemma 2.8]{Singh_Steins_Square_function_2026}, we will discuss the proof briefly.

Let us set $F(\eta_{1},\eta_{2}) = \exp(\eta_{1}+\eta_{2}) m_{j, \kappa}(\eta_{1},\eta_{2})$. Applying Fourier inversion formula yields
\begin{align*}
    m_{j, \kappa}(\eta_{1},\eta_{2}) &= \frac{1}{4 \pi^2}\int_{\mathbb{R}^2} \widehat{F}(\tau_1, \tau_2) \exp((i \tau_1-1) \eta_{1}) \exp((i \tau_2-1) \eta_{2}) \, d\tau_1 \, d\tau_2 .
\end{align*} 
Consequently, in view of \eqref{Bilinear spectral multiplier}, for $f, g \in \mathcal{E}(\mathbb{R}^d)$, we write
\begin{align}
\label{Bilinear multiplier in terms of kernel}
    \mathcal{B}_{m_{j, \kappa}}(f,g)(x) & = \int_{\mathbb{R}^d} \int_{\mathbb{R}^d} \mathcal{K}_{m_{j, \kappa}(\mathcal{L}_1,\mathcal{L}_2)}(x,y,z) f(y) g(z) \, dy \, dz ,
\end{align}
where
\begin{align*}
    \mathcal{K}_{m_{j, \kappa}(\mathcal{L}_1,\mathcal{L}_2)}(x,y,z) &= \frac{1}{4 \pi^2}\int_{\mathbb{R}^2} \widehat{F}(\tau_1, \tau_2) \mathcal{K}_{\exp((i \tau_1-1) R^{-2} \mathcal{L})}(x,y) \mathcal{K}_{\exp((i \tau_2-1) R^{-2} \mathcal{L})}(x,z) \, d\tau_1 \, d\tau_2 .
\end{align*}
In case of Grushin setup, analogous to \cite[eq. (2.32)]{Singh_Steins_Square_function_2026} (also see \cite[\S 4, proof of Lemma 4.1]{Bagchi_Molla_Singh_Bilinear_Grushin}) we have
\begin{align}
\label{Pointwise kernel estimate}
    \big| \mathcal{K}_{m_{j, \kappa}(\mathcal{L}_1,\mathcal{L}_2)}(x,y,z) \big| (1+ 2^{-j} \varrho(x,y))^{N_1} (1+ 2^{-j} \varrho(x,z))^{N_2} &\leq C |B(x,1)|^{-2} (1+|\kappa|)^N ,
\end{align}
where $N_1 +N_2=N$.

Therefore, plugging the above estimate \eqref{Pointwise kernel estimate} into \eqref{Bilinear multiplier in terms of kernel} and using Lemma \ref{Lemma: Distance dominate by maximal} with the fact \eqref{Doubling property} yields
\begin{align*}
    |\mathcal{B}_{m_{j, \kappa}}(f,g)(x)| &\leq C (1+|\kappa|)^N |B(x,1)|^{-2} \int_{\mathbb{R}^d} \frac{|f(y)|}{(1+ 2^{-j} \varrho(x,y))^{N_1}} \, dy \int_{\mathbb{R}^d} \frac{|g(z)|}{(1+ 2^{-j} \varrho(x,z))^{N_2}} \, dz \\
    % &\leq C R^{2Q} \, (1+|\kappa|)^N R^{-2Q} 2^{j2Q} \mathcal{M}f(x,u) \mathcal{M}g(x,u) \\
    &\leq C (1+|\kappa|)^N 2^{2jQ} \mathcal{M}f(x) \mathcal{M}g(x) ,
\end{align*}
provided we choose $N_1, N_2 >Q$. This proves the estimate \eqref{Pointwise bilinear estimate in maximal funct}.

Consequently, application of H\"older's inequality and Lemma \ref{Lemma: Boundedness of maximal function} provides the required estimate \eqref{Norm estimate inside the lemma}
\end{proof}

\section{Local and global Square function estimates}
\label{Section: Square function estimate}
In this section, we prove various square function estimates associated with the Grushin operator. We prove $L^p$-boundedness of the square function with localized frequency (see \eqref{Definition: Global square function Grushin}), which is in fact equivalent to boundedness of the corresponding square function with its local version (see \eqref{Definition: Local square function Grushin}). Estimates of this square functions play a very crucial in the proof of Theorem \ref{Theorem: Maximal Bochner-Riesz Grushin} and Theorem \ref{Theorem: Stein square function Grushin}. Next we also show that from the square function boundedness one can also deduce boundedness of the discrete square function (see \eqref{Discrete square function definition}). This is one of the main tool in the proof of Theorem \ref{Theorem: Bochner-Riesz main theorem Grushin}. Let us start with the discussion of local square function with localized frequency for Grushin operator.

Let $\phi$ be bump function supported in $[-1, 1]$. Then for any $j \geq 0$, consider the local square function with localized frequency associated with the Grushin operator is defined by
\begin{align}
\label{Definition: Local square function Grushin}
    \mathfrak{S}_{j, \mathrm{loc}}^{\phi}(\mathcal{L})f(x) &= \left(\int_{1/2}^2 |\phi(2^j(t-\mathcal{L}))f(x)|^2 \, dt \right)^{1/2} .
\end{align}
Then regarding the $L^p$-boundedness of the above operator $\mathfrak{S}_{j, \mathrm{loc}}^{\phi}(\mathcal{L})$, we have the following result.

\begin{proposition}
\label{Proposition: Local square function estimate Grushin}
Let $\mathfrak{p}_{d_1, d_2}' \leq p<\infty$. Then whenever $\alpha>\alpha_d(p)$ we have
\begin{align*}
    \|\mathfrak{S}_{j, \mathrm{loc}}^{\phi}(\mathcal{L})f\|_{L^p(\mathbb{R}^d)} &\lesssim 2^{j(\alpha-1/2)} \|f\|_{L^p(\mathbb{R}^d)} ,
\end{align*}
and
\begin{align*}
    \|\mathfrak{S}_{j, \mathrm{loc}}^{\phi}(\mathcal{L})f\|_{L^2(\mathbb{R}^d)} &\lesssim 2^{-j/2} \|f\|_{L^2(\mathbb{R}^d)} .
\end{align*}
    
\end{proposition}

The idea of the proof of the above proposition is similar to \cite[Proposition 3.1]{Singh_Steins_Square_function_2026}. Following the proof of Proposition 3.1 in $\S 3$ of \cite{Singh_Steins_Square_function_2026}, the case $p=2$ easily follows from spectral theorem and hence in order to prove the above Proposition \ref{Proposition: Local square function estimate Grushin}, it is enough to prove the following crucial lemma.

\begin{lemma}
\label{Lemma: Weighted L2 estimate for square function}
Let $1\leq q \leq \mathfrak{p}_{d_1, d_2}$ and set $1/r = 2/q-1$. Then for any $\omega \geq 0$, we have
\begin{align*}
    \int_{\mathbb{R}^d} |\mathfrak{S}_{j, \mathrm{loc}}^{\phi}(\mathcal{L})f(x)|^2 \omega(x) \, dx &\leq C 2^{j(d(\frac{2}{q}-1)-2+\epsilon)} \int_{\mathbb{R}^d} | f(x)|^2 \mathcal{M}_{r}^{|\cdot|}\omega(x)\, dx \\
    &\hspace{1cm} + C 2^{j(d (\frac{2}{q}-1)-2)} \int_{\mathbb{R}^d} |f(x)|^2 \mathcal{M}_{r}\omega(x) \, dx ,
\end{align*}
for some $\epsilon>0$, where $\mathcal{M}_{r}^{|\cdot|}$ and $\mathcal{M}_{r}$ are as defined in \eqref{R power maximal function}.
\end{lemma}

\begin{proof}
Note that since $t \in [1/2, 2]$, it is enough to consider the following operator, which by abuse of notation we again denote it by same notation and is given by
\begin{align*}
    \mathfrak{S}_{j, \mathrm{loc}}^{\phi}(\mathcal{L})f(x) &= \left(\int_{1/2}^2 \left|\phi \left(2^j \left(1-\frac{\mathcal{L}}{t^2} \right) \right)f(x) \right|^2 \, dt \right)^{1/2} .
\end{align*}
Fix $j \geq 0$. Let us denote $\phi_j(s) = \phi(2^j(1-s^2))$. Note that $\phi_j$ is an even function on $\mathbb{R}$, hence an application of Fourier inversion formula gives
\begin{align*}
    \phi_j(s) &= \frac{1}{2 \pi} \int_{\mathbb{R}} \widehat{\phi_j}(v) \cos{(s v)} \, dv .
\end{align*}
Let $\sigma \in C_c^{\infty}(\mathbb{R})$ such that it is equal to $1$ on $[-1,1]$ and supported on $[-2, 2]$. Then for $k \geq j$, we define
\begin{align*}
    \zeta_{k}(s) &= \left\{\begin{array}{ll}
        \sigma(2^{-k}s), & k=j \\
        \sigma(2^{-k}s)-\sigma(2^{-k+1}s), & k>j .
    \end{array}\right.
\end{align*}
Hence it satisfies
\begin{align*}
    \sum_{k \geq j} \zeta_k(s) = 1 \quad \text{for all} \quad s>0 .
\end{align*}
With respect to this partition of unity, if we further define
\begin{align*}
    \phi_{j, k}(s) &= \frac{1}{2 \pi} \int_{\mathbb{R}} \zeta_k(v) \widehat{\phi_j}(v) \cos{(s v)} \, dv ,
\end{align*}
then we have
\begin{align*}
    \phi_j(s) &= \sum_{k \geq j} \phi_{j, k}(s) ,
\end{align*}
where $\phi_{j, k}$ satisfies the following bound: for any $N>0$ and $k\geq j$
\begin{align}
\label{Pointwise bound for phijk}
    |\phi_{j, k}(s)| &\leq \left\{\begin{array}{ll}
        C_N \, 2^{(j-k) N} & \text{if} \quad s \in [1/4, 8] \\
        C_N \, 2^{k-j} (1+2^k |s-1|)^{-N} & \text{elsewhere} ,
    \end{array}\right.
\end{align}
see ({\cite[eq (3.12)]{Singh_Steins_Square_function_2026}, \cite[p.23]{Chen_Lee_Sikora_Yan_Bochner_Elliptic_2020}}).

Therefore, using functional calculus we obtain
\begin{align*}
    \phi \left(2^j \left(1-\frac{\mathcal{L}}{t^2} \right) \right)f &= \sum_{k \geq j} \phi_{j, k} \left(\frac{\sqrt{\mathcal{L}}}{t} \right)f ,
\end{align*}
where
\begin{align*}
    \phi_{j, k} \left(\frac{\sqrt{\mathcal{L}}}{t} \right)f &= \frac{1}{2 \pi} \int_{\mathbb{R}} \zeta_k(v) \widehat{\phi_j}(v) \cos{(\sqrt{\mathcal{L}} v/t)}f \, dv .
\end{align*}
Consequently, for any $\omega \geq 0$ we have
\begin{align}
\label{First estimate of gj loc}
    \int_{\mathbb{R}^d} |\mathfrak{S}_{j, \mathrm{loc}}^{\phi}(\mathcal{L})f(x)|^2 \omega(x) \, dx &\leq \int_{\mathbb{R}^d} \left(\int_{1/2}^2 \Big|\sum_{k \geq j} \phi_{j, k}(\sqrt{\mathcal{L}}/t )f(x) \Big|^2 \, dt \right) \omega(x) \, dx \\
    &\nonumber \leq \left[\sum_{k \geq j} \left(\int_{1/2}^2 \left\langle |\phi_{j, k}(\sqrt{\mathcal{L}}/t)f|^2, \omega \right\rangle \, dt \right)^{1/2} \right]^2 .
\end{align}
Note that $\widehat{\phi_{j,k}}$ is supported in $[-2^{k+1}, 2^{k+1}]$, $t \in [1/2,2]$ and $\cos{(\sqrt{\mathcal{L}})}$ satisfies finite speed propagation, therefore from \cite[Lemma 2.1]{Chen_Ouhabaz_Sikora_Yan_Restriction_Estimate_Bochner-Riesz_2016} we get
\begin{align}
\label{Support of the kernel}
    \supp{\mathcal{K}_{\phi_{j, k}(\sqrt{\mathcal{L}}/t)}} &\subseteq \mathcal{D}_{k} := \{(x,y) \in \mathbb{R}^d \times \mathbb{R}^d : \varrho(x,y) \leq 2^{k+2} \} .
\end{align}
Now proceeding analogously as in \cite[\S 3, proof of Theorem 1.3]{Molla_Singh_Commutator_Grushin}, we choose a sequence $\{x_n\}_{n \in \mathbb{N}}$ in $\mathbb{R}^d$ such that $\varrho(x_m, x_n)>2^{k+2}/10$ for $n \neq m$ and $\sup_{x \in \mathbb{R}^d} \inf_{m \in \mathbb{N}} \varrho(x, x_m) \leq 2^{k+2}/10$. We define
\begin{align*}
    S_m &= \Bar{B}\left(x_m, \tfrac{2^{k+2}}{10}\right) \setminus \bigcup_{l<m} \Bar{B}\left(x_l, \tfrac{2^{k+2}}{10}\right) ,
\end{align*}
where $\Bar{B}$ denotes the closure of $B$. Note if $m\neq n$, then $B(x_m, \tfrac{2^{k+2}}{20}) \cap B(x_n, \tfrac{2^{k+2}}{20}) = \emptyset$. Consequently, we have
\begin{align}
\label{Bounded overlapping property}
    \sup_{m} \# \{l : \varrho(x_m, x_l) \leq 2 \cdot 2^{k+2} \} &\leq C .
\end{align}
In view of \eqref{Support of the kernel}, we see that
\begin{align*}
    \mathcal{D}_{k} &\subseteq \bigcup_{l, m: \varrho(x_m, x_l) \leq 2 \cdot 2^{k+2}} S_l \times S_m .
\end{align*}
Therefore, we obtain
\begin{align*}
    \phi_{j, k}(\sqrt{\mathcal{L}}/t)f &= \sum_{l, m: \varrho(x_m, x_l) \leq 2 \cdot 2^{k+2}} \chi_{S_l} \phi_{j, k}(\mathcal{\sqrt{L}}/t)\chi_{S_m} f .
\end{align*}
Recall that the sets $\{S_l\}_{l}$ are disjoint. Hence applying H\"older's inequality and the fact \eqref{Bounded overlapping property} we get
\begin{align}
\label{Innerproduct term dominated by sum in m}
    \left\langle |\phi_{j, k}(\sqrt{\mathcal{L}}/t)f|^2, \omega \right\rangle &= \left\langle \Big|\sum_{l, m: \varrho(x_m, x_l) \leq 2 \cdot 2^{k+2}} \chi_{S_l} \phi_{j, k}(\mathcal{\sqrt{L}}/t)\chi_{S_m} f \Big|^2, \omega \right\rangle \\
    &\nonumber \leq C \sum_l \sum_{m: \varrho(x_m, x_l) \leq 2 \cdot 2^{k+2}} \left\langle \Big| \chi_{S_l} \phi_{j, k}(\mathcal{\sqrt{L}}/t)\chi_{S_m} f \Big|^2, \omega \right\rangle \\
    &\nonumber \leq C \sum_m \left\langle \Big| \chi_{B_m} \phi_{j, k}(\mathcal{\sqrt{L}}/t)\chi_{S_m} f \Big|^2, \omega \right\rangle ,
\end{align}
where in the last line we have used $S_l \subseteq B_m := B(x_m, 3 \cdot 2^{k+2})$ whenever $\varrho(x_m, x_l) \leq 2 \cdot 2^{k+2}$ and the fact \eqref{Bounded overlapping property}.

Take a smooth even function $\vartheta \in C_c^{\infty}(-4,4)$ such that $\vartheta(s)=1$ for all $s \in (-2,2)$. Let us set
\begin{align}
\label{Definition of the cutoff psi}
    \psi_{j, \ell}(s) = \left\{\begin{array}{ll}
        \vartheta(2^j (1-s)) & \text{if} \quad \ell=0  \\
        \vartheta(2^{-\ell} 2^j (1-s)) - \vartheta(2^{-\ell+1} 2^j (1-s)) & \text{if} \quad \ell \geq 1 ,
    \end{array} \right.
\end{align}
such that $\sum_{\ell=0}^{\infty} \psi_{j, \ell}(s) =1$.

Therefore, we get
\begin{align*}
    \phi_{j, k} (\mathcal{\sqrt{L}}/t ) f &= \sum_{\ell=0}^{\infty} (\psi_{j, \ell} \phi_{j, k}) (\mathcal{\sqrt{L}}/t ) f .
\end{align*}
Consequently, from \eqref{Innerproduct term dominated by sum in m} we obtain
\begin{align}
\label{Breaking the sum in j into two parts}
    \left\langle |\phi_{j, k}(\sqrt{\mathcal{L}}/t)f|^2, \omega \right\rangle &\leq C \sum_m \left\langle \Big|\sum_{\ell=0}^{j} \chi_{B_m} (\psi_{j, \ell} \phi_{j, k}) (\mathcal{\sqrt{L}}/t )\chi_{S_m} f \Big|^2, \omega \right\rangle \\
    &\nonumber \hspace{2cm} + C \sum_m \left\langle \Big|\sum_{\ell=j+1}^{\infty} \chi_{B_m} (\psi_{j, \ell} \phi_{j, k}) (\mathcal{\sqrt{L}}/t ) \chi_{S_m} f \Big|^2, \omega \right\rangle .
\end{align}
Let us set
\begin{align}
\label{Definition of psi phi with suffix t}
    (\psi_{j, \ell} \phi_{j, k})_{t}(s) &:= (\psi_{j, \ell} \phi_{j, k})(s/t) .
\end{align}
Then from \eqref{Definition of the cutoff psi} we see that
\begin{align}
\label{Support of psi phi suffix t}
    \supp{(\psi_{j, \ell} \phi_{j, k})_{t}} \subseteq [t(1-2^{\ell+2-j}), t(1+2^{\ell+2-j})]
\end{align}

Hence using the inequality \eqref{Breaking the sum in j into two parts} we get
\begin{align}
\label{Decompositing into sum of E1k and E2k}
    \left(\int_{1/2}^2 \left\langle |\phi_{j, k}(\sqrt{\mathcal{L}}/t)f|^2, \omega \right\rangle \, dt \right)^{1/2} &\leq C \left(\int_{1/2}^2 \sum_m \left\langle \Big|\sum_{\ell=0}^{j} \chi_{B_m} (\psi_{j, \ell} \phi_{j, k})_t (\mathcal{\sqrt{L}})\chi_{S_m} f \Big|^2, \omega \right\rangle \, dt \right)^{1/2} \\
    &\nonumber + C \left(\int_{1/2}^2 \sum_m \left\langle \Big|\sum_{\ell=j+1}^{\infty} \chi_{B_m} (\psi_{j, \ell} \phi_{j, k})_t (\mathcal{\sqrt{L}}) \chi_{S_m} f \Big|^2, \omega \right\rangle \, dt \right)^{1/2} \\
    &\nonumber =: E_1(k) + E_2(k) .
\end{align}

\medskip
\noindent \textbf{Estimate of \texorpdfstring{$E_{2}(k)$}{}:}
First recall that we have $\frac{1}{r}+\frac{2}{q'}=1$. Therefore applying H\"older's inequality we get
\begin{align*}
    \left\langle \Big|\sum_{\ell=j+1}^{\infty} \chi_{B_m} (\psi_{j, \ell} \phi_{j, k})_t (\mathcal{\sqrt{L}}) \chi_{S_m} f \Big|^2, \omega \right\rangle &= \left\langle \Big|\sum_{\ell=j+1}^{\infty} \chi_{B_m} (\psi_{j, \ell} \phi_{j, k})_t (\mathcal{\sqrt{L}}) \chi_{S_m} f \Big|^2, \chi_{B_m} \omega \right\rangle \\
    &\leq \|\chi_{B_m} \omega\|_{L^r} \left(\sum_{\ell=j+1}^{\infty} \|\chi_{B_m} (\psi_{j, \ell} \phi_{j, k})_t (\mathcal{\sqrt{L}}) \chi_{S_m} f\|_{L^{q'}} \right)^2 .
\end{align*}
Consequently, we obtain
\begin{align}
\label{After Holder estimate of E2k}
    E_2(k) &\leq C \sum_{\ell=j+1}^{\infty} \left(\int_{1/2}^2 \sum_m \|\chi_{B_m} \omega\|_{L^r} \|\chi_{B_m} (\psi_{j, \ell} \phi_{j, k})_t (\mathcal{\sqrt{L}}) \chi_{S_m} f\|_{L^{q'}}^2 \, dt \right)^{1/2} .
\end{align}
Note that
\begin{align}
\label{Use of duality before case1}
    \|\chi_{B_m} (\psi_{j, \ell} \phi_{j, k})_t (\mathcal{\sqrt{L}})\|_{L^2 \to L^{q'}} &= \|(\psi_{j, \ell} \phi_{j, k})_t (\mathcal{\sqrt{L}}) \chi_{B_m}\|_{L^q \to L^{2}} .
\end{align}

Now we will make two cases: $|x_m'| > 12 \cdot 2^{k+2}$ and $|x_m'|\leq 12 \cdot 2^{k+2}$.

\medskip
\noindent \underline{Case I: $|x_m'| > 12 \cdot 2^{k+2}$.}
From Proposition \ref{Proposition: Restriction Estimate} for $1 \leq q \leq \mathfrak{p}_{d_1, d_2}$ and using \eqref{Support of psi phi suffix t} we get
\begin{align}
\label{For case 1 use of restriction estimate}
    & \|(\psi_{j, \ell} \phi_{j, k})_t (\mathcal{\sqrt{L}}) \chi_{B_m}\|_{L^q \to L^{2}} \\
    &\nonumber \leq C (t(1+2^{\ell+2-j}))^{d(1/q-1/2)} |x_m'|^{-d_2(1/q-1/2)} \|(\psi_{j, \ell} \phi_{j, k})_t(t(1+2^{\ell+2-j}) \cdot)\|_{L^{\infty}} \\
    &\nonumber \leq C |B_m|^{(1/2-1/q)} (2^k (1+2^{\ell+2-j}))^{d(1/q-1/2)} \|(\psi_{j, \ell} \phi_{j, k})((1+2^{\ell+2-j}) \cdot)\|_{L^{\infty}} ,
\end{align}
where in the last inequality we have used $t \sim 1$ and $|B_m| \sim 2^{k d} |x_m'|^{d_2}$.

\medskip
\noindent \underline{Case II: $|x_m'| \leq 12 \cdot 2^{k+2}$.}
Note that in this case $|B_m| \sim 2^{k Q}$. Applying Proposition \ref{Proposition: Restriction Estimate} for $1 \leq q \leq \mathfrak{p}_{d_1, d_2}$ and the fact \eqref{Support of psi phi suffix t} yields
\begin{align*}
    & \|(\psi_{j, \ell} \phi_{j, k})_t (\mathcal{\sqrt{L}}) \chi_{B_m}\|_{L^q \to L^{2}} \\
    &\nonumber \leq C (t(1+2^{\ell+2-j}))^{Q(1/q-1/2)} \|(\psi_{j, \ell} \phi_{j, k})_t(t(1+2^{\ell+2-j}) \cdot)\|_{L^{\infty}} \\
    &\nonumber \leq C |B_m|^{(1/2-1/q)} (2^k (1+2^{\ell+2-j}))^{Q(1/q-1/2)} \|(\psi_{j, \ell} \phi_{j, k})((1+2^{\ell+2-j}) \cdot)\|_{L^{\infty}} .
\end{align*}
In view of \eqref{Pointwise bound for phijk}, for any $N \geq 0$ we have
\begin{align*}
    \|(\psi_{j, \ell} \phi_{j, k})((1+2^{\ell+2-j}) \cdot)\|_{L^{\infty}} &\leq C 2^{k-j} (2^{k+\ell-j})^{-N} .
\end{align*}
Combining Case I and Case II, and using the above estimate and \eqref{Use of duality before case1} we obtain
\begin{align}
\label{After combining case1 and case2 inE2}
    & \|\chi_{B_m} (\psi_{j, \ell} \phi_{j, k})_t (\mathcal{\sqrt{L}}) \chi_{S_m} f\|_{L^{q'}} \\
    &\nonumber \leq C |B_m|^{(1/2-1/q)} (2^k (1+2^{\ell+2-j}))^{Q(1/q-1/2)} 2^{k-j} (2^{k+\ell-j})^{-N} \|\chi_{S_m} f\|_{L^2} .
\end{align}
On the other hand, since $1/r=2/q-1$, we have
\begin{align}
\label{Estimate of weight in terms of original maximal function}
    \|\chi_{B_{m}} \omega\|_{L^{r}} &= |B_{m}|^{1/r} \left( \frac{1}{|B_{m}|} \int_{B_{m}} \omega^{r} \right)^{1/r} \leq |B_{m}|^{\frac{2}{q}-1} \inf_{B_{m} \ni x} \mathcal{M}_{r}\omega(x) .
\end{align}
Therefore, plugging the estimates \eqref{After combining case1 and case2 inE2} and \eqref{Estimate of weight in terms of original maximal function} into the estimate \eqref{After Holder estimate of E2k} we get
\begin{align}
\label{Final estimate of E2k}
    E_2(k) &\leq C \sum_{\ell=j+1}^{\infty} 2^{k-j} 2^{(k+\ell-j)[Q(1/q-1/2)-N]} \left(\sum_m \int_{S_m} |f(x)|^2 \mathcal{M}_{r}\omega(x) \, dx \int_{1/2}^2 dt \right)^{1/2} \\
    &\nonumber \leq C 2^{-j} 2^{k[Q(1/q-1/2)-N+1]} \sum_{\ell=j+1}^{\infty} 2^{(\ell-j)[Q(1/q-1/2)-N]} \left(\int_{\mathbb{R}^d} |f(x)|^2 \mathcal{M}_{r}\omega(x) \, dx \right)^{1/2} \\
    &\nonumber \leq C 2^{-j} 2^{k[Q(1/q-1/2)-N+1]} \left(\int_{\mathbb{R}^d} |f(x)|^2 \mathcal{M}_{r}\omega(x) \, dx \right)^{1/2} ,
\end{align}
where in the last inequality we have chosen $N$ sufficiently large such that $N>Q(1/q-1/2)$.

\medskip
\noindent \textbf{Estimate of \texorpdfstring{$E_{1}(k)$}{}:}
Recall that $B_m := B(x_m, 3 \cdot 2^{k+2})$. In order to estimate $E_{1}(k)$ we need to divide into two cases: Case I when $|x_m'|>12 \cdot 2^{k+2}$ and Case II when $|x_m'|\leq 12 \cdot 2^{k+2}$.

\medskip
\noindent \underline{Case I: $|x_m'|>12 \cdot 2^{k+2}$.}
Similar to the estimate \eqref{After Holder estimate of E2k}, in this case also we have
\begin{align}
\label{Estimate of e1k for point bigger}
    E_1(k) &\leq C \sum_{\ell=0}^{j} \left(\int_{1/2}^2 \sum_m \|\chi_{B_m} \omega\|_{L^r} \|\chi_{B_m} (\psi_{j, \ell} \phi_{j, k})_t (\mathcal{\sqrt{L}}) \chi_{S_m} f\|_{L^{q'}}^2 \, dt \right)^{1/2} .
\end{align}
Now we need to further subdivide the interval $[1/2, 2]$ into smaller sub-intervals. In fact for $\nu = 0, 1, \ldots, \nu_0= \lfloor 2^{1+j} \rfloor +1$, we cover the $[1/2, 2]$ as
\begin{align}
\label{Decomposition of the t interval into subinterval}
    \big[\tfrac{1}{2}, 2 \big] \subseteq \bigcup_{\nu=0}^{\nu_0} I_{\nu} \quad \text{where} \quad I_{\nu}=\big[\tfrac{1}{2}+\nu 2^{-j-1}, \tfrac{1}{2}+(\nu+1)2^{-j-1} \big] .
\end{align}
Choose a function $\Omega \in C_c^{\infty}(-1,1)$ such that $\sum_{\nu' \in \mathbb{Z}} \Omega(s+\nu') =1$ for all $s \in \mathbb{R}$. Therefore we get
\begin{align}
\label{Definition of the partion of unity Omega}
    1 &= \sum_{\nu' \in \mathbb{Z}} \Omega\left(\nu'+ \frac{1-2s}{2^{-j}} \right) =: \sum_{\nu' \in \mathbb{Z}} \Omega_{\nu'}(s) .
\end{align}
Hence we also have
\begin{align*}
    (\psi_{j, \ell} \phi_{j, k})_t(s) &= \sum_{\nu' \in \mathbb{Z}} (\psi_{j, \ell} \phi_{j, k})_t(s) \Omega_{\nu'}(s) .
\end{align*}
Note that for $t \in I_{\nu}$, the term $\psi_{j, \ell}(s/t) \Omega_{\nu'}(s) \neq 0$ only when $\nu-2^{\ell+6} \leq \nu' \leq \nu+ 2^{\ell+6}$. Consequently, 
\begin{align}
\label{Decomposition the operator into nu prime}
    (\psi_{j, \ell} \phi_{j, k})_t (\mathcal{\sqrt{L}}) &= \sum_{\nu' = \nu- 2^{\ell+6}}^{\nu+ 2^{\ell+6}} (\psi_{j, \ell} \phi_{j, k})_t (\mathcal{\sqrt{L}}) \Omega_{\nu'}(\mathcal{\sqrt{L}}) .
\end{align}
In view of the above decomposition \eqref{Decomposition the operator into nu prime} and \eqref{Decomposition of the t interval into subinterval} from \eqref{Estimate of e1k for point bigger} we obtain
\begin{align*}
    E_1(k) &\leq C \sum_{\ell=0}^{j} \left[\sum_m \|\chi_{B_m} \omega\|_{L^r} \sum_{\nu=0}^{\nu_0} \int_{I_{\nu}} \left(\sum_{\nu' = \nu- 2^{\ell+6}}^{\nu+ 2^{\ell+6}} \|\chi_{B_m} (\psi_{j, \ell} \phi_{j, k})_t (\mathcal{\sqrt{L}}) \Omega_{\nu'}(\mathcal{\sqrt{L}}) \chi_{S_m} f\|_{L^{q'}} \right)^2 \, dt \right]^{1/2} .
\end{align*}
Now applying Proposition \ref{Proposition: Restriction Estimate} for $1 \leq q \leq \mathfrak{p}_{d_1, d_2}$ and the fact \eqref{Support of psi phi suffix t} we get
\begin{align}
\label{For case 1 in E1k use of restriction estimate}
    & \|(\psi_{j, \ell} \phi_{j, k})_t (\mathcal{\sqrt{L}}) \chi_{B_m}\|_{L^q \to L^{2}} \\
    &\nonumber \leq C (t(1+2^{\ell+2-j}))^{d(1/q-1/2)} |x_m'|^{-d_2(1/q-1/2)} \|(\psi_{j, \ell} \phi_{j, k})_t(t(1+2^{\ell+2-j}) \cdot)\|_{L^{2}} \\
    &\nonumber \leq C |B_m|^{(1/2-1/q)} 2^{kd(1/q-1/2)} \|(\psi_{j, \ell} \phi_{j, k})((1+2^{\ell+2-j}) \cdot)\|_{L^{2}} ,
\end{align}
where in the last inequality we have used $t \sim 1$, $|B_m| \sim 2^{k d} |x_m'|^{d_2}$ and $2^{\ell-j} \leq 1$ since $0\leq \ell \leq j$.

From \eqref{Definition of the cutoff psi}, we see that $\psi_{\ell, \delta}(s) = 0$ if $s \in (1-2^{\ell-j}, 1+2^{\ell+j})$. Hence from \eqref{Pointwise bound for phijk} for any $\beta \geq 0$ we have the following estimate,
\begin{align}
\label{L2 norm of psi phi}
    \|(\psi_{j, \ell} \phi_{j, k})((1+2^{\ell+2-j}) \cdot)\|_{L^2} &\leq C \left\{\begin{array}{ll}
        2^{-j/2} 2^{(j-k)N} 2^{k \beta}, & \quad \ell =0   \\
        2^{-j/2} 2^{\ell/2} 2^{k-j} (2^{k+\ell-j})^{-N-1} 2^{k \beta} , & \quad 1 \leq \ell \leq j \\
        2^{-j/2} 2^{(j-k)N} 2^{-\ell N} 2^{k \beta} , & \quad 0 \leq \ell \leq j . \\
    \end{array} \right.
\end{align}
Consequently, using the above estimate \eqref{L2 norm of psi phi} and the fact \eqref{Use of duality before case1} yields
\begin{align}
\label{L2 to Lq prime norm estimate for point bigger}
    & \|\chi_{B_m} (\psi_{j, \ell} \phi_{j, k})_t (\mathcal{\sqrt{L}}) \Omega_{\nu'}(\mathcal{\sqrt{L}}) \chi_{S_m} f\|_{L^{q'}} \\
    &\nonumber \leq C |B_m|^{(1/2-1/q)} 2^{kd(1/q-1/2)} 2^{-j/2} 2^{(j-k)N} 2^{-\ell N} \|\Omega_{\nu'}(\mathcal{\sqrt{L}}) \chi_{S_m} f\|_{L^2} .
\end{align}
Using the above estimate \eqref{L2 to Lq prime norm estimate for point bigger} and the earlier estimate \eqref{Estimate of weight in terms of original maximal function} from \eqref{Estimate of e1k for point bigger} we obtain
\begin{align}
\label{Estimate of E1k with inf Mr}
    E_1(k) &\leq C 2^{-j/2} 2^{(j-k)N} 2^{kd(1/q-1/2)} \sum_{\ell=0}^{j} 2^{-\ell N} \\
    &\nonumber \hspace{2cm} \times \left[\sum_m \inf_{B_{m} \ni x} \mathcal{M}_{r}\omega(x) \sum_{\nu=0}^{\nu_0} \int_{I_{\nu}} \left(\sum_{\nu' = \nu- 2^{\ell+6}}^{\nu+ 2^{\ell+6}} \|\Omega_{\nu'}(\mathcal{\sqrt{L}}) \chi_{S_m} f\|_{L^2} \right)^2 dt \right]^{1/2} .
\end{align}
Note that $|I_{\nu}| \leq 2^{-j-1}$. Therefore applying Cauchy-Schwartz inequality and \eqref{Definition of the partion of unity Omega} provides
\begin{align}
\label{Estimate of nu nu prime}
    \sum_{\nu=0}^{\nu_0} \int_{I_{\nu}} \left(\sum_{\nu' = \nu- 2^{\ell+6}}^{\nu+ 2^{\ell+6}} \|\Omega_{\nu'}(\mathcal{\sqrt{L}}) \chi_{S_m} f\|_{L^2} \right)^2 dt &\leq C 2^{\ell} \sum_{\nu=0}^{\nu_0} \sum_{\nu' = \nu- 2^{\ell+6}}^{\nu+ 2^{\ell+6}} \|\Omega_{\nu'}(\mathcal{\sqrt{L}}) \chi_{S_m} f\|_{L^2}^2 \int_{I_{\nu}} dt \\
    &\nonumber \leq C 2^{2\ell-j} \sum_{\nu' \in \mathbb{Z}} \|\Omega_{\nu'}(\mathcal{\sqrt{L}}) \chi_{S_m} f\|_{L^2}^2 \\
    &\nonumber \leq C 2^{2\ell-j} \|\chi_{S_m} f\|_{L^2}^2 .
\end{align}
Plugging the above estimate \eqref{Estimate of nu nu prime} into \eqref{Estimate of E1k with inf Mr} we get
\begin{align}
\label{Final estimate of E1 for point bigger}
    E_1(k) &\leq C 2^{-j} 2^{(j-k)N} 2^{kd(1/q-1/2)} \sum_{\ell=0}^{j} 2^{-\ell (N-1)} \left(\sum_m \int_{S_m} |f(x)|^2 \mathcal{M}_{r}\omega(x) \, dx \right)^{1/2} \\
    &\nonumber \leq C 2^{-j} 2^{(j-k)N} 2^{kd(1/q-1/2)} \left(\int_{\mathbb{R}^2} |f(x)|^2 \mathcal{M}_{r}\omega(x) \, dx \right)^{1/2} ,
\end{align}
provided $N>1$.

\medskip
\noindent \underline{Case II: $|x_m'|\leq 12 \cdot 2^{k+2}$.}
First from \eqref{Definition of psi phi with suffix t} recall that $\supp{(\psi_{j, \ell} \phi_{j, k})_{t}} \subseteq [t(1-2^{\ell+2-j}), t(1+2^{\ell+2-j})]$. Now let $\Theta$ be even bump function as defined in \eqref{Definition: Cutoff function theta preli} such that
\begin{align*}
    \supp{\Theta} \subseteq [t^2(1-2^{\ell+2-j})^2/2, 2t^2(1+2^{\ell+2-j})^2] .
\end{align*}
Consequently, we define $(\psi_{j, \ell} \phi_{j, k})_{t, M} : \mathbb{R} \times \mathbb{R} \to \mathbb{C}$ by
\begin{align}
\label{Introducing theta in multiplier}
    (\psi_{j, \ell} \phi_{j, k})_{t, M}(\eta, \tau) := \left\{\begin{array}{ll}
       (\psi_{j, \ell} \phi_{j, k})_{t}(\sqrt{\eta}) \Theta( 2^{M} \tau),  & \quad \text{if} \quad \eta \geq 0 \\
        0 & \quad \text{elsewhere} .
    \end{array} \right.
\end{align}
Therefore
\begin{align*}
    (\psi_{j, \ell} \phi_{j, k})_{t}(\mathcal{\sqrt{L}}) &= \sum_{M=0}^{\infty} (\psi_{j, \ell} \phi_{j, k})_{t, M}(\mathcal{L}, T) = \left(\sum_{M=0}^k + \sum_{M=k+1}^{\infty} \right) (\psi_{j, \ell} \phi_{j, k})_{t, M}(\mathcal{L}, T) .
\end{align*}
In view of the above decomposition and H\"older's inequality we obtain
\begin{align}
\label{After introducing T dividing into two parts}
    \left\langle \Big|\sum_{\ell=0}^{j} \chi_{B_m} (\psi_{j, \ell} \phi_{j, k})_t (\mathcal{\sqrt{L}})\chi_{S_m} f \Big|^2, \omega \right\rangle &\leq C k \sum_{M=0}^k \left\langle \Big| \sum_{\ell=0}^{j} \chi_{B_m} (\psi_{j, \ell} \phi_{j, k})_{t, M}(\mathcal{L}, T) \chi_{S_m} f \Big|^2, \omega \right\rangle \\
    &\nonumber + C \left\langle \Big|\sum_{M=k+1}^{\infty} \sum_{\ell=0}^{j} \chi_{B_m} (\psi_{j, \ell} \phi_{j, k})_{t, M}(\mathcal{L}, T) \chi_{S_m} f \Big|^2, \omega \right\rangle .
\end{align}
In order to estimate the first term in the right hand side of the above inequality, we need to decompose it further as follows.

Since in this case we have $|x_m'|\leq 48 \cdot 2^k$ from \eqref{Decomposition of balls for small radius} we get
\begin{align*}
    B((x_m, x_m''), 12 \cdot 2^{k}) &\subseteq B^{|\cdot|_{d_1}}(x_m', 12 \cdot 2^{k}) \times B^{|\cdot|_{d_2}}(x_m'', C 144 \cdot 2^{2k}) .
\end{align*}
Consequently, for $0\leq M \leq k$, we decompose $B((x_m,, x_m''), 12 \cdot 2^{k})$ in the second layer as follows
\begin{align}
\label{Decomposition of balls into disjoint sets}
    B((x_m, x_m''), 12 \cdot 2^{k}) &= \bigcup_{n=1}^{N_M} V_{m,n}^M ,
\end{align}
where $V_{m,n}^M \subseteq B^{|\cdot|_{d_1}}(x_m', 12 \cdot 2^{k}) \times B^{|\cdot|_{d_2}}(b_{m,n}'', C 144 \cdot 2^M 2^{k})$ such that whenever $n \neq n'$ it satisfies $|b_{m,n}'' - b_{m,n'}''| > C 144 \cdot 2^M 2^{k}/2$.

Since the sets $V_{m,n}^M$ are $C 144 \cdot 2^M 2^{k}/2$-separated in the second layer, the number $N_M$ of such sets satisfies
\begin{align}
\label{Bound for Nm}
    N_M &\lesssim 2^{(k-M) d_2} .
\end{align}
Now we also need a slightly larger set than $V_{m,n}^M$. For each $1\leq n \leq N_M$ and $\gamma>0$, set us define
\begin{align}
\label{Definition of Vm gamma}
    V_{m,n}^{M, \gamma} &:= B^{|\cdot|_{d_1}}(x_m', 12 \cdot 2^{k}) \times B^{|\cdot|_{d_2}}(b_{m,n}'', C 144 \cdot 2^M 2^{k} 2^{\gamma k +1}) .
\end{align}
Let $N_{\gamma}$ denote the number of overlap of $V_{m,n}^{M, \gamma}$. Then there exists some $C>0$ such that we have
\begin{align}
\label{Number of overlaps}
    N_{\gamma} &\lesssim 2^{C \gamma k} .
\end{align}
Since $S_m \subseteq B((x_m, x_m''), 12 \cdot 2^{k})$, in view of \eqref{Decomposition of balls into disjoint sets} we get
\begin{align*}
    \chi_{S_m} f &= \sum_{n=1}^{N_M} \chi_{V_{m,n}^{M}} f .
\end{align*}
Consequently, we have 
\begin{align*}
    \chi_{B_m}(x) (\psi_{j, \ell} \phi_{j, k})_{t, M}(\mathcal{L}, T) \chi_{S_m} f(x) &= \sum_{n=1}^{N_M} \chi_{B_m}(x) \chi_{V_{m,n}^{M, \gamma}}(x) (\psi_{j, \ell} \phi_{j, k})_{t, M}(\mathcal{L}, T) \chi_{V_{m,n}^{M}} f(x) \\
    & + \sum_{n=1}^{N_M} \chi_{B_m}(x) (1-\chi_{V_{m,n}^{M, \gamma}})(x) (\psi_{j, \ell} \phi_{j, k})_{t, M}(\mathcal{L}, T) \chi_{V_{m,n}^{M}} f(x) .
\end{align*}
Therefore, with the help of above decomposition, the fact \eqref{Number of overlaps} and H\"older's inequality with $\frac{1}{r}+\frac{2}{q'}=1$ we obtain
\begin{align}
\label{Estimate of M with M less than k}
    & \left\langle \Big| \sum_{\ell=0}^{j} \chi_{B_m} (\psi_{j, \ell} \phi_{j, k})_{t, M}(\mathcal{L}, T) \chi_{S_m} f \Big|^2, \omega \right\rangle \\
    &\nonumber \leq C 2^{C \gamma k} \sum_{n=1}^{N_M} \left\langle \Big| \sum_{\ell=0}^{j} \chi_{V_{m,n}^{M, \gamma}} (\psi_{j, \ell} \phi_{j, k})_{t, M}(\mathcal{L}, T) \chi_{V_{m,n}^{M}} f \Big|^2, \chi_{V_{m,n}^{M, \gamma}} \omega \right\rangle \\
    &\nonumber \hspace{2cm} + \left\langle \Big|\sum_{n=1}^{N_M} \sum_{\ell=0}^{j} \chi_{B_m} (1-\chi_{V_{m,n}^{M, \gamma}}) (\psi_{j, \ell} \phi_{j, k})_{t, M}(\mathcal{L}, T) \chi_{V_{m,n}^{M}} f \Big|^2, \chi_{B_m} \omega \right\rangle \\
    &\nonumber \leq C 2^{C \gamma k} \sum_{n=1}^{N_M} \|\chi_{V_{m,n}^{M, \gamma}} \omega\|_{L^r} \left(\sum_{\ell=0}^{j} \left\|\chi_{V_{m,n}^{M, \gamma}} (\psi_{j, \ell} \phi_{j, k})_{t, M}(\mathcal{L}, T) \chi_{V_{m,n}^{M}} f\right\|_{L^{q'}} \right)^2 \\
    &\nonumber \hspace{2cm} + \|\chi_{B_m} \omega\|_{L^r} \left(\sum_{n=1}^{N_M} \sum_{\ell=0}^{j} \left\|\chi_{B_m} (1-\chi_{V_{m,n}^{M, \gamma}}) (\psi_{j, \ell} \phi_{j, k})_{t, M}(\mathcal{L}, T) \chi_{V_{m,n}^{M}} f \right\|_{L^{q'}} \right)^2 .
\end{align}
On the other hand, since $\frac{1}{r}+\frac{2}{q'}=1$ applying H\"older's inequality yields
\begin{align}
\label{Estimate for M bigger than k}
    & \left\langle \Big|\sum_{M=k+1}^{\infty} \sum_{\ell=0}^{j} \chi_{B_m} (\psi_{j, \ell} \phi_{j, k})_{t, M}(\mathcal{L}, T) \chi_{S_m} f \Big|^2, \omega \right\rangle \\
    &\nonumber = \left\langle \Big|\sum_{M=k+1}^{\infty} \sum_{\ell=0}^{j} \chi_{B_m} (\psi_{j, \ell} \phi_{j, k})_{t, M}(\mathcal{L}, T) \chi_{S_m} f \Big|^2, \chi_{B_m} \omega \right\rangle \\
    &\nonumber \leq \|\chi_{B_m} \omega\|_{L^r} \left(\sum_{M=k+1}^{\infty} \sum_{\ell=0}^{j} \| \chi_{B_m} (\psi_{j, \ell} \phi_{j, k})_{t, M}(\mathcal{L}, T) \chi_{S_m} f \|_{L^{q'}} \right)^2 .
\end{align}
Plugging the above two estimates \eqref{Estimate of M with M less than k} and \eqref{Estimate for M bigger than k} into the estimate \eqref{After introducing T dividing into two parts} we have
\begin{align*}
    & \left\langle \Big|\sum_{\ell=0}^{j} \chi_{B_m} (\psi_{j, \ell} \phi_{j, k})_t (\mathcal{\sqrt{L}})\chi_{S_m} f \Big|^2, \omega \right\rangle \\
    &\leq C k 2^{C \gamma k} \sum_{M=0}^k \sum_{n=1}^{N_M} \|\chi_{V_{m,n}^{M, \gamma}} \omega\|_{L^r} \left(\sum_{\ell=0}^{j} \left\|\chi_{V_{m,n}^{M, \gamma}} (\psi_{j, \ell} \phi_{j, k})_{t, M}(\mathcal{L}, T) \chi_{V_{m,n}^{M}} f\right\|_{L^{q'}} \right)^2 \\
    & + C k \sum_{M=0}^k \|\chi_{B_m} \omega\|_{L^r} \left(\sum_{n=1}^{N_M} \sum_{\ell=0}^{j} \left\|\chi_{B_m} (1-\chi_{V_{m,n}^{M, \gamma}}) (\psi_{j, \ell} \phi_{j, k})_{t, M}(\mathcal{L}, T) \chi_{V_{m,n}^{M}} f \right\|_{L^{q'}} \right)^2 \\
    &+ \|\chi_{B_m} \omega\|_{L^r} \left(\sum_{M=k+1}^{\infty} \sum_{\ell=0}^{j} \| \chi_{B_m} (\psi_{j, \ell} \phi_{j, k})_{t, M}(\mathcal{L}, T) \chi_{S_m} f \|_{L^{q'}} \right)^2 .
\end{align*}
Consequently, the above estimate yields
\begin{align}
\label{Writing E1 as sum of three parts}
    E_1(k) &\leq C \left(\int_{1/2}^2 \sum_m \left\langle \Big|\sum_{\ell=0}^{j} \chi_{B_m} (\psi_{j, \ell} \phi_{j, k})_t (\mathcal{\sqrt{L}})\chi_{S_m} f \Big|^2, \omega \right\rangle \, dt \right)^{1/2} \\
    &\nonumber \leq C k^{1/2} 2^{C \gamma k} \sum_{\ell=0}^{j} \left(\int_{1/2}^2 \sum_{M=0}^k \sum_m \sum_{n=1}^{N_M} \|\chi_{V_{m,n}^{M, \gamma}} \omega\|_{L^r} \| \chi_{V_{m,n}^{M, \gamma}} (\psi_{j, \ell} \phi_{j, k})_{t, M}(\mathcal{L}, T) \chi_{V_{m,n}^{M}} f \|_{L^{q'}}^2 \, dt \right)^{1/2} \\ 
    &\nonumber + C k^{1/2} \sum_{\ell=0}^{j} \Bigg(\int_{1/2}^2 \sum_m \|\chi_{B_m} \omega\|_{L^r} \\
    &\nonumber\hspace{3cm} \times \sum_{M=0}^k \left(\sum_{n=1}^{N_M} \left\|\chi_{B_m} (1-\chi_{V_{m,n}^{M, \gamma}}) (\psi_{j, \ell} \phi_{j, k})_{t, M}(\mathcal{L}, T) \chi_{V_{m,n}^{M}} f \right\|_{L^{q'}} \right)^2 \, dt \Bigg)^{1/2} \\ 
    &\nonumber + C \sum_{M=k+1}^{\infty} \sum_{\ell=0}^{j} \left(\int_{1/2}^2 \sum_m \|\chi_{B_m} \omega\|_{L^r} \| \chi_{B_m} (\psi_{j, \ell} \phi_{j, k})_{t, M}(\mathcal{L}, T) \chi_{S_m} f \|_{L^{q'}}^2 \, dt \right)^{1/2} \\ 
    &\nonumber =: E_{11}(k) + E_{12}(k) + E_{13}(k) .
\end{align}

\medskip
\noindent Estimate of $E_{11}(k):$
Using the decomposition \eqref{Decomposition the operator into nu prime} and \eqref{Decomposition of the t interval into subinterval} we have
\begin{align}
\label{First estimate of E11k}
    E_{11}(k) &\leq C k^{1/2} 2^{C \gamma k} \sum_{\ell=0}^{j} \Bigg(\sum_{M=0}^k \sum_m \sum_{n=1}^{N_M} \|\chi_{V_{m,n}^{M, \gamma}} \omega\|_{L^r} \\
    &\nonumber \hspace{1.5cm} \times \sum_{\nu=0}^{\nu_0} \int_{I_{\nu}} \left(\sum_{\nu' = \nu- 2^{\ell+6}}^{\nu+ 2^{\ell+6}} \| \chi_{V_{m,n}^{M, \gamma}} (\psi_{j, \ell} \phi_{j, k})_{t, M}(\mathcal{L}, T) \Omega_{\nu'}(\mathcal{\sqrt{L}}) \chi_{V_{m,n}^{M}} f \|_{L^{q'}} \right)^2 \, dt \Bigg)^{1/2} .
\end{align}
Note that from \eqref{Definition of Vm gamma} we have $|V_{m,n}^{M, \gamma}| \sim 2^{k d_1} 2^{k d_2} 2^{M d_2} 2^{C \gamma k}$. Then from Proposition \ref{Proposition: Restriction Estimate} for $1 \leq q \leq \min{\{2d_1/(d_1 + 2), (2d_2 +2)/(d_2 + 3)\}}$ and using \eqref{Support of psi phi suffix t} we get
\begin{align}
\label{Estimate of L2 to Lq prime estimate with LT}
    & \|\chi_{V_{m,n}^{M, \gamma}} (\psi_{j, \ell} \phi_{j, k})_{t, M}(\mathcal{L}, T)\|_{L^2 \to L^{q'}} \\
    &\nonumber = \|(\psi_{j, \ell} \phi_{j, k})_{t, M}(\mathcal{L}, T) \chi_{V_{m,n}^{M, \gamma}}\|_{L^q \to L^{2}} \\
    &\nonumber \leq C (t(1+2^{\ell+2-j}))^{d(1/q-1/2)} 2^{-M d_2(1/q-1/2)} \|(\psi_{j, \ell} \phi_{j, k})_t(t(1+2^{\ell+2-j}) \cdot)\|_{L^{2}} \\
    &\nonumber \leq C |V_{m,n}^{M, \gamma}|^{(1/2-1/q)} 2^{C \gamma k (1/q-1/2)} 2^{kd(1/q-1/2)} \|(\psi_{j, \ell} \phi_{j, k})((1+2^{\ell+2-j}) \cdot)\|_{L^{2}} ,
\end{align}
where in the last inequality we have used $t \sim 1$ and the fact $2^{\ell-j} \leq 1$.

Consequently, with the help of \eqref{L2 norm of psi phi} and from the above estimate \eqref{Estimate of L2 to Lq prime estimate with LT} we obtain
\begin{align}
\label{L2 to Lq restriction estimate in E11k}
    & \| \chi_{V_{m,n}^{M, \gamma}} (\psi_{j, \ell} \phi_{j, k})_{t, M}(\mathcal{L}, T) \Omega_{\nu'}(\mathcal{\sqrt{L}}) \chi_{V_{m,n}^{M}} f \|_{L^{q'}} \\
    &\nonumber \leq C |V_{m,n}^{M, \gamma}|^{(1/2-1/q)} 2^{C' \gamma k} 2^{kd(1/q-1/2)} 2^{-j/2} 2^{(j-k)N} 2^{-\ell N} \|\Omega_{\nu'}(\mathcal{\sqrt{L}}) \chi_{V_{m,n}^{M}} f\|_{L^2} .
\end{align}
Also note that, since $1/r=2/q-1$, we have
\begin{align}
\label{Estimate of weight in terms of maximal function}
    \|\chi_{V_{m,n}^{M, \gamma}} \omega\|_{L^r} &= |V_{m,n}^{M, \gamma}|^{1/r} \left( \frac{1}{|V_{m,n}^{M, \gamma}|} \int_{V_{m,n}^{M, \gamma}} \omega^{r} \right)^{1/r} \leq |V_{m,n}^{M, \gamma}|^{\frac{2}{q}-1} \inf_{V_{m,n}^{M, \gamma} \ni x} \mathcal{M}_{r}^{|\cdot|}\omega(x) .
\end{align}
Therefore plugging the estimates \eqref{L2 to Lq restriction estimate in E11k} and \eqref{Estimate of weight in terms of maximal function} into \eqref{First estimate of E11k} yields
\begin{align}
\label{Second estimate of E11k}
    E_{11}(k) &\leq C k^{1/2} 2^{C'' \gamma k} 2^{kd(1/q-1/2)} 2^{-j/2} 2^{(j-k)N} \sum_{\ell=0}^{j} 2^{-\ell N} \Bigg(\sum_{M=0}^k \sum_m \sum_{n=1}^{N_M} \\
    &\nonumber \hspace{1.5cm} \times \inf_{V_{m,n}^{M, \gamma} \ni x} \mathcal{M}_{r}^{|\cdot|}\omega(x) \sum_{\nu=0}^{\nu_0} \int_{I_{\nu}} \left(\sum_{\nu' = \nu- 2^{\ell+6}}^{\nu+ 2^{\ell+6}} \|\Omega_{\nu'}(\mathcal{\sqrt{L}}) \chi_{V_{m,n}^{M}} f\|_{L^2} \right)^2 \, dt \Bigg)^{1/2} .
\end{align}
Similarly as in \eqref{Estimate of nu nu prime} we have
\begin{align}
\label{Calculation for Omega to sum nu}
    \sum_{\nu=0}^{\nu_0} \int_{I_{\nu}} \left(\sum_{\nu' = \nu- 2^{\ell+6}}^{\nu+ 2^{\ell+6}} \|\Omega_{\nu'}(\mathcal{\sqrt{L}}) \chi_{V_{m,n}^{M}} f \|_{L^{2}} \right)^2 \, dt &\leq C 2^{2\ell-j} \|\chi_{V_{m,n}^{M}} f \|_{L^{2}}^2 .
\end{align}
Putting the above estimate \eqref{Calculation for Omega to sum nu} into \eqref{Second estimate of E11k} and using the fact that the sets $V_{m,n}^{M}$ are disjoint we get
\begin{align}
\label{Final estimate of E11k}
    E_{11}(k) &\leq C k^{1/2} 2^{C'' \gamma k} 2^{kd(1/q-1/2)} 2^{-j} 2^{(j-k)N} \sum_{\ell=0}^{j} 2^{-\ell (N-1)} \left(\sum_{M=0}^k \sum_m \sum_{n=1}^{N_M} \int_{V_{m,n}^{M}} |f(x)|^2 \mathcal{M}_{r}^{|\cdot|}\omega(x) \, dx \right)^{1/2} \\
    &\nonumber \leq C 2^{-j} 2^{(j-k)N} 2^{kd(1/q-1/2)} 2^{C'' \gamma k + k \epsilon} \left(\int_{\mathbb{R}^d} |f(x)|^2 \mathcal{M}_{r}^{|\cdot|}\omega(x) \, dx \right)^{1/2} ,
\end{align}
for some $\epsilon>0$ and provided $N>1$.

\medskip
\noindent Estimate of $E_{12}(k):$
In this case first note that by duality for $1\leq q \leq \mathfrak{p}_{d_1, d_2}'$ we have
\begin{align}
\label{Duality in error part}
    & \left\|\chi_{B_m} (1-\chi_{V_{m,n}^{M, \gamma}}) (\psi_{j, \ell} \phi_{j, k})_{t, M}(\mathcal{L}, T) \chi_{V_{m,n}^{M}} \right\|_{L^2 \to L^{q'}} \\
    &\nonumber = \left\|\chi_{V_{m,n}^{M}} (\psi_{j, \ell} \phi_{j, k})_{t, M}(\mathcal{L}, T) \chi_{B_m} (1-\chi_{V_{m,n}^{M, \gamma}}) \right\|_{L^{q} \to L^2} .
\end{align}
Applying Minkowski's integral inequality yields
\begin{align}
\label{Application of Minkowski for L1 to L2}
    & \left\|\chi_{V_{m,n}^{M}} (\psi_{j, \ell} \phi_{j, k})_{t, M}(\mathcal{L}, T) \chi_{B_m} (1-\chi_{V_{m,n}^{M, \gamma}}) f \right\|_{L^2} \\
    &\nonumber \leq \int_{\mathbb{R}^d} |f(y)| \Bigg( \int_{\mathbb{R}^d} \chi_{B_m}(y) (1-\chi_{V_{m,n}^{M, \gamma}})(y) \chi_{V_{m,n}^{M}}(x) |\mathcal{K}_{(\psi_{j, \ell} \phi_{j, k})_{t, M}(\mathcal{L}, T)}(x,y)|^2 \, dx \Bigg)^{1/2} dy .
\end{align}
Now if $x \in \chi_{V_{m,n}^{M}}$ and $y \in \chi_{B_m} (1-\chi_{V_{m,n}^{M, \gamma}})$ then from \eqref{Decomposition of balls into disjoint sets} we see that
\begin{align*}
    |x''-b_{m,n}''| \leq C 2^{M} 2^k \quad \text{and} \quad |y''-b_{m,n}''| \geq C 2^{M} 2^k 2^{\gamma k+1} .
\end{align*}
which then implies $|x''-y''| \geq C 2^{M} 2^{k} 2^{\gamma k}$.

Consequently, in view of the above observation, applying Proposition \ref{Proposition: Weighted Plancherel in second variable} for $N>Q/4$ and the fact \eqref{Support of psi phi suffix t} we get
\begin{align*}
    & \left( \int_{\mathbb{R}^d} \chi_{B_m}(y) (1-\chi_{V_{m,n}^{M, \gamma}})(y) \chi_{V_{m,n}^{M}}(x) |\mathcal{K}_{(\psi_{j, \ell} \phi_{j, k})_{t, M}(\mathcal{L}, T)}(x,y)|^2 \, dx \right)^{1/2} \\
    &\leq C (2^{M} 2^{k} 2^{\gamma k})^{-N} \left( \int_{\mathbb{R}^d} |x''-y''|^{2N} |\mathcal{K}_{(\psi_{j, \ell} \phi_{j, k})_{t, M}(\mathcal{L}, T)}(x,y)|^2 \, dx \right)^{1/2} \\
    &\leq C (2^{M} 2^{k} 2^{\gamma k})^{-N} (t(1+2^{\ell+2-j}))^{Q/2-2N} 2^{M(N-d_2/2)} \|(\psi_{j, \ell} \phi_{j, k})_t(t(1+2^{\ell+2-j}) \cdot)\|_{L^{2}_N} \\
    &\leq C 2^{-k N} 2^{-\gamma k N} 2^{-M d_2/2} \|(\psi_{j, \ell} \phi_{j, k})((1+2^{\ell+2-j}) \cdot)\|_{L^{2}_N} \\
    &\leq C 2^{-\gamma k N} 2^{-M d_2/2} 2^{-j/2} 2^{(j-k)N} 2^{-\ell N} ,
\end{align*}
where in the second last inequality we have used $t \sim  1$ and $(1+2^{\ell+2-j}) \geq 1$; while in the last inequality \eqref{L2 norm of psi phi} has been used.

Plugging the above estimate into \eqref{Application of Minkowski for L1 to L2} and applying H\"older's inequality gives
\begin{align*}
    & \left\|\chi_{V_{m,n}^{M}} (\psi_{j, \ell} \phi_{j, k})_{t, M}(\mathcal{L}, T) \chi_{B_m} (1-\chi_{V_{m,n}^{M, \gamma}}) f \right\|_{L^2} \\
    &\leq C 2^{-\gamma k N} 2^{-M d_2/2} 2^{-j/2} 2^{(j-k)N} 2^{-\ell N} \|\chi_{B_m} (1-\chi_{V_{m,n}^{M, \gamma}}) f\|_{L^1} \\
    &\leq C 2^{-\gamma k N} 2^{-M d_2/2} 2^{-j/2} 2^{(j-k)N} 2^{-\ell N} 2^{Q(1-1/q)} \|\chi_{B_m} (1-\chi_{V_{m,n}^{M, \gamma}}) f\|_{L^q} .
\end{align*}
Hence using the fact \eqref{Duality in error part} and from the above estimate we get
\begin{align}
\label{L2 to Lq prime norm estimate}
    & \left\|\chi_{B_m} (1-\chi_{V_{m,n}^{M, \gamma}}) (\psi_{j, \ell} \phi_{j, k})_{t, M}(\mathcal{L}, T) \chi_{V_{m,n}^{M}} f \right\|_{L^{q'}} \\
    &\nonumber \leq C 2^{-\gamma k N} 2^{-M d_2/2} 2^{-j/2} 2^{(j-k)N} 2^{-\ell N} 2^{k Q(1-1/q)} \|\chi_{V_{m,n}^{M}} f\|_{L^2} .
\end{align}
In this case from \eqref{Bound for Nm} recall that $N_M \lesssim 2^{k d_2}$. With the help of the above estimate \eqref{L2 to Lq prime norm estimate}, the fact \eqref{Estimate of weight in terms of original maximal function} and H\"older's inequality we obtain
\begin{align}
\label{Final estimate of E12k}
    E_{12}(k) &= C k^{1/2} \sum_{\ell=0}^{j} \Bigg(\int_{1/2}^2 \sum_m \|\chi_{B_m} \omega\|_{L^r} \\
    &\nonumber \hspace{3cm} \times \sum_{M=0}^k \left(\sum_{n=1}^{N_M} \left\|\chi_{B_m} (1-\chi_{V_{m,n}^{M, \gamma}}) (\psi_{j, \ell} \phi_{j, k})_{t, M}(\mathcal{L}, T) \chi_{V_{m,n}^{M}} f \right\|_{L^{q'}} \right)^2 \, dt \Bigg)^{1/2} \\ 
    &\nonumber \leq C k^{1/2} 2^{-\gamma k N} 2^{-j/2} 2^{(j-k)N} 2^{k Q(1-1/q)} \sum_{\ell=0}^{j} 2^{-\ell N} \bigg[ \sum_m |B_{m}|^{\frac{2}{q}-1} \inf_{B_{m} \ni x} \mathcal{M}_{r}\omega(x) \\
    &\nonumber \hspace{6cm} \times \sum_{M=0}^k 2^{-M d_2/2} \left(\sum_{n=1}^{N_M} \|\chi_{V_{m,n}^{M}} f\|_{L^2} \right)^2 \int_{1/2}^2 dt \Bigg]^{1/2} \\ 
    &\nonumber \leq C k^{1/2} 2^{-\gamma k N} 2^{-j/2} 2^{(j-k)N} 2^{k Q(1-1/q)} 2^{k Q(1/q-1/2)} 2^{k d_2/2} \left(\sum_m \int_{S_m} |f(x)|^2 \mathcal{M}_{r}\omega(x) \, dx \right)^{1/2} \\
    &\nonumber \leq C 2^{-j} 2^{(j-k)(N+1/2)} 2^{-\gamma k N} 2^{k (Q/2+d_2/2+1/2+\epsilon)} \left(\int_{\mathbb{R}^d} |f(x)|^2 \mathcal{M}_{r}\omega(x) \, dx \right)^{1/2} ,
\end{align}
for some $\epsilon>0$ and provided $N>0$.

\medskip
\noindent Estimate of $E_{13}(k):$
In view of the decomposition \eqref{Decomposition the operator into nu prime} we have
\begin{align*}
    E_{13}(k) &\leq C \sum_{M=k+1}^{\infty} \sum_{\ell=0}^{j} \Bigg( \sum_m \|\chi_{B_m} \omega\|_{L^r} \\
    &\hspace{2cm} \times \sum_{\nu=0}^{\nu_0} \int_{I_{\nu}} \Bigg(\sum_{\nu' = \nu- 2^{\ell+6}}^{\nu+ 2^{\ell+6}} \|\chi_{B_m} (\psi_{j, \ell} \phi_{j, k})_{t, M}(\mathcal{L}, T) \Omega_{\nu'}(\mathcal{\sqrt{L}}) \chi_{S_m} f \|_{L^{q'}} \Bigg)^2 \, dt \Bigg)^{1/2} .
\end{align*}
Estimating similarly as in \eqref{Estimate of L2 to Lq prime estimate with LT} and \eqref{L2 to Lq restriction estimate in E11k} applying Proposition \ref{Proposition: Restriction Estimate} and \eqref{L2 norm of psi phi} in this case we get
\begin{align*}
    & \|\chi_{B_m} (\psi_{j, \ell} \phi_{j, k})_{t, M}(\mathcal{L}, T) \Omega_{\nu'}(\mathcal{\sqrt{L}}) \chi_{S_m} f \|_{L^{q'}} \\
    &\leq C (t(1+2^{\ell+2-j}))^{d(1/q-1/2)} 2^{-M d_2(1/q-1/2)} \|(\psi_{j, \ell} \phi_{j, k})((1+2^{\ell+2-j}) \cdot)\|_{L^{2}} \|\Omega_{\nu'}(\mathcal{\sqrt{L}}) \chi_{S_m} f\|_{L^2} \\
    & \leq C |B_m|^{(1/2-1/q)} 2^{kQ(1/q-1/2)} 2^{-M d_2(1/q-1/2)} 2^{-j/2} 2^{(j-k)N} 2^{-\ell N} \|\Omega_{\nu'}(\mathcal{\sqrt{L}}) \chi_{S_m} f\|_{L^2} ,
\end{align*}
where in the last inequality we have also used $t \sim 1$, $2^{\ell-j} \leq 1$  and $|B_m| \sim 2^{k Q}$.

Consequently, similar to \eqref{Final estimate of E1 for point bigger} with the help of the above estimate and using the estimates \eqref{Estimate of weight in terms of original maximal function}, \eqref{Estimate of nu nu prime} yields
\begin{align}
\label{Final estimate of E13k}
    E_{13}(k) &\leq C 2^{-j} 2^{(j-k)N} 2^{kQ(1/q-1/2)} \sum_{M=k+1}^{\infty} 2^{-M d_2(1/q-1/2)} \sum_{\ell=0}^{j} 2^{-\ell (N-1)} \left(\sum_m \int_{S_m} |f(x)|^2 \mathcal{M}_{r}\omega(x) \, dx \right)^{1/2} \\
    &\nonumber \leq C 2^{-j} 2^{(j-k)N} 2^{kd(1/q-1/2)} \left(\int_{\mathbb{R}^d} |f(x)|^2 \mathcal{M}_{r}\omega(x) \, dx \right)^{1/2} ,
\end{align}
provided $N>1$.

Combining all the four estimates \eqref{Final estimate of E1 for point bigger}, \eqref{Final estimate of E11k}, \eqref{Final estimate of E12k} and \eqref{Final estimate of E13k} along with \eqref{Writing E1 as sum of three parts} for $N>1$ we obtain
\begin{align}
\label{Final estimate of E1k}
    E_1(k) &\leq C 2^{-j} 2^{(j-k)N} 2^{kd(1/q-1/2)} \left(\int_{\mathbb{R}^d} |f(x)|^2 \mathcal{M}_{r}\omega(x) \, dx \right)^{1/2} \\
    &\nonumber + C 2^{-j} 2^{(j-k)N} 2^{kd(1/q-1/2)} 2^{C'' \gamma k + k \epsilon} \left(\int_{\mathbb{R}^d} |f(x)|^2 \mathcal{M}_{r}^{|\cdot|}\omega(x) \, dx \right)^{1/2} \\
    &\nonumber + C 2^{-j} 2^{(j-k)(N+1/2)} 2^{-\gamma k N} 2^{k (Q/2+d_2/2+1/2+\epsilon)} \left(\int_{\mathbb{R}^d} |f(x)|^2 \mathcal{M}_{r}\omega(x) \, dx \right)^{1/2} .
\end{align}
Hence, plunging the estimates of $E_1(k)$ \eqref{Final estimate of E1k} and $E_2(k)$ \eqref{Final estimate of E2k} into \eqref{Decompositing into sum of E1k and E2k} provides
\begin{align*}
    & \left(\int_{1/2}^2 \left\langle |\phi_{j, k}(\sqrt{\mathcal{L}}/t)f|^2, \omega \right\rangle \, dt \right)^{1/2} \\
    &\leq C \Big[2^{-j} 2^{(j-k)N} 2^{kd(1/q-1/2)} + 2^{-j} 2^{(j-k)(N+1/2)} 2^{-\gamma k N} 2^{k (Q/2+d_2/2+1/2+\epsilon)} + 2^{-j} 2^{k[Q(1/q-1/2)-N+1]} \Big] \\
    & \times \left(\int_{\mathbb{R}^d} |f(x)|^2 \mathcal{M}_{r}\omega(x) \, dx \right)^{1/2} + C 2^{-j} 2^{(j-k)N} 2^{kd(1/q-1/2)} 2^{C'' \gamma k + k \epsilon} \left(\int_{\mathbb{R}^d} |f(x)|^2 \mathcal{M}_{r}^{|\cdot|}\omega(x) \, dx \right)^{1/2} .
\end{align*}
Consequently, putting the above estimate into \eqref{First estimate of gj loc} we get
\begin{align*}
    & \left(\int_{\mathbb{R}^d} |\mathfrak{S}_{j, \mathrm{loc}}^{\phi}(\mathcal{L})f(x)|^2 \omega(x) \, dx \right)^{1/2} \\
    &\leq C \Big[2^{-j+j N} \sum_{k \geq j} 2^{-k[N-d(1/q-1/2)]} + 2^{-j+j (N+1/2)} \sum_{k \geq j} 2^{-k[(N+1/2)+\gamma N-(Q/2+d_2/2+1/2+\epsilon)]} \\
    &\hspace{2cm} + 2^{-j} \sum_{k \geq j} 2^{-k[N-Q(1/q-1/2)-1]} \Big] \left(\int_{\mathbb{R}^d} |f(x)|^2 \mathcal{M}_{r}\omega(x) \, dx \right)^{1/2} \\
    &\hspace{2cm} + C 2^{-j+j N} \sum_{k \geq j} 2^{-k[N-d(1/q-1/2)-C'' \gamma-\epsilon]} \left(\int_{\mathbb{R}^d} |f(x)|^2 \mathcal{M}_{r}^{|\cdot|}\omega(x) \, dx \right)^{1/2} \\
    &\leq C \Big[2^{j[d(1/q-1/2)-1]} + 2^{-j\gamma N} 2^{j(Q/2+d_2/2-1/2+\epsilon)} + 2^{-j N} 2^{jQ(1/q-1/2)} \Big] \left(\int_{\mathbb{R}^d} |f(x)|^2 \mathcal{M}_{r}\omega(x) \, dx \right)^{1/2} \\
    &\hspace{2cm} + C 2^{j[d(1/q-1/2)-1+C'' \gamma+\epsilon]} \left(\int_{\mathbb{R}^d} |f(x)|^2 \mathcal{M}_{r}^{|\cdot|}\omega(x) \, dx \right)^{1/2} \\
    &\leq C 2^{j[d(1/q-1/2)-1]} \left(\int_{\mathbb{R}^d} |f(x)|^2 \mathcal{M}_{r}\omega(x) \, dx \right)^{\frac{1}{2}} + C 2^{j[d(1/q-1/2)-1+\epsilon']} \left(\int_{\mathbb{R}^d} |f(x)|^2 \mathcal{M}_{r}^{|\cdot|}\omega(x) \, dx \right)^{\frac{1}{2}} ,
\end{align*}
for some $\epsilon'>0$ by choosing $\gamma>0$ sufficiently small and choosing $N>0$ sufficiently large.

From the above estimate the Lemma \ref{Lemma: Weighted L2 estimate for square function} follows immediately.
\end{proof}

In Proposition \ref{Proposition: Local square function estimate Grushin} we have proved local square function estimate, that is, when $t \in [1/2, 2]$. Next we consider the global version of this square function, that is, when $t \in (0, \infty)$. This will be needed in the proof of Theorem \ref{Theorem: Maximal Bochner-Riesz Grushin} and Theorem \ref{Theorem: Stein square function Grushin}. The global square function with localized frequency is defined by
\begin{align}
\label{Definition: Global square function Grushin}
    \mathfrak{S}_{j}^{\phi}(\mathcal{L})f(x) &= \left(\int_{0}^{\infty} \left|\phi \left(2^j \left(1-\frac{\mathcal{L}}{t^2} \right) \right)f(x) \right|^2 \, \frac{dt}{t} \right)^{1/2} .
\end{align}
In the following we show that, $\mathfrak{S}_{j}^{\phi}(\mathcal{L})$ satisfies same quantitative $L^p$estimate as of $\mathfrak{S}_{j, \mathrm{loc}}^{\phi}(\mathcal{L})$. In fact we have the following result.

\begin{proposition}
\label{Proposition: Global square function estimate Grushin}
Let $\mathfrak{p}_{d_1, d_2}' \leq p<\infty$. Then whenever $\alpha>\alpha_d(p)$ we have
\begin{align}
\label{Square function estimate for p biggar than infinity}
    \|\mathfrak{S}_{j}^{\phi}(\mathcal{L})f\|_{L^p} &\lesssim 2^{j(\alpha-1/2)} \|f\|_{L^p} ,
\end{align}
and
\begin{align}
\label{Square function estimate for p=2 case}
    \|\mathfrak{S}_{j}^{\phi}(\mathcal{L})f\|_{L^2} &\lesssim 2^{-j/2} \|f\|_{L^2} .
\end{align}
    
\end{proposition}

The above proposition can be proved using the same idea as of \cite[Proposition 4.2]{Guo_Roos_Yung_Sharp_Variation_2020}. For completeness we present the proof in the Appendix \ref{Appendix}.

\medskip
Next we consider the discrete version of the local square function with localized frequency, which will be used in the proof of Theorem \ref{Theorem: Bochner-Riesz main theorem Grushin}. Let $\phi$ be as in \eqref{Definition: Local square function Grushin}. Corresponding to this $\phi$ and for $j \geq 2$, we define the discrete square function by
\begin{align}
\label{Discrete square function definition}
    \mathfrak{D}_{j}^{\phi}(\mathcal{L})f(x) &= \left(\sum_{\nu \in 2^{-j} \mathbb{Z} \cap [0,2]} |\phi(2^j(\nu-\mathcal{L}))f(x)|^2 \right)^{1/2} .
\end{align}
As an another application of Proposition \ref{Proposition: Local square function estimate Grushin} we get the $L^p$-boundedness of the discrete square function $\mathfrak{D}_{j}^{\phi}(\mathcal{L})$. In fact, we have the following result.

\begin{proposition}
\label{Proposition: Discrete square function estimate}
Let $\mathfrak{p}_{d_1, d_2}' \leq p <\infty$. Then whenever $\alpha>\alpha_d(p)$ we have
\begin{align*}
    \|\mathfrak{D}_{j}^{\phi}(\mathcal{L})f\|_{L^p} &\lesssim 2^{j \alpha} \|f\|_{L^p} .
\end{align*}
Moreover,
\begin{align*}
    \|\mathfrak{D}_{j}^{\phi}(\mathcal{L})f\|_{L^2} &\lesssim \|f\|_{L^2} .
\end{align*}    
\end{proposition}

\begin{proof}
Let us start with the proof of $p=2$ case. We set $\phi_{j,\nu}(\eta)=\phi(2^j (\nu-\eta))$. Using the spectral decomposition of $\mathcal{L}$ and the support of $\phi_{j, \nu}$ we get
\begin{align}
\label{Estimate of the discrete square function for f in L2 case}
    \|\mathfrak{D}_{j}^{\phi}(\mathcal{L})f\|_{L^2}^2 &= \sum_{\nu \in 2^{-j} \mathbb{Z} \cap [0,2]} \|\phi_{j, \nu}(\mathcal{L})f\|_{L^{2}}^2 \\
    &\nonumber =\frac{1}{(2\pi)^{2d_2}} \sum_{\nu \in 2^{-j} \mathbb{Z} \cap [0,2]} \int_{\mathbb{R}^{d_2}} \sum_{k=0}^{\infty} |\phi_{j, \nu}([k]|\lambda|)|^2 \|P_k^{\lambda} f^{\lambda}\|_{L^2}^2 \, d\lambda \\
    &\nonumber \leq C \int_{\mathbb{R}^{d_2}} \sum_{\nu \in 2^{-j} \mathbb{Z} \cap [0,2]} \sum_{k \in \mathbb{N} :\ \nu-2^{-j} \leq [k]|\lambda| \leq \nu+ 2^{-j}} \|P_k^{\lambda} f^{\lambda}\|_{L^2}^2 \, d\lambda \\
    &\nonumber \leq C \int_{\mathbb{R}^{d_2}} \sum_{k=0}^{\infty} \|P_k^{\lambda} f^{\lambda}\|_{L^2}^2 \, d\lambda \\
    &\nonumber \leq C \|f\|_{L^2}^2 .
\end{align}
Next we move to the case $\mathfrak{p}_{d_1, d_2}' \leq p < \infty$. First we divide the interval $[0,2]$ as $[0,2] = [0, 4\delta] \cup [4\delta, 2]$ and decompose $[4\delta, 2]$ as follows
\begin{align}
\label{Decomposition of interval into two and further}
    [4\delta, 2] & = \bigcup_{\ell=-1}^{\ell_0} I_{\ell} ,
\end{align}
where $I_{\ell}= [2^{-\ell-1}, 2^{-\ell}] \cap [4\delta, 2]$ and $\ell_0+1$ is the smallest non-negative integer such that $[2^{-\ell_0-1}, 2^{-\ell_0}] \cap [4\delta, 2] = \emptyset$.

Therefore in view of the above decomposition we have
\begin{align}
\label{Decompositing the interval 01 into dyadically}
    \mathfrak{D}_{\delta}^{\phi}(\mathcal{L})f(x) &\leq \left( \sum_{\nu \in \delta \mathbb{Z} \cap [0, 4\delta]} |\phi_{\delta, \nu}(\mathcal{L})f(x)|^2 \right)^{1/2} + \sum_{\ell=-1}^{\ell_0} \left( \sum_{\nu \in \delta \mathbb{Z} \cap I_{\ell}} |\phi_{\delta, \nu}(\mathcal{L})f(x)|^2 \right)^{1/2} .
\end{align}
Let us first estimate the second term in the right hand side of the above expression. For the case $\ell=0$, similarly as in \cite[Lemma 2.3]{Jeong_Lee_Vargas_Bilinear_Bochner_Riesz_2018} we obtain
\begin{align*}
    & \left(\sum_{\nu \in \delta \mathbb{Z} \cap I_0} \left|\phi\left(\frac{\nu-\mathcal{L}}{\delta} \right)f(x) \right|^2 \right)^{1/2} \\
    &\leq \delta^{-\frac{1}{2}} \left[ \left( \int_{1/2}^{2} \left| \phi\left(\frac{t-\mathcal{L}}{\delta} \right)f(x) \right|^2 \, dt \right)^{1/2} + \left( \int_{1/2}^{2} \left| \phi'\left(\frac{t-\mathcal{L}}{\delta} \right)f(x,u) \right|^2 \, dt \right)^{1/2} \right] .
\end{align*}
Since $\phi$ is $C_c^{\infty}$ and so does $\phi'$. Therefore applying Proposition \ref{Proposition: Local square function estimate Grushin} for $\phi$ and $\phi'$, whenever $\mathfrak{p}_{d_1, d_2}' \leq p<\infty$ and $\alpha>\alpha_d(p)$,
\begin{align}
 \label{Estimate of square function for k zero}
    \left\|\left(\sum_{\nu \in \delta \mathbb{Z} \cap I_0} \left|\phi\left(\frac{\nu-\mathcal{L}}{\delta} \right)f \right|^2 \right)^{1/2} \right\|_{L^{p}} &\leq C \delta^{-\frac{1}{2}} \delta^{\frac{1}{2}-\alpha} \|f\|_{L^{p}} = C \delta^{-\alpha} \|f\|_{L^{p}} .
\end{align}
Now we estimate the second term in the right hand side of \eqref{Decompositing the interval 01 into dyadically} for $\ell=-1,1, \ldots, \ell_0$. Let us calculate the following. Using the spectral decomposition of $\mathcal{L}$ we have
\begin{align}
\label{Dilation for Phij, beta}
    & \phi_{2^{\ell} \delta, 2^{\ell}\nu}(\mathcal{L}) (\delta_{2^{\ell/2}} f)(\delta_{2^{-\ell/2}}x) \\
    &\nonumber = \frac{1}{(2\pi)^{d_2}} \int_{\mathbb{R}^{d_2}} \int_{\mathbb{R}^{d_1}} \int_{\mathbb{R}^{d_2}} \sum_{k=0}^{\infty} \phi(\delta^{-1} 2^{-\ell}(2^{\ell} \nu-[k]|\lambda|)) \sum_{|\mu|=k} \Phi_{\mu}^{\lambda}(2^{-\ell/2} x') \Phi_{\mu}^{\lambda}(y') e^{-i \lambda \cdot y''} \\
    &\nonumber \hspace{8cm} f(2^{\ell/2} y', 2^{\ell} y'') e^{i \lambda \cdot 2^{-\ell} x''} \, dy' \, dy'' \, d\lambda \\
    &\nonumber = \frac{2^{-\ell Q/2}}{(2\pi)^{d_2}} \int_{\mathbb{R}^{d_2}} \int_{\mathbb{R}^{d_1}} \int_{\mathbb{R}^{d_2}} \sum_{k=0}^{\infty} \phi(\delta^{-1} 2^{-\ell}(2^{\ell} \nu-[k]|\lambda|)) \sum_{|\mu|=k} \Phi_{\mu}^{\lambda}(2^{-\ell/2} x') \Phi_{\mu}^{\lambda}(2^{-\ell/2} y') e^{-i \lambda \cdot 2^{-\ell} y''} \\
    &\nonumber \hspace{8cm} f(y', y'') e^{i \lambda \cdot 2^{-\ell} x''} \, dy' \, dy'' \, d\lambda \\
    &\nonumber = \frac{2^{-\ell(Q/2-d_2)}}{(2\pi)^{d_2}} \int_{\mathbb{R}^{d_2}} \int_{\mathbb{R}^{d_1}} \int_{\mathbb{R}^{d_2}} \sum_{k=0}^{\infty} \phi(\delta^{-1}(\nu-[k]|\lambda|)) \sum_{|\mu|=k} \Phi_{\mu}^{2^{\ell}\lambda}(2^{-\ell/2} x') \Phi_{\mu}^{2^{\ell} \lambda}(2^{-\ell/2} y') e^{-i \lambda \cdot y''} \\
    &\nonumber \hspace{8cm} f(y', y'') e^{i \lambda \cdot x''} \, dy' \, dy'' \, d\lambda \\
    &\nonumber = \frac{2^{-\ell(Q/2-d_2)}}{(2\pi)^{d_2}} \int_{\mathbb{R}^{d_2}} \int_{\mathbb{R}^{d_1}} \int_{\mathbb{R}^{d_2}} \sum_{k=0}^{\infty} \phi(\delta^{-1}(\nu-[k]|\lambda|)) 2^{\ell d_1/2} \sum_{|\mu|=k} \Phi_{\mu}^{\lambda}(x') \Phi_{\mu}^{\lambda}(y') e^{-i \lambda \cdot y''} \\
    &\nonumber \hspace{8cm} f(y', y'') e^{i \lambda \cdot x''} \, dy' \, dy'' \, d\lambda \\
    &\nonumber= \phi_{\delta, \nu}(\mathcal{L}) f(x) ,
\end{align}
where we have used the following facts: 
\begin{align*}
    \Phi_{\mu}^{2^{\ell} \lambda}(2^{-\ell/2} x') &= (2^{\ell} |\lambda|)^{d_1/4} \Phi_{\mu}(2^{\ell/2} |\lambda|^{1/2} 2^{-\ell/2} x') = 2^{\ell d_1/4} \Phi_{\mu}^{\lambda}(x') .
\end{align*}
Therefore using \eqref{Dilation for Phij, beta} and \eqref{Estimate of square function for k zero} for $\mathfrak{p}_{d_1, d_2}' \leq p<\infty$, $\alpha>\alpha_d(p)$ and since $2^k \delta \leq 1/4$ for $k \geq -1$, we obtain
\begin{align}
\label{Estimate for the other ks}
    \left\|\left( \sum_{\nu \in \delta \mathbb{Z} \cap I_{\ell}} |\phi_{\delta, \nu}(\mathcal{L})f|^2 \right)^{1/2} \right\|_{L^{p}} &= \left\|\left( \sum_{\nu \in \delta \mathbb{Z} \cap I_{\ell}} |\phi_{2^{\ell} \delta, 2^{\ell}\nu}(\mathcal{L}) (\delta_{2^{\ell/2}} f)(\delta_{2^{-\ell/2}}\cdot)|^2 \right)^{1/2} \right\|_{L^{p}} \\
    &\nonumber= 2^{\frac{\ell Q}{2p}} \left\|\left( \sum_{\nu \in 2^{\ell} \delta \mathbb{Z} \cap I_0} |\phi_{2^{\ell} \delta, \nu}(\mathcal{L}) (\delta_{2^{\ell/2}} f)|^2 \right)^{1/2} \right\|_{L^{p}} \\
    &\nonumber\leq C 2^{\frac{\ell Q}{2p}} \delta^{-\alpha} 2^{-\ell \alpha} \|\delta_{2^{\ell/2}} f\|_{L^{p}} \\
    &\nonumber\leq C \delta^{-\alpha} 2^{-\ell \alpha} \|f\|_{L^{p}} .
\end{align}
Since $\mathfrak{p}_{d_1, d_2}' \leq p<\infty$, we have $\alpha>\alpha_d(p)>0$. So that using the above estimate and \eqref{Estimate of square function for k zero} we get
\begin{align}
\label{Estimte of square function when k is there}
    \sum_{\ell=-1}^{\ell_0} \left\| \left( \sum_{\nu \in \delta \mathbb{Z} \cap I_{\ell}} |\phi_{\delta, \nu}(\mathcal{L})f|^2 \right)^{1/2} \right\|_{L^{p}} &\leq C \sum_{\ell=-1}^{\ell_0} \delta^{-\alpha} 2^{-\ell \alpha} \|f\|_{L^{p}} \\
    &\nonumber \leq C \delta^{-\alpha} \|f\|_{L^{p}} .
\end{align}
Hence it remains to estimate the first factor in the right hand side of \eqref{Decompositing the interval 01 into dyadically}. Since in this case $0\leq \nu \leq 4\delta$, so that $\supp \phi_{\delta, \nu} \subseteq [0, 4\delta]$. Therefore for any $N>0$, Proposition \ref{Proposition: Pointwise kernel estimate for linear kernel} yields
\begin{align*}
    |\mathcal{K}_{\phi_{\delta, \nu}}(x,y)| &\leq C |B(x, (4\delta)^{-1/2})|^{-1} (1+\delta^{1/2} \varrho(x,y))^{-N} .
\end{align*}
The above estimate immediately tells that whenever $0\leq \nu \leq 4\delta$, from Lemma \ref{Lemma: distance weight integral} for $N>Q$ we have
\begin{align*}
    \sup_x \|\mathcal{K}_{\phi_{\delta, \nu}}(x, \cdot)\|_{L^1} \leq C .
\end{align*}
Similarly we also have
\begin{align*}
    \sup_y \|\mathcal{K}_{\phi_{\delta, \nu}}(\cdot, y)\|_{L^1} \leq C .
\end{align*}
Then an application of Schur's lemma gives
\begin{align*}
    \|\phi_{\delta, \nu}(\mathcal{L})f\|_{L^{p}} \leq C \|f\|_{L^{p}} .
\end{align*}
Since the number of terms such that $\nu \in \delta \mathbb{Z} \cap [0, 4\delta]$ is bounded, we can conclude that
\begin{align}
\label{Estimate of square function when nu is near zero}
    \left\|\Bigg( \sum_{\nu \in \delta \mathbb{Z} \cap [0, 4\delta]} |\phi_{\delta, \nu}(\mathcal{L})f|^2 \Bigg)^{1/2} \right\|_{L^{p}} &\leq C \|f\|_{L^{p}} .
\end{align}
Combining the estimates \eqref{Estimte of square function when k is there} and \eqref{Estimate of square function when nu is near zero} completes the proof for the case $\mathfrak{p}_{d_1, d_2}' \leq p<\infty$.
\end{proof}

\section{Maximal Bochner-Riesz means and Bochner-Riesz square function for \texorpdfstring{$\mathcal{L}$}{}}
\label{Section: Maximal and square function}

In this section we prove Theorem \ref{Theorem: Maximal Bochner-Riesz Grushin} and \ref{Theorem: Stein square function Grushin}. The main ingredient for the proof of this two theorems is Proposition \ref{Proposition: Global square function estimate Grushin}. We use ideas from our previous paper on M\'etivier groups \cite{Singh_Steins_Square_function_2026}.

\subsection{Proof of Theorem \ref{Theorem: Maximal Bochner-Riesz Grushin}}
First note that sharpness of the Theorem for $p=2$ and part (1) follows from the corresponding sharpness of Theorem \ref{Theorem: Bochner-Riesz old result}. For the range $\mathfrak{p}_{d_1, d_2}' \leq p<\infty$ or $p=2$ we prove Theorem \ref{Theorem: Maximal Bochner-Riesz Grushin} using Proposition \ref{Proposition: Global square function estimate Grushin}, at $p=\infty$ required result follows from $L^1$-kernel estimate (Proposition \ref{Proposition: L1 kernel estimate sharp}), while for the range $1<p<2$, we show that boundedness of $S_*^{\alpha}(\mathcal{L})$ follows, once we have the corresponding boundedness result for $\mathfrak{S}^{\alpha}(\mathcal{L})$. And the remaining range can be obtained by interpolating between the two instances $p=2$ and $p=\mathfrak{p}_{d_1, d_2}'$.

\medskip
We have the following well known identity from Stein-Weiss \cite[p. 278]{Stein_Weiss_Fourier_Analysis_book}: for $\alpha>0$,
\begin{align}
\label{Stein_Weiss expression}
    \left(1-\frac{\eta}{R^2} \right)^{\alpha} &= C_{\alpha, \beta} R^{-2\alpha} \int_{\sqrt{\eta}}^{R} (R^2-t^2)^{\alpha-\beta-1} t^{2\beta+1} \left(1-\frac{\eta}{t^2} \right)^{\beta} \, dt ,\quad \quad \text{for} \quad \eta>0 ,
\end{align}
Therefore from \eqref{Stein_Weiss expression} and using the spectral theory of Grushin operator we obtain
\begin{align*}
    S_R^{\alpha}(\mathcal{L})f(x) &= C_{\alpha, \beta} R^{-2\alpha} \int_{0}^{R} (R^2-t^2)^{\alpha-\beta-1} t^{2\beta+1} S_t^{\beta}(\mathcal{L})f(x) \, dt .
\end{align*}
Following the argument of Stein-Weiss \cite[p. 279]{Stein_Weiss_Fourier_Analysis_book}, in view of the above expression and applying Cauchy-Schwartz inequality for $\beta>-1/2$ and $\alpha>\beta+1/2$ we get
\begin{align}
\label{Relation of maximal Bochner with Lower Bochner}
    S_*^{\alpha}(\mathcal{L})f(x) &\leq C \sup_{R>0} \left(\frac{1}{R} \int_{0}^R |S_t^{\beta}(\mathcal{L})f(x)|^2 \, dt \right)^{1/2} .
\end{align}
Let $\psi$ be a bump function supported in $(1/4,1/2)$ such that for any $t>0$, it satisfies
\begin{align}
\label{Parition of unity}
    t^{\beta} = \sum_{j \in \mathbb{Z}} 2^{-j \beta} \psi(2^j t) .
\end{align}
Then using the above identity, the Bochner-Riesz multiplier can be decomposed as 
\begin{align}
\label{Dyadic decomposition for Bochner-Riesz means}
    (1-\eta)_{+}^{\beta} &= \psi_0(\eta) + \sum_{j=1}^{\infty} 2^{-j \beta} \psi(2^j (1-\eta)) ,
\end{align}
where $\psi_0 \in C_c^{\infty}(\mathbb{R})$.

Consequently, from \eqref{Relation of maximal Bochner with Lower Bochner} we obtain
\begin{align}
\label{Dyadic decomposition for maximal Bochner}
    \|S_*^{\alpha}(\mathcal{L})f\|_{L^p} &\leq C \left\|\left( \sup_{R>0} \frac{1}{R} \int_0^R \left|\psi_0\left(\frac{\mathcal{L}}{t^2} \right)f \right|^2 \, dt \right)^{1/2} \right\|_{L^p} \\
    &\nonumber \hspace{2cm} + C \sum_{j=1}^{\infty} 2^{-j \beta} \left\|\left( \int_0^{\infty} \left|\psi\left(2^j\left( 1-\frac{\mathcal{L}}{t^2} \right) \right)f \right|^2 \frac{dt}{t} \right)^{1/2} \right\|_{L^p} .
\end{align}
Since $p \geq 2$ and $\psi_0 \in C_c^{\infty}(\mathbb{R})$, using Lemma \ref{Lemma: Maximal function bound for smooth multiplier} yields
\begin{align}
\label{Estimate psi zero tilde}
    \left\|\left( \sup_{R>0} \frac{1}{R} \int_0^R \left|\psi_0\left(\frac{\mathcal{L}}{t^2} \right)f \right|^2 \, dt \right)^{1/2} \right\|_{L^p} &\leq \left\| \sup_{t>0} \left|\psi_0\left( \frac{\mathcal{L}}{t^2} \right)f \right| \right\|_{L^p} \leq \|f\|_{L^p} .
\end{align}
On the other hand, applying Proposition \ref{Proposition: Global square function estimate Grushin} for $\mathfrak{p}_{d_1, d_2}' \leq p<\infty$ or $p=2$ and $\epsilon>0$ we get
\begin{align}
\label{Estimate of dyadic maximal part}
    \left\|\left( \int_0^{\infty} \left|\psi\left(2^j\left( 1-\frac{\mathcal{L}}{t^2} \right) \right)f \right|^2 \frac{dt}{t} \right)^{1/2} \right\|_{L^p} &\leq C 2^{j(\alpha_d(p)+\epsilon-1/2)} \|f\|_{L^p} .
\end{align}
Combining the estimates \eqref{Estimate psi zero tilde}, \eqref{Estimate of dyadic maximal part} and plugging them into \eqref{Dyadic decomposition for maximal Bochner} for $\mathfrak{p}_{d_1, d_2}' \leq p<\infty$ or $p=2$ whenever $\alpha>\alpha_d(p)$ we obtain
\begin{align*}
    \|S_*^{\alpha}(\mathcal{L})f\|_{L^p} & \leq C \|f\|_{L^p} + C \sum_{j=1}^{\infty} 2^{-j (\alpha-1/2)} 2^{j(\alpha_d(p)+\epsilon-1/2)} \|f\|_{L^p} \\
    &\leq C \|f\|_{L^p} ,
\end{align*}
provided we choose $\epsilon>0$ sufficiently small such that $\alpha>\alpha_d(p)+\epsilon$.

This completes the proof of Theorem \ref{Theorem: Maximal Bochner-Riesz Grushin} when $\mathfrak{p}_{d_1, d_2}' \leq p<\infty$ or $p=2$.

Now we move to the case $p=\infty$. From \eqref{Dyadic decomposition for Bochner-Riesz means} we have
\begin{align}
\label{Triangle ineq at infinity}
    \|S_*^{\alpha}(\mathcal{L})f\|_{L^{\infty}} &\leq \Big\|\sup_{t>0}|\psi_0(t^{-2}\mathcal{L})f| \Big\|_{L^{\infty}} + \sum_{j=1}^{\infty} 2^{-j \alpha} \Big\|\sup_{t>0}|\psi(2^j(1-t^{-2}\mathcal{L}))f| \Big\|_{L^{\infty}} .
\end{align}
Since $\psi_0 \in C_c^{\infty}(\mathbb{R})$, in view of Lemma \ref{Lemma: Maximal function bound for smooth multiplier} we get
\begin{align}
\label{At infinity estimate of psi0}
    \Big\|\sup_{t>0}|\psi_0(t^{-2}\mathcal{L})f| \Big\|_{L^{\infty}} &\leq C \|f\|_{L^{\infty}} .
\end{align}
Write
\begin{align*}
    \Psi_{j,t}(\lambda) &:= \psi(2^j(1-t^{-2}\lambda)) .
\end{align*}
Then $\supp \Psi_{j,t} \subset [t^2 (1-2^{-j-1}), t^2 (1-2^{-j-2})]$. Applying Proposition \ref{Proposition: L1 kernel estimate sharp} yields
\begin{align*}
    |\Psi_{j,t}(\mathcal{L})f(x)| &\leq \|f\|_{L^{\infty}} \int_{\mathbb{R}^d} |\mathcal{K}_{\Psi_{j,t}(\mathcal{L})}(x,y)| \, dy \\
    &\leq C \|f\|_{L^{\infty}} \|\Psi_{j,t}(t^2 (1-2^{-j-2}) \cdot)\|_{L^2_{d/2+\epsilon}} \\
    &\leq C 2^{j[\frac{d-1}{2}+\epsilon]} \|f\|_{L^{\infty}} .
\end{align*}
for some $\epsilon>0$.

Consequently, for $\alpha>(d-1)/2$ we get
\begin{align}
\label{At infinity estimate of psij}
    \sum_{j=1}^{\infty} 2^{-j \alpha} \Big\|\sup_{t>0}|\psi(2^j(1-t^{-2}\mathcal{L}))f| \Big\|_{L^{\infty}} &\leq C \sum_{j=1}^{\infty} 2^{-j \alpha} 2^{j[\frac{d-1}{2}+\epsilon]} \|f\|_{L^{\infty}} \\
    &\nonumber \leq C \|f\|_{L^{\infty}} ,
\end{align}
provided we choose $\epsilon>0$ sufficiently small such that $\alpha>(d-1)/2+\epsilon$.

Combining the above two estimates \eqref{At infinity estimate of psi0}, \eqref{At infinity estimate of psij} and plugging into \eqref{Triangle ineq at infinity} we obtain the required conclusion for $p=\infty$.

\medskip
Now in order to obtain the boundedness for the remaining range $1<p<2$, we use the following result. Similar to \cite[\S 4, proof of Theorem 1.9]{Singh_Steins_Square_function_2026} for any bounded Borel function $F : \mathbb{R} \to \mathbb{C}$ and any $\beta>0$, we have
\begin{align}
\label{Maximal spectral multi dominate by square function}
    \sup_{t>0} |F(t \mathcal{L})f(x)| &\leq C \|F \circ \exp\|_{L^2_{\beta}(\mathbb{R})} \mathfrak{S}^{\beta}(\mathcal{L})f(x) .
\end{align}
In particular, let us take $F(\lambda)=(1-\lambda)_{+}^{\alpha}$. Choose $\eta \in C^{\infty}(\mathbb{R}_{+})$ such that $\eta(\lambda)=1$ if $\lambda \leq 1/2$ and $\eta(\lambda)=0$ for $\lambda \geq 3/4$. Define
\begin{align*}
    F^{\mathrm{low}}(\lambda) := \eta(\lambda) F(\lambda) \quad \text{and} \quad 
    F^{\mathrm{high}}(\lambda) := (1-\eta(\lambda)) F(\lambda) .
\end{align*}
Note that $F^{\mathrm{low}}$ is smooth and compactly supported on $\mathbb{R}_{+}$, and extends to a smooth and compactly supported function on $\mathbb{R}$. Consequently, applying Lemma \ref{Lemma: Maximal function bound for smooth multiplier} for $1<p\leq \infty$ yields 
\begin{align}
\label{Low part estimate}
    \Big\|\sup_{R>0}|F^{\mathrm{low}}(R^{-2}\mathcal{L})f| \Big\|_{L^p} &\leq C \|f\|_{L^p} .
\end{align}
%$\sup_{R>0}|F^{\mathrm{low}}(R^{-2}\mathcal{L})f|$ is bounded on $L^p(\mathbb{R}^d)$ for .

In order to estimate the other part, let us write
\begin{align*}
    g_{\alpha}(x) &= F^{\mathrm{high}}(e^x) = (1-\eta(e^x)) F(e^x) .
\end{align*}
Then one can show that $g_{\alpha} \in L^2_{\beta}(\mathbb{R})$ for $\alpha >\beta-1/2$ (see \cite[proof of Corollary 2.8]{Mauceri_Meda_Multipliers_Stratified_groups_1990}). Therefore $F^{\mathrm{high}} \circ \exp \in L^2_{\beta}(\mathbb{R})$ provided $\alpha>\beta-1/2$. Consequently, \eqref{Maximal spectral multi dominate by square function} gives
\begin{align}
\label{High part estimate}
    \Big\|\sup_{R>0}|F^{\mathrm{high}}(R^{-2}\mathcal{L})f| \Big\|_{L^p} &\leq C \|\mathfrak{S}^{\beta}(\mathcal{L})f\|_{L^p} .
\end{align}
For a moment, let us assume Theorem \ref{Theorem: Stein square function Grushin} to be true. Then combining \eqref{Low part estimate} and \eqref{High part estimate}, and using part (3) of Theorem \ref{Theorem: Stein square function Grushin}, for $1<p\leq 2$ whenever $\alpha>d(\frac{1}{p}-\frac{1}{2})$ we obtain
\begin{align*}
    \|S^{\alpha}_{*}(\mathcal{L})f\|_{L^p} &\leq C \|f\|_{L^p} .
\end{align*}
This completes the proof of Theorem \ref{Theorem: Maximal Bochner-Riesz Grushin} upon assuming Theorem \ref{Theorem: Stein square function Grushin}. \qed

\medskip
Next we prove Theorem \ref{Theorem: Stein square function Grushin}.

\subsection{Proof of Theorem \ref{Theorem: Stein square function Grushin}}
Similarly as in Theorem \ref{Theorem: Maximal Bochner-Riesz Grushin}, we show that $L^p$-boundedness of $\mathfrak{S}^{\alpha}(\mathcal{L})$ for the range $\mathfrak{p}_{d_1, d_2}' \leq p<\infty$, is follows from Proposition \ref{Proposition: Global square function estimate Grushin}. While for $p=2$, we use the idea due to Stein \cite[p. 278]{Stein_Weiss_Fourier_Analysis_book}. On the other hand, at $p=1$, using the \emph{weighted Plancherel estimates} (Proposition \ref{Prop: Weighted Plancherel using weight and distance Grushin}) we prove that $\mathfrak{S}^{\alpha}(\mathcal{L})$ is weak type $(1,1)$ with smoothness parameter in terms of the topological dimension, and then interpolating between this result with $p=2$ we get the result for the range $p \in (1,2)$. Finally again interpolating between the two instances of $p=2$ and $p=\mathfrak{p}_{d_1, d_2}'$ we obtain the remaining range.

Let $\psi$ be as in \eqref{Parition of unity}. First note that $t \frac{\partial}{\partial t} (1-\frac{\eta}{t^2})_{+}^{\alpha} = 2\alpha \frac{\eta}{t^2} (1-\frac{\eta}{t^2})_{+}^{\alpha-1}$. Consequently, we can write
\begin{align*}
    \frac{\eta}{t^2} \left(1-\frac{\eta}{t^2} \right)_{+}^{\alpha-1} &= \sum_{j=0}^{\infty} 2^{-j(\alpha-1)} \psi \left(2^j \left(1-\frac{\eta}{t^2} \right) \right) + \sum_{j=0}^{\infty} 2^{-j\alpha} \widetilde{\psi}\left(2^j \left(1-\frac{\eta}{t^2} \right) \right) ,
\end{align*}
where $\widetilde{\psi}(s) = s \psi(s)$.

Consequently, since $\alpha>d(\frac{1}{p}-\frac{1}{2})$ applying Proposition \ref{Proposition: Global square function estimate Grushin} for the range $\mathfrak{p}_{d_1, d_2}' \leq p<\infty$ we obtain
\begin{align*}
    \|\mathfrak{S}^{\alpha}(\mathcal{L})f\|_{L^p} &\leq C \sum_{j=0}^{\infty} 2^{-j(\alpha-1)} \|\mathfrak{S}_{j}^{\psi}(\mathcal{L})f\|_{L^p} + \sum_{j=0}^{\infty} 2^{-j \alpha} \|\mathfrak{S}_{j}^{\widetilde{\psi}}(\mathcal{L})f\|_{L^p} \\
    &\leq C \sum_{j=0}^{\infty} 2^{-j(\alpha-1)} 2^{j(\alpha_d(p)+\epsilon-1/2)} \|f\|_{L^p} \\
    &\leq C \|f\|_{L^p} ,
\end{align*}
provided we choose $\epsilon>0$ sufficiently small.

Set $\phi_t^{\alpha}(\eta)=2\alpha \frac{\eta}{t^2} (1-\frac{\eta}{t^2})_{+}^{\alpha-1}$. For $p=2$, using spectral theorem
\begin{align*}
    \|\mathfrak{S}^{\alpha}(\mathcal{L})f\|_{L^2} &= \int_0^{\infty} \int_{\mathbb{R}^{d_2}} \sum_{k=0}^{\infty} |\phi_t^{\alpha}([k]|\lambda|)|^2 \|P_k^{\lambda}f^{\lambda}\|_{L^2(\mathbb{R}^{d_1})}^2 \, d\lambda \, \frac{dt}{t} \\
    &\leq C \int_{\mathbb{R}^{d_2}} \sum_{k=0}^{\infty} \|P_k^{\lambda}f^{\lambda}\|_{L^2(\mathbb{R}^{d_1})}^2 \, d\lambda \\
    &\leq C \|f\|_{L^p} ,
\end{align*}
where we have used the following fact: (see \cite[p. 278]{Stein_Weiss_Fourier_Analysis_book}) for $\alpha>1/2$
\begin{align*}
    \int_0^{\infty} |\phi_t^{\alpha}([k]|\lambda|)|^2 \, \frac{dt}{t} \leq C .
\end{align*}

Next we prove that $\mathfrak{S}^{\alpha}(\mathcal{L})$ is of weak-type $(1,1)$. Following \cite[\S 3, proof of Theorem 1.3, (3.87)]{Singh_Steins_Square_function_2026}, it is enough to prove the following estimate:
\begin{align*}
    \sup_{y \in \mathbb{R}^d, t>0} \int_{\varrho(x,y)\geq t} |K_t^{\alpha}(x, y)| \, dx &\leq C \qquad \text{whenever} \quad \alpha>\frac{d+1}{2} ,
\end{align*}
where
\begin{align*}
    |K_t^{\alpha}(x, y)| &= \sum_{j=-1}^{\infty} \left(\int_{0}^{\infty} |\mathcal{K}_{F^{\alpha}_{R,t,j}(\sqrt{\mathcal{L}})}(x, y)|^2 \, \frac{dR}{R} \right)^{1/2} ,
\end{align*}
and for $\varphi \in C_c^{\infty}([1/4,1])$,
\begin{align}
\label{Definition of F alpha Rtj}
    F^{\alpha}_{R,t, j}(\eta)= \varphi(2^j \eta/R) \, R \frac{\partial}{\partial R} S^{\alpha}_R(\eta^2) (1-e^{-t^2 \eta^2}) .
\end{align}
Decompositing the $t$-integral into dyadically we obtain
\begin{align}
\label{Integral of the kernel on outside}
    \int_{\varrho(x,y)\geq t} |K_t^{\alpha}(x, y)| \, dx &\leq \sum_{j=-1}^{\infty} \sum_{k \in \mathbb{Z}} \int_{\varrho(x,y)\geq t} \left(\int_{2^k}^{2^{k+1}} |\mathcal{K}_{F^{\alpha}_{R,t,j}(\sqrt{\mathcal{L}})}(x, y)|^2 \, \frac{dR}{R} \right)^{1/2} \, dx \\
    &\nonumber =: \sum_{j=-1}^{\infty} \sum_{k \in \mathbb{Z}} J_{j, k} .
\end{align}
From \eqref{Definition of weight}, note that for $R \sim 2^k$, we have $w_{2^{-j}R}(x,y) \sim w_{2^{k-j}}(x,y)$.

Let $\beta, \gamma, \sigma>0$. Applying H\"older's inequality we get
\begin{align}
\label{Estimate of Jjk}
    J_{j, k} &\leq C \left(\int_{\varrho(x,y)\geq t} \int_{2^k}^{2^{k+1}} |(1+2^{-j} R \varrho(x,y))^{\beta+\sigma} (1+ w_{2^{-j}R}(x,y))^{\gamma} \mathcal{K}_{F^{\alpha}_{R,t,j}(\sqrt{\mathcal{L}})}(x, y)|^2 \, \frac{dR}{R} \, dx \right)^{1/2} \\
    &\nonumber \hspace{4cm} \times \left(\int_{\varrho(x,y)\geq t} \frac{dx}{(1+2^{k-j} \varrho(x,y))^{2(\beta+\sigma)} (1+ w_{2^{k-j}}(x,y))^{2\gamma}} \right)^{1/2} \\
    &\nonumber \leq C \left(\int_{2^k}^{2^{k+1}} \int_{\mathbb{R}^d} |(1+2^{-j} R \varrho(x,y))^{\beta+\sigma} (1+ w_{2^{-j}R}(x,y))^{\gamma} \mathcal{K}_{F^{\alpha}_{R,t,j}(\sqrt{\mathcal{L}})}(x, y)|^2 \, dx \, \frac{dR}{R} \right)^{1/2} \\
    &\nonumber \hspace{3cm} \times (1+2^{k-j}t)^{-\beta} \left(\int_{\mathbb{R}^d} \frac{dx}{(1+2^{k-j} \varrho(x,y))^{2\sigma} (1+ w_{2^{k-j}}(x,y))^{2\gamma}} \right)^{1/2} .
\end{align}
Since from \eqref{Definition of F alpha Rtj} we have $\supp{F^{\alpha}_{R,t,j}} \subseteq [2^{-j}R/4, 2^{-j}R]$, using Proposition \ref{Prop: Weighted Plancherel using weight and distance Grushin} for all $\beta, \sigma \geq 0$, $\epsilon>0$, $0\leq \gamma<d_2/2$ we obtain
\begin{align*}
    & \int_{\mathbb{R}^d} |(1+2^{-j} R \varrho(x,y))^{\beta+\sigma} (1+ w_{2^{-j}R}(x,y))^{\gamma} \mathcal{K}_{F^{\alpha}_{R,t,j}(\sqrt{\mathcal{L}})}(x, y)|^2 \, dx \\
    &\leq C |B(y, 2^{j}R^{-1})|^{-1} \|F^{\alpha}_{R,t,j}(2^{-j}R \cdot)\|_{L^2_{\beta+\sigma+\gamma+\epsilon}}^2 .
\end{align*}
On the other hand from \cite[eq. (3.91)]{Singh_Steins_Square_function_2026} for $\alpha>\beta+\sigma+\gamma+1/2+\epsilon$ and any $N\geq 0$ we have
\begin{align*}
    \|F^{\alpha}_{R,t,j}(2^{-j}R \cdot)\|_{L^2_{\beta+\sigma+\gamma+\epsilon}} &\leq C 2^{-2j} \min\{1, (2^{-j}Rt)^{2N}\} .
\end{align*}
Consequently, plugging the above two estimates into \eqref{Estimate of Jjk} and using Lemma \ref{Lemma: distance weight integral} for $0\leq 2\gamma<d_2$ and $2\sigma+4\gamma>Q$ yields
\begin{align*}
    J_{jk} &\leq C \left(\int_{2^k}^{2^{k+1}} |B(y, 2^{j}R^{-1})|^{-1} 2^{-4j} \min\{1, (2^{-j}Rt)^{4N}\} \frac{dR}{R} \right)^{1/2} (2^{k-j}t)^{-\beta} |B(y, 2^{k-j})|^{1/2} \\
    &\leq C 2^{-2j} \min\{1, (2^{k-j}t)^{2N}\} (2^{k-j}t)^{-\beta} .
\end{align*}
Note that since $2\sigma+4\gamma>Q$, choosing $2\gamma$ sufficiently close to $d_2$ we get $\sigma+\gamma>d/2$. Also since $\alpha>\beta+\sigma+\gamma+1/2+\epsilon$, choosing $\beta, \epsilon>0$ sufficiently small we obtain $\alpha>(d+1)/2$.

Therefore from \eqref{Integral of the kernel on outside} we get
\begin{align*}
    \int_{\varrho(x,y)\geq t} |K_t^{\alpha}(x, y)| \, dx &\leq C \sum_{j=-1}^{\infty} 2^{-2j} \sum_{k \in \mathbb{Z}} \min\{1, (2^{k-j}t)^{2N}\} (2^{k-j}t)^{-\beta} \\
    &= C \sum_{j=-1}^{\infty} 2^{-2j} \Bigg(\sum_{k:\, 2^{k-j}t \leq 1} (2^{k-j}t)^{2N-\beta} + \sum_{k:\, 2^{k-j}t>1} (2^{k-j}t)^{-\beta} \Bigg) \\
    &\leq C \sum_{j=-1}^{\infty} 2^{-2j} \leq C ,
\end{align*}
provided we choose $N>\beta/2$ and $\beta>0$ sufficiently small. \qed

\section{Bilinear Bochner-Riesz means for \texorpdfstring{$\mathcal{L}$}{}}
\label{Section: Bilinear Bochner-Riesz means}

This section is devoted to the proof of Theorem \ref{Theorem: Bochner-Riesz main theorem Grushin}. We use ideas from \cite{Jeong_Lee_Vargas_Bilinear_Bochner_Riesz_2018}. One of the main tool to prove Theorem \ref{Theorem: Bochner-Riesz main theorem Grushin}, is the boundedness of discrete square function estimate (Proposition \ref{Proposition: Discrete square function estimate}). Note that, in view of \eqref{Dilation on Grushin}, we have
\begin{align*}
    \mathcal{B}_{t^{-2}R}^{\alpha}(f,g)(x) = \delta_{t^{-1}} \circ \mathcal{B}_R^{\alpha} (\delta_t f, \delta_t g)(x) .
\end{align*}
Therefore, it is enough to consider the case $R=1$. When $R=1$, we write $\mathcal{B}_1^{\alpha} =: \mathcal{B}^{\alpha}$.

Let $\Psi$ be a bump function supported in $(1/2,2)$ such that for any $t>0$, it satisfies
\begin{align*}
    t^{\alpha} &= \sum_{j \in \mathbb{Z}} 2^{-j \alpha} \Psi(2^j t) .
\end{align*}
Hence for $\eta_1, \eta_2 \geq 0$ we can write
\begin{align*}
    (1-\eta_1-\eta_2)_{+}^{\alpha} &= \sum_{j \in \mathbb{Z}} 2^{-j \alpha} \Psi(2^{j}(1-\eta_1-\eta_2)) .
\end{align*}
First note that since $0\leq \eta_1+\eta_2 \leq 1$, for $j<0$ we have $\Psi(2^{j}(1-\eta_1-\eta_2))=0$. So that
\begin{align}
\label{Partition of unity for Bochner-Riesz}
    (1-\eta_1-\eta_2)_{+}^{\alpha} &= \Psi_0(\eta_1 +\eta_2) + \sum_{j=1}^{\infty} 2^{-j \alpha} \Psi(2^{j}(1-\eta_1-\eta_2)) ,
\end{align}
where $\Psi_0(\eta_1 +\eta_2)= \Psi(1-\eta_1-\eta_2) \chi_{[0,1/2]}(\eta_1 +\eta_2)$.

For $f, g\in \mathcal{E}(\mathbb{R}^d)$, from the above decomposition we can see
\begin{align}
\label{Decompositing Bilinear into dyadic pieces}
    \mathcal{B}^{\alpha}(f,g)(x) &= \mathcal{B}_0(f,g)(x) + \sum_{j=1}^{\infty} 2^{-j \alpha} \mathcal{B}_j(f,g)(x) ,
\end{align}
where for $j \geq 1$,
\begin{align}
\label{Definition of Bochner-Riesz after dyadic decomposition}
    \mathcal{B}_j(f,g)(x) &= \frac{1}{(2\pi)^{2 d_2}}\int_{\mathbb{R}^{d_2}} \int_{\mathbb{R}^{d_2}} e^{i (\lambda_1 + \lambda_2) \cdot x''} \sum_{k_1, k_2=0}^{\infty} \Psi(2^{j}(1-[k_1]|\lambda_1|-[k_2]|\lambda_2|)) \\
    &\nonumber \hspace{7cm} P_{k_1}^{\lambda_1}f^{\lambda_1}(x') P_{k_2}^{\lambda_2}g^{\lambda_2}(x') \,  d\lambda_1 \,  d\lambda_2 .
\end{align}
and $\mathcal{B}_0$ is also defined similarly.

Note that estimate of $\mathcal{B}_0$ is easy. If we define $\widetilde{\Psi} : [0,1] \times [0,1] \to \mathbb{R}$ such that $\widetilde{\Psi}(\eta_1, \eta_2) = \Psi_0(\eta_1 +\eta_2)$, then $\widetilde{\Psi} \in C_c^{\infty}([0,1]^2)$. Therefore applying Lemma \ref{Lemma: Pointwise kernel estimate for Bj} with $\kappa =j=0$ we obtain
\begin{align}
\label{Estimate for very nice class functions}
    \|\mathcal{B}_0(f,g)\|_{L^p} &\leq C \|f\|_{L^{p_1}} \|g\|_{L^{p_2}} .
\end{align}
Therefore it is enough to estimate $\mathcal{B}_j$ for $j \geq 1$. Let us choose another bump function $\Phi$ supported in $[-1,1]$ such that
\begin{align*}
    \sum_{k \in \mathbb{Z}} \Phi(t-k) &= 1, \quad t \in \mathbb{R} .
\end{align*}
Take $\varepsilon>0$. Then for $j>0$, using the above partition of unity we again decompose $\Psi(2^{j}(1-\eta_1-\eta_2))$ as follows:
\begin{align}
\label{Decomposition of Psi using Phi}
    & \Psi(2^{j}(1-\eta_1-\eta_2)) \\
    &\nonumber = \sum_{\nu \in 2^{-j(1+\varepsilon)} \mathbb{Z} \cap [0,2]} \sum_{\nu' \in 2^{-j(1+\varepsilon)}\mathbb{Z}} \Phi(2^{j(1+\varepsilon)}(\nu-\eta_1)) \Phi(2^{j(1+\varepsilon)}(\nu'-\nu-\eta_2)) \Psi(2^{j}(1-\eta_1-\eta_2)) .
\end{align}
Let us compute when the following quantity will be non-zero:
\begin{align}
\label{Finiding when the following is non-zero}
    \Phi(2^{j(1+\varepsilon)}(\nu-\eta_1)) \Phi(2^{j(1+\varepsilon)}(\nu'-\nu-\eta_2)) \Psi(2^{j}(1-\eta_1-\eta_2)) .
\end{align}
Since $\supp{\Phi} \subseteq [-1,1]$ and $\supp{\Psi} \subseteq [1/2,2]$ one can easily see that
\begin{align*}
    2^{j(1+\varepsilon)}(\nu' -1- 2^{-j}/2) \leq 2^{j(1+\varepsilon)}(\nu'-\eta_2 -\nu) \leq 2^{j(1+\varepsilon)}(\nu' -1+ 2^{-j}3) .
\end{align*}
Then using the above observation, \eqref{Finiding when the following is non-zero} is non-zero if and only if
\begin{align*}
    2^{j(1+\varepsilon)}(1-2^{-j}4) \leq 2^{j(1+\varepsilon)} \nu' \leq 2^{j(1+\varepsilon)}(1+2^{-j}2) .
\end{align*}
Therefore \eqref{Decomposition of Psi using Phi} reduces to the following
\begin{align}
\label{Reduction after Decomposition of Psi using Phi}
    \Psi(2^{j}(1-\eta_1-\eta_2)) &= \sum_{\nu \in 2^{-j(1+\varepsilon)} \mathbb{Z} \cap [0,2]} \sum_{\nu' \in 2^{-j(1+\varepsilon)}\mathbb{Z} \cap [1-2^{-j+2},1+2^{-j+1}]} \\
    &\nonumber \Phi(2^{j(1+\varepsilon)}(\nu-\eta_1)) \Phi(2^{j(1+\varepsilon)}(\nu'-\nu-\eta_2)) \Psi(2^{j}(1-\eta_1-\eta_2)) .
\end{align}
Now using Fourier inversion formula we get
\begin{align}
\label{Application o Fourier inversion}
    \Psi(2^{j}(1-\eta_1-\eta_2)) &= \int_{\mathbb{R}} \widehat{\Psi}(\kappa) e^{2 \pi i 2^{j}(1-\eta_1-\eta_2) \kappa} \, d\kappa = \int_{\mathbb{R}} \widehat{\Psi}_{\nu'}(\kappa) e^{2 \pi i 2^{j}(\nu'-\eta_1-\eta_2) \kappa} \, d\kappa ,
\end{align}
where $\widehat{\Psi}_{\nu'}(\kappa) = \widehat{\Psi}(\kappa) e^{2 \pi i 2^j(1-\nu') \kappa}$. An application of Taylor's theorem implies
\begin{align}
\label{Application of Taylors theorem}
    & e^{2 \pi i 2^{j}(\nu'-\eta_1-\eta_2) \kappa} = e^{2 \pi i 2^{j} (\nu-\eta_1) \kappa} e^{2 \pi i 2^{j} (\nu'-\nu-\eta_2) \kappa} \\
    &\nonumber= \sum_{0\leq \beta_1 + \beta_2 \leq N} C_{\beta_1, \beta_2} \kappa^{\beta_1+\beta_2} (2^j (\nu-\eta_1))^{\beta_1} (2^j (\nu'-\nu-\eta_2))^{\beta_2} + \mathcal{E}(2 \pi i 2^{j}(\nu'-\eta_1-\eta_2) \kappa) ,
\end{align}
where $N>0$ will be chosen later and for $0\leq k \leq N$ we have
\begin{align*}
    |\mathcal{E}^{(k)}(t)| &\leq C_k |t|^{N-k} .
\end{align*}
For $\beta >0$, let us set $\Phi^{\beta}(t) = t^{\beta} \Phi(t)$. Then combining \eqref{Application o Fourier inversion}, \eqref{Application of Taylors theorem} and plugging them into \eqref{Reduction after Decomposition of Psi using Phi} we obtain
\begin{align}
\label{Expression of the dyadic multiplier}
    & \Psi(2^{j}(1-\eta_1-\eta_2)) \\
    &\nonumber = \sum_{0\leq \beta_1 + \beta_2 \leq N} C_{\beta_1, \beta_2} \left(\int_{\mathbb{R}} \widehat{\Psi}_{\nu'}(\kappa) \kappa^{\beta_1+\beta_2} \, d\kappa \right) \sum_{\nu \in 2^{-j(1+\varepsilon)} \mathbb{Z} \cap [0,2]} \sum_{\nu' \in 2^{-j(1+\varepsilon)}\mathbb{Z} \cap [1-2^{-j+2},1-2^{-j+1}]} \\
    &\nonumber \hspace{2cm} (2^j (\nu-\eta_1))^{\beta_1} \Phi(2^{j(1+\varepsilon)}(\nu-\eta_1)) (2^j (\nu'-\nu-\eta_2))^{\beta_2} \Phi(2^{j(1+\varepsilon)}(\nu'-\nu-\eta_2)) \\
    &\nonumber + \sum_{\nu \in 2^{-j(1+\varepsilon)} \mathbb{Z} \cap [0,2]} \sum_{\nu' \in 2^{-j(1+\varepsilon)}\mathbb{Z} \cap [1-2^{-j+2},1-2^{-j+1}]}  \int_{\mathbb{R}} \widehat{\Psi}_{\nu'}(\kappa) \mathcal{E}(2 \pi i 2^{j}(\nu'-\eta_1-\eta_2) \kappa) \\
    &\nonumber \hspace{6cm} \times \Phi(2^{j(1+\varepsilon)}(\nu-\eta_1)) \Phi(2^{j(1+\varepsilon)}(\nu'-\nu-\eta_2)) \, d\kappa \\
    &\nonumber = \sum_{\nu' \in 2^{-j(1+\varepsilon)}\mathbb{Z} \cap [1-2^{-j+2},1-2^{-j+1}]} \Bigg[ \sum_{0\leq \beta_1 + \beta_2 \leq N} C_{\beta_1, \beta_2} 2^{-j \varepsilon (\beta_1 + \beta_2)} \left(\int_{\mathbb{R}} \widehat{\Psi}_{\nu'}(\kappa) \kappa^{\beta_1+\beta_2} \, d\kappa \right)  \\
    &\nonumber \hspace{3.5cm} \times \sum_{\nu \in 2^{-j(1+\varepsilon)} \mathbb{Z} \cap [0,2]} \Phi^{\beta_1}(2^{j(1+\varepsilon)}(\nu-\eta_1)) \Phi^{\beta_2}(2^{j(1+\varepsilon)}(\nu'-\nu-\eta_2)) \\
    &\nonumber \hspace{6cm}+ \sum_{\nu \in 2^{-j(1+\varepsilon)} \mathbb{Z} \cap [0,2]} \int_{\mathbb{R}} \widehat{\Psi}_{\nu'}(\kappa) \mathcal{E}_{j, \nu, \nu', \kappa}(\eta_1, \eta_2) \, d\kappa \Bigg] ,
\end{align}
where
\begin{align*}
    \mathcal{E}_{j, \nu, \nu', \kappa}(\eta_1, \eta_2) &= \mathcal{E}(2 \pi i 2^{j}(\nu'-\eta_1-\eta_2) \kappa) \Phi(2^{j(1+\varepsilon)}(\nu-\eta_1)) \Phi(2^{j(1+\varepsilon)}(\nu'-\nu-\eta_2)) .
\end{align*}
Let us set
\begin{align*}
    \Phi_{j, \nu}^{\beta_1}(\eta_1) := \Phi^{\beta_1}(2^{j(1+\varepsilon)}(\nu-\eta_1)) \quad \text{and} \quad \Phi_{j, \nu'- \nu}^{\beta_2}(\eta_2) := \Phi^{\beta_2}(2^{j(1+\varepsilon)}(\nu'-\nu-\eta_2)) .
\end{align*}
Hence for $f, g \in \mathcal{E}(\mathbb{R}^d)$ from \eqref{Expression of the dyadic multiplier} we can write
\begin{align}
\label{Dyadic Bochner-Riez in terms main and error part}
    \mathcal{B}_j(f,g)(x) & = \sum_{\nu' \in 2^{-j(1+\varepsilon)}\mathbb{Z} \cap [1-2^{-j+2},1-2^{-j+1}]} \Bigg[ \sum_{0\leq \beta_1 + \beta_2 \leq N} C_{\beta_1, \beta_2} 2^{-j \varepsilon (\beta_1 + \beta_2)} \\
    &\nonumber \hspace{0.5cm} \times \left(\int_{\mathbb{R}} \widehat{\Psi}_{\nu'}(\kappa) \kappa^{\beta_1+\beta_2} \, d\kappa \right) \mathcal{B}_{j, \beta_1, \beta_2}^{\nu'}(f,g)(x) + \mathcal{B}_{j, \mathcal{E}}^{\nu'}(f,g)(x) \Bigg] ,
\end{align}
where
\begin{align}
\label{After reduction main bilinear part}
    \mathcal{B}_{j, \beta_1, \beta_2}^{\nu'}(f,g)(x) &= \sum_{\nu \in 2^{-j(1+\varepsilon)} \mathbb{Z} \cap [0,2]} \Phi_{j, \nu}^{\beta_1}(\mathcal{L})f(x) \Phi_{j, \nu'- \nu}^{\beta_2}(\mathcal{L})g(x) ,
\end{align}
and
\begin{align}
\label{After reduction bilinear error part}
    \mathcal{B}_{j, \mathcal{E}}^{\nu'}(f,g)(x) &= \sum_{\nu \in 2^{-j(1+\varepsilon)} \mathbb{Z} \cap [0,2]} \int_{\mathbb{R}} \widehat{\Psi}_{\nu'}(\kappa) \mathcal{E}_{j, \nu, \nu', \kappa}(\mathcal{L}_1, \mathcal{L}_2)(f,g)(x) \, d\kappa ,
\end{align}
and $\mathcal{E}_{j, \nu, \nu', \kappa}(\mathcal{L}_1, \mathcal{L}_2)$ is the bilinear spectral multiplier corresponding to the bilinear multiplier $\mathcal{E}_{j, \nu, \nu', \kappa}$ as defined in \eqref{Bilinear spectral multiplier}.

Now we make the following claim: for $2\leq p_1, p_2 < \infty$ and $1/p=1/p_1+1/p_2$,
\begin{align}
\label{Claim: Bilinear main part into linear}
    \|\mathcal{B}_{j, \beta_1, \beta_2}^{\nu'}(f,g)\|_{L^p} &\leq C 2^{j\alpha_*(p_1, p_2, d, \mathfrak{p}_{d_1, d_2}) + j\epsilon} \|f\|_{L^{p_1}} \|g\|_{L^{p_2}} ,
\end{align}
and
\begin{align}
\label{Claim: Bilinear error part in mathcalE}
    \|\mathcal{B}_{j, \mathcal{E}}^{\nu'}(f,g)\|_{L^p} &\leq C 2^{-j\epsilon} \|f\|_{L^{p_1}} \|g\|_{L^{p_2}} ,
\end{align}
for some $\epsilon>0$.

Assuming the claim for the moment, let us complete the proof of Theorem \ref{Theorem: Bochner-Riesz main theorem Grushin}. Using the estimate \ref{Claim: Bilinear main part into linear} and \ref{Claim: Bilinear error part in mathcalE} from \eqref{Dyadic Bochner-Riez in terms main and error part} we have
\begin{align}
\label{Estimate of the main dyadic part}
    \|\mathcal{B}_j(f,g)\|_{L^p} & \leq C \sum_{\nu' \in 2^{-j(1+\varepsilon)}\mathbb{Z} \cap [1-2^{-j+2},1-2^{-j+1}]} \Bigg[ \sum_{0\leq \beta_1 + \beta_2 \leq N} |C_{\beta_1, \beta_2}| 2^{-j \varepsilon (\beta_1 + \beta_2)} \\
    &\nonumber \hspace{1.5cm} \times \left(\int_{\mathbb{R}} |\widehat{\Psi}(\kappa)| |\kappa|^{\beta_1+\beta_2} \, d\kappa \right) \|\mathcal{B}_{j, \beta_1, \beta_2}^{\nu'}(f,g)\|_{L^p} + \|\mathcal{B}_{j, \mathcal{E}}^{\nu'}(f,g)\|_{L^p} \Bigg] \\
    &\nonumber \leq C \sum_{\nu' \in 2^{-j(1+\varepsilon)}\mathbb{Z} \cap [1-2^{-j+2},1-2^{-j+1}]} \Big( 2^{j\alpha_{*}(p_1, p_2,d, \mathfrak{p}_{d_1, d_2}) + j\epsilon} + 2^{-j \epsilon} \Big) \|f\|_{L^{p_1}} \|g\|_{L^{p_2}} \\
    &\nonumber \leq C 2^{j\alpha_{*}(p_1, p_2,d, \mathfrak{p}_{d_1, d_2}) + j\epsilon_1} \|f\|_{L^{p_1}} \|g\|_{L^{p_2}} ,
\end{align}
where $\epsilon_1=\epsilon + \epsilon_2$ and in the second last inequality we have used the fact $\Psi$ is a Schwartz class function and in the last inequality 
\begin{align*}
    |2^{-j(1+\varepsilon)}\mathbb{Z} \cap [1-2^{-j+2},1-2^{-j+1}]| &\leq C 2^{j \epsilon_2}, \quad \text{for some} \ \ \epsilon_2>0 .
\end{align*}
Finally, combining \eqref{Estimate for very nice class functions}, \eqref{Estimate of the main dyadic part} and since $\alpha> \alpha_{*}(p_1, p_2,d, \mathfrak{p}_{d_1, d_2}')$, from \eqref{Decompositing Bilinear into dyadic pieces} we obtain
\begin{align*}
    \|\mathcal{B}^{\alpha}(f,g)\|_{L^p} &\leq C \|f\|_{L^{p_1}} \|g\|_{L^{p_2}} + C \sum_{j=1}^{\infty} 2^{-j \alpha} 2^{j\alpha_{*}(p_1, p_2,d, \mathfrak{p}_{d_1, d_2}') + j\epsilon_1} \|f\|_{L^{p_1}} \|g\|_{L^{p_2}} \\
    &\leq C \|f\|_{L^{p_1}} \|g\|_{L^{p_2}} ,
\end{align*}
provided we choose $\epsilon_1$ sufficiently small.

\medskip
\noindent \textbf{Proof of the claim (\ref{Claim: Bilinear main part into linear}):}
\label{Subsection: Proof of claim with interpolation argument}
Note that we have to prove \eqref{Claim: Bilinear main part into linear} for $2\leq p_1, p_2 < \infty$ with $\frac{1}{p}=\frac{1}{p_1}+\frac{1}{p_2}$. An application of bilinear interpolation (see \cite[Section 4.3]{Bernicot_Grafakos_Song_Yan_Bilinear_Bochner_Riesz_2015}) implies that enough to prove \eqref{Claim: Bilinear main part into linear} for $(p_1, p_2) \in \{R_1(\mathfrak{p}_{d_1, d_2}')$, $(2,2)$, $(2, p_2)$, $(p_1, 2)$ : $\mathfrak{p}_{d_1, d_2}' \leq p_1, p_2 <\infty$\} (see \eqref{Bilinear smoothness index}). Again the estimates for the points $(2, p_2)$ can be proved similarly as of $(p_1, 2)$ by interchanging $f$ and $g$. Therefore we reduced to prove \eqref{Claim: Bilinear main part into linear} for $(p_1, p_2) \in \mathfrak{A} := \{ R_1(\mathfrak{p}_{d_1, d_2}')$, $(2, 2)$, $(p_1, 2)$ : $\mathfrak{p}_{d_1, d_2}' \leq p_1, p_2 <\infty$\}.

\medskip
%\noindent \emph{Proof for $(p_1, p_2) \in R_1(\mathfrak{p}_G)$}:
Recall that
\begin{align}
\label{Expresion of the main part rewritten}
    \mathcal{B}_{j, \beta_1, \beta_2}^{\nu'}(f,g)(x) &= \sum_{\nu \in 2^{-j(1+\varepsilon)} \mathbb{Z} \cap [0,2]} \Phi_{j, \nu}^{\beta_1}(\mathcal{L})f(x) \Phi_{j, \nu'- \nu}^{\beta_2}(\mathcal{L})g(x) .
\end{align}
An application of Cauchy-Schwartz inequality and H\"older's inequality yields
\begin{align}
\label{Use of Cauchy-Schwartz and Holder in subsec}
    & \|\mathcal{B}_{j, \beta_1, \beta_2}^{\nu'}(f,g)\|_{L^p} \\
    &\nonumber \leq \left\|\left( \sum_{\nu \in 2^{-j(1+\varepsilon)} \mathbb{Z} \cap [0,2]} |\Phi_{j, \nu}^{\beta_1}(\mathcal{L})f|^2 \right)^{1/2} \right\|_{L^{p_1}} \left\|\left( \sum_{\nu \in 2^{-j(1+\varepsilon)} \mathbb{Z} \cap [0,2]} |\Phi_{j, \nu'- \nu}^{\beta_2}(\mathcal{L})g|^2 \right)^{1/2} \right\|_{L^{p_2}} .
\end{align}
First note that, since $\Phi$ is $C_c^{\infty}$, one can easily see that Proposition \ref{Proposition: Discrete square function estimate} also hold if we replace $\phi$ with $\Phi_{\beta}$. Hence for the first factor in the right hand side of the above estimate, from Proposition \ref{Proposition: Discrete square function estimate} for $p_1$ such that $(p_1, p_2) \in \mathfrak{A}$ we have
\begin{align}
\label{Claim for Lp_1 using square function}
    \left\|\left( \sum_{\nu \in 2^{-j(1+\varepsilon)} \mathbb{Z} \cap [0,2]} |\Phi_{j, \nu}^{\beta_1}(\mathcal{L})f|^2 \right)^{1/2} \right\|_{L^{p_1}} &\leq C 2^{j \max\{\alpha_d(p_1),0\} + j\epsilon_1} \|f\|_{L^{p_1}} ,
\end{align}
for some $\epsilon_1>0$.

Now since the estimate of the second factor in \eqref{Use of Cauchy-Schwartz and Holder in subsec} is similar to the estimate of \eqref{Claim for Lp_1 using square function}, for $(p_1, p_2) \in \mathfrak{A}$ we get
\begin{align*}
    \|\mathcal{B}_{j, \beta_1, \beta_2}^{\nu'}(f,g)\|_{L^p} &\leq C 2^{j\max\{\alpha_d(p_1),0\} +j \max\{\alpha_d(p_2),0\} + j\epsilon} \|f\|_{L^{p_1}} \|g\|_{L^{p_2}} ,
\end{align*}
for some $\epsilon>0$. This completes the proof of the claim \eqref{Claim: Bilinear main part into linear}.

\medskip
\noindent \textbf{Proof of the claim (\ref{Claim: Bilinear error part in mathcalE}):}
\label{subsection: Bilinear eroor part estimate}
Recall that from \eqref{After reduction bilinear error part} we have
\begin{align*}
    \mathcal{B}_{j, \mathcal{E}}^{\nu'}(f,g)(x) &= \sum_{\nu \in 2^{-j(1+\varepsilon)} \mathbb{Z} \cap [0,2]} \int_{\mathbb{R}} \widehat{\psi}_{\nu'}(\kappa) \mathcal{E}_{j, \nu, \nu', \kappa}(\mathcal{L}_1, \mathcal{L}_2)(f,g)(x) \, d\kappa ,
\end{align*}
where
\begin{align*}
    \mathcal{E}_{j, \nu, \nu', \kappa}(\eta_1, \eta_2) &= \mathcal{E}(2 \pi i 2^{j}(\nu'-\eta_1-\eta_2) \kappa) \Phi(2^{j(1+\varepsilon)}(\nu-\eta_1)) \Phi(2^{j(1+\varepsilon)}(\nu'-\nu-\eta_2)) ,
\end{align*}
with
\begin{align*}
    |\mathcal{E}^{(k)}(t)| &\leq C_k |t|^{N-k} .
\end{align*}
Now for $N>0$, we write
\begin{align}
\label{Inserting epsilon in bilinear error part}
    \mathcal{B}_{j, \mathcal{E}}^{\nu'}(f,g)(x) &= 2^{-j \varepsilon N} \sum_{\nu \in 2^{-j(1+\varepsilon)} \mathbb{Z} \cap [0,2]} \int_{\mathbb{R}} \widehat{\psi}_{\nu'}(\kappa) \, \mathcal{B}_{m_{j, \kappa}}(f,g)(x) \, d\kappa ,
\end{align}
where
\begin{align*}
    \mathcal{B}_{m_{j, \kappa}}(f,g)(x) = 2^{j \varepsilon N} \mathcal{E}_{j, \nu, \nu', \kappa}(\mathcal{L}_1, \mathcal{L}_2)(f,g)(x) , \quad \text{and} \quad m_{j, \kappa}(\eta_1, \eta_2) = 2^{j \varepsilon N} \mathcal{E}_{j, \nu, \nu', \kappa}(\eta_1, \eta_2) .
\end{align*}
Note that $m_{j, \kappa}$ satisfies the following estimate:
\begin{align*}
    |\partial_{\eta_1}^{\beta_1} \partial_{\eta_2}^{\beta_2} m_{j, \kappa}(\eta_1, \eta_2)| &\leq C (1+|\kappa|)^{N} 2^{j (1+\varepsilon) (\beta_1 +\beta_2)} .
\end{align*}
Therefore $m_{j, \kappa}$ satisfies assumption of the Lemma \ref{Lemma: Pointwise kernel estimate for Bj}. Hence from \eqref{Inserting epsilon in bilinear error part} and applying Lemma \ref{Lemma: Pointwise kernel estimate for Bj} we obtain
\begin{align*}
    \|\mathcal{B}_{j, \mathcal{E}}^{\nu'}(f,g)\|_{L^p} &\leq 2^{-j \varepsilon N} \sum_{\nu \in 2^{-j(1+\varepsilon)} \mathbb{Z} \cap [0,2]} \int_{\mathbb{R}} |\widehat{\psi}_{\nu'}(\kappa)| \|\mathcal{B}_{m_{j, \kappa}}(f,g)\|_{L^p} \, d\kappa \\
    &\leq C 2^{-j \varepsilon N} 2^{j(1+\varepsilon)Q(2+\frac{1}{p}-\frac{1}{p_1}-\frac{1}{p_2})} \|f\|_{L^{p_1}} \|g\|_{L^{p_2}} \sum_{\nu \in 2^{-j(1+\varepsilon)} \mathbb{Z} \cap [0,2]} \int_{\mathbb{R}} |\widehat{\psi}(\kappa)| (1+|\kappa|)^N \, d\kappa \\
    &\leq C 2^{-j \varepsilon N} 2^{j 2 Q (1+\varepsilon)} \|f\|_{L^{p_1}} \|g\|_{L^{p_2}} 2^{j(1+\varepsilon)} \\
    &\leq C 2^{-j \varepsilon N} 2^{j (2Q+1) (1+\varepsilon)} \|f\|_{L^{p_1}} \|g\|_{L^{p_2}} \\
    &\leq C 2^{-j \epsilon} \|f\|_{L^{p_1}} \|g\|_{L^{p_2}} ,
\end{align*}
for some $\epsilon>0$, provided we choose $N>0$ sufficiently large. And with this the proof of the claim \eqref{Claim: Bilinear error part in mathcalE} is also completed. \qed

\section{Spherical type maximal functions and local smoothing estimates for \texorpdfstring{$\mathcal{L}$}{}}
\label{Section: Applications}

In this section we deduce the proof of Theorem \ref{Theorem: Boundedness of spherical maximal function Grushin}, \ref{Theorem: Maximal spherical means Grushin} and \ref{Theorem: Local smoothing in Grushin setup} as an application of the $L^p$-boundedness of Bochner-Riesz square functions, Theorem \ref{Theorem: Stein square function Grushin}.

\subsection{Proof of Theorem \ref{Theorem: Boundedness of spherical maximal function Grushin}}
We use ideas from \cite{Kaneko_Sunouchi_Littlewood_Higher_dim_1985}. For $s>0$, let us set
\begin{align*}
    \mathfrak{A}_{\alpha}(s) &= 2\alpha s^2 (1-s^2)_+^{\alpha-1} , \quad \text{and} \quad \mathfrak{B}_{\beta}(s) = -s\, m_{d, \beta}'(s) .
\end{align*}
Since we have
\begin{align*}
    t \frac{\partial}{\partial t} \left(1-\frac{s}{t^2} \right)_{+}^{\alpha} &= 2 \alpha \frac{s}{t^2} \left(1-\frac{s}{t^2} \right)_{+}^{\alpha-1} = \mathfrak{A}_{\alpha}(t^{-1} \sqrt{s}) ,
\end{align*}
the Bochner-Riesz square function $\mathfrak{S}^{\alpha}(\mathcal{L})$ can be written as
\begin{align*}
    \mathfrak{S}^{\alpha}(\mathcal{L})f(x) &= \left(\int_0^{\infty} \left|t \frac{\partial}{\partial t} S_t^{\alpha}(\mathcal{L})f(x) \right|^2 \, \frac{dt}{t} \right)^{1/2} = \left(\int_0^{\infty} \left|\mathfrak{A}_{\alpha}(t^{-1} \sqrt{\mathcal{L}}) f(x) \right|^2 \, \frac{dt}{t} \right)^{1/2} .
\end{align*}
Then making change of variable $t=e^u$, we obtain
\begin{align}
\label{Equivalent definition of square function}
    \mathfrak{S}^{\alpha}(\mathcal{L})f(x) &= \left(\int_{\mathbb{R}} \left|\mathfrak{A}_{\alpha}(e^{-u} \sqrt{\mathcal{L}}) f(x) \right|^2 \, du \right)^{1/2} .
\end{align}
On the other hand, note that if we set $A_t^{\beta}(s) = m_{d, \beta}(t \sqrt{s})$, then we have
\begin{align}
\label{Calculation for spherical square function}
    t \frac{\partial}{\partial t} A_t^{\beta}(s) &= t \frac{\partial} {\partial t} m_{d, \beta}(t \sqrt{s}) = t \sqrt{s} \, m_{d, \beta}'(t \sqrt{s}) = - \mathfrak{B}_{\beta}(t \sqrt{s}) .
\end{align}
Consequently, performing the change of variable $t=e^{-u}$, the generalized spherical type means $\mathcal{G}^{\beta}(\mathcal{L})$ can be written as
\begin{align}
\label{Equivalent definition of Spherical square function}
    \mathcal{G}^{\beta}(\mathcal{L}) f(x) &= \left(\int_0^{\infty} \left|t \frac{\partial}{\partial t} A_t^{\beta}(\mathcal{L})f(x) \right|^2 \, \frac{dt}{t} \right)^{1/2} = \left(\int_{\mathbb{R}} \left|\mathfrak{B}_{\beta}(e^{-u} \sqrt{\mathcal{L}})f(x) \right|^2 \, du \right)^{1/2} .
\end{align}
From \cite[Appendix B]{Grafakos_Classical_Book_2014} recall the recurrence formula for the Bessel function, for $s>0$ and $\nu>-1/2$
\begin{align*}
    \frac{d}{ds} (s^{-\nu} J_{\nu}(s)) &= -s^{-\nu} J_{\nu+1}(s) .
\end{align*}
Therefore, from \eqref{Definition of m d beta} we obtain
\begin{align}
\label{Expression for mathcalB}
    \mathfrak{B}_{\beta}(s) = -s\, m_{d, \beta}'(s) = 2^{\beta+d/2-1} \Gamma(\beta+d/2) \frac{J_{\beta+d/2}(s)}{s^{\beta+d/2-2}} .
\end{align}
We now compare $\mathfrak{A}_{\alpha}$ and $\mathfrak{B}_{\beta}$ in terms of Mellin transform. For $f \in L^2((0, \infty), ds/s)$, the Mellin transform of $f$ is defined as 
\begin{align}
\label{Definition of Mellin transform}
    \mathfrak{m}f(\xi) &= \int_0^{\infty} f(s) s^{-i \xi} \, \frac{ds}{s} .
\end{align}
Recall that $\beta=\alpha-d/2+1$. Then the Mellin transform of $\mathfrak{A}_{\alpha}$ and $\mathfrak{B}_{\beta}$ are given by
\begin{align}
\label{Mellin transform of A alpha}
    \mathfrak{m} \mathfrak{A}_{\alpha}(\xi) &= \Gamma(\alpha+1) \frac{\Gamma(1-i \xi/2)}{\Gamma(\alpha+1-i \xi/2)} ,
\end{align}
and
\begin{align}
\label{Mellin transform of B beta}
    \mathfrak{m} \mathfrak{B}_{\beta}(\xi) &= 2^{-i \xi} \Gamma(\alpha+1) \frac{\Gamma(1-i \xi/2)}{\Gamma(\alpha+1+i \xi/2)} .
\end{align}
Indeed, we have
\begin{align*}
    \mathfrak{m} \mathfrak{A}_{\alpha}(\xi) &= 2 \alpha \int_0^1 s^2 (1-s^2)^{\alpha-1} s^{-i \xi} \, \frac{ds}{s} \\
    %&= 2\alpha \int_0^1 s^{1-i \xi} (1-s^2)^{\alpha-1} \, ds \\
    &= \alpha \int_0^1 s^{-i \xi/2} (1-s)^{\alpha-1} \, ds \\
    &= \alpha B(1-i \xi/2, \alpha) = \Gamma(\alpha+1) \frac{\Gamma(1-i\xi/2)}{\Gamma(\alpha+1-i\xi/2)} ,
\end{align*}
where in the last line we have used $B(z,w)=\frac{\Gamma(z) \Gamma(w)}{\Gamma(z+w)}$ with $z$, $w$ have positive real parts and $\alpha \Gamma(\alpha)=\Gamma(\alpha+1)$. This gives \eqref{Mellin transform of A alpha}.

On the other hand, to obtain \eqref{Mellin transform of B beta}, putting $\beta=\alpha-d/2+1$ in \eqref{Expression for mathcalB} we get
\begin{align}
\label{Computation of Mellin trnasform of B beta}
    %\mathfrak{m} \mathfrak{B}_{\beta}(\xi) &= 2^{\beta+d/2-1} \Gamma(\beta+d/2) \int_0^{\infty} \frac{J_{\beta+d/2}(s)}{s^{\beta+d/2-2}} s^{-i \xi} \, \frac{ds}{s} \\
    \mathfrak{m} \mathfrak{B}_{\beta}(\xi) &= 2^{\alpha} \Gamma(\alpha+1) \int_0^{\infty} s^{-\alpha- i \xi} J_{\alpha+1}(s) \, ds \\
    %&\nonumber = 2^{\alpha} \Gamma(\alpha+1) 2^{-\alpha-i \xi} \frac{\Gamma(1-i\xi/2)}{\Gamma(\alpha+1+i\xi/2)} \\
    &\nonumber = 2^{-i \xi} \Gamma(\alpha+1) \frac{\Gamma(1-i\xi/2)}{\Gamma(\alpha+1+i\xi/2)} ,
\end{align}
where we have used the following identity with $\lambda=\alpha+i \xi$ and $\mu=\alpha+1$ (see \cite[eq. 14, p 676]{Gradshteyn_Ryzhik_Table_2007}): 
\begin{align}
\label{Bessel Melin transform}
    \int_0^{\infty} s^{-\lambda} J_{\mu}(s) \, ds &= 2^{-\lambda} \frac{\Gamma\left(\frac{\mu-\lambda+1}{2} \right)}{\Gamma\left(\frac{\mu+\lambda+1}{2} \right)} \quad \text{for} \quad \Re(\lambda-\mu)<1, \ \Re(\lambda)>-1/2 .
\end{align}
Note that for $\alpha>1/2$, the integral in \eqref{Computation of Mellin trnasform of B beta} converges absolutely, and for $0<\alpha\leq 1/2$, the Mellin transform $\mathfrak{m} \mathfrak{B}_{\beta}$ equals to the right hand side of \eqref{Computation of Mellin trnasform of B beta} via analytic continuation.

Therefore, from \eqref{Mellin transform of A alpha} and \eqref{Mellin transform of B beta} we see that
\begin{align}
\label{Mellin trnasform of A alpha B beta relation}
    \mathfrak{m} \mathfrak{A}_{\alpha}(\xi) &= q_{\alpha}(\xi)\, \mathfrak{m} \mathfrak{B}_{\beta}(\xi) \quad \text{where} \quad q_{\alpha}(\xi) = 2^{i \xi} \frac{\Gamma(\alpha+1+i \xi/2)}{\Gamma(\alpha+1-i \xi/2)} .
\end{align}
Let us recall the asymptotic formula for gamma function (see \cite[p. 348]{Kaneko_Sunouchi_Littlewood_Higher_dim_1985}): for fixed $x>0$
\begin{align}
\label{Asymptotics of Gmma function}
    |\Gamma(x+iy)| \sim e^{-\pi |y|/2} |y|^{x-1/2} \qquad \text{as} \quad |y| \to \infty .
\end{align}
Consequently, since $q_{\alpha}$ is continuous and bounded for $|\xi| \leq 1$ and using \eqref{Asymptotics of Gmma function} for $|\xi| \geq 1$ it satisfies $|q_{\alpha}(\xi)| \sim 1$, we can conclude that
\begin{align}
\label{Mod of q beta and its inverse}
    |q_{\alpha}(-\xi)|= |q_{\alpha}(\xi)^{-1}| = |q_{\alpha}(\xi)| \sim 1 .
\end{align}
Let us set
\begin{align}
\label{Definition of Gs and Hs}
    G_s(u) = \mathfrak{A}_{\alpha}(e^{-u} s) \qquad \text{and} \qquad H_s(u) = \mathfrak{B}_{\beta}(e^{-u} s) .
\end{align}
% Since for $0<\alpha\leq 1/2$ and $\beta=\alpha-d/2+1$, $\mathfrak{m}\mathfrak{B}_{\beta}$ exists as conditionally, the Fourier transform also exists conditionally.
%Hence using the above fact \eqref{Fourier trnaform Mellin transform relation} we obtain
Then using the definition of Fourier transform and Mellin transform, \eqref{Definition of Mellin transform} we can easily see that
\begin{align*}
    \widehat{G_s}(\xi) = s^{-i \xi} \, \mathfrak{m}\mathfrak{A}_{\alpha}(-\xi) \quad \text{and} \quad \widehat{H_s}(\xi) = s^{-i \xi} \, \mathfrak{m}\mathfrak{B}_{\beta}(-\xi) .
\end{align*}
Hence, from \eqref{Mellin trnasform of A alpha B beta relation} we get
\begin{align*}
    \widehat{G_s}(\xi) &= q_{\alpha}(-\xi)\, \widehat{H_s}(\xi) .
\end{align*}
Consequently, using the definition \eqref{Definition of Gs and Hs}, Plancherel theorem and the fact \eqref{Mod of q beta and its inverse} yields 
\begin{align*}
    \left(\int_{\mathbb{R}} \left|\mathfrak{A}_{\alpha}(e^{-u} s) \right|^2 \, du \right)^{1/2} &= \left(\int_{\mathbb{R}} \left|\widehat{G_s}(\xi) \right|^2 \, d\xi \right)^{1/2} \\
    %&= \left(\int_{\mathbb{R}} \left|q_{\alpha}(-\xi)\, \widehat{H_s}(\xi) \right|^2 \, d\xi \right)^{1/2} \\
    &\sim \left(\int_{\mathbb{R}} \left|\widehat{H_s}(\xi) \right|^2 \, d\xi \right)^{1/2} = \left(\int_{\mathbb{R}} \left|\mathfrak{B}_{\beta}(e^{-u} s) \right|^2 \, du \right)^{1/2} .
\end{align*}
Hence, using the functional calculus and definition of \eqref{Equivalent definition of square function}, \eqref{Equivalent definition of Spherical square function} we obtain the required conclusion
\begin{align*}
    \mathfrak{S}^{\alpha}(\mathcal{L})f(x) &\sim \mathcal{G}^{\beta}(\mathcal{L})f(x) . 
\end{align*} 
This completes the proof of Theorem \ref{Theorem: Boundedness of spherical maximal function Grushin}. \qed

%%%%%%%%%%%%%%%%%%%
%%%%%%%%%%%%%%%%%%%

\medskip
\subsection{Proof of Theorem \ref{Theorem: Maximal spherical means Grushin}}
Recall that $A_t^{\sigma}(\mathcal{L}) = m_{d, \sigma}(t \sqrt{\mathcal{L}})$, and write
\begin{align*}
    A_t^{\sigma}(\mathcal{L})f &= e^{-t^2 \mathcal{L}} f + (m_{d, \sigma}(t \sqrt{\mathcal{L}}) - e^{-t^2 \mathcal{L}})f \\
    &=: e^{-t^2 \mathcal{L}} f + D_{\sigma}(t \sqrt{\mathcal{L}})f .
\end{align*}
where
\begin{align*}
    D_{\sigma}(r) &= m_{d,\sigma}(r) - e^{-r^2} \quad \text{and also set} \quad F_{\beta}(r) = r \, m_{d,\beta}'(r) , \ \text{where} \quad \beta=\sigma+1/2-\epsilon .
\end{align*}
Hence
\begin{align}
\label{Dominate maximal spherical by heat and error}
    \sup_{t>0} |A_t^{\sigma}(\mathcal{L})f(x)| &\leq \sup_{t>0} |e^{-t^2 \mathcal{L}} f(x)| + \sup_{t>0} |D_{\sigma}(t \sqrt{\mathcal{L}})f(x)| .
\end{align}
For $z \in \mathbb{C}$, define the Mellin transform with complex argument as
\begin{align*}
    \mathfrak{m} h(z) &= \int_0^{\infty} h(s) s^{z-1} \, ds .
\end{align*}
First note that Mellin transform of $m_{d, \sigma}$ is given by
\begin{align}
\label{Mellin transform of mdsigma}
    \mathfrak{m}\, m_{d, \sigma}(z) &= 2^{\sigma+d/2-1} \Gamma(\sigma+d/2) \int_0^{\infty} s^{-\sigma-d/2+ z} J_{\sigma+d/2-1}(s) \, ds \\
    &\nonumber = 2^{z-1} \Gamma(\sigma+d/2) \frac{\Gamma(z/2)}{\Gamma(\sigma+d/2-z/2)} 
\end{align}
for $0<\Re z < \sigma + (d-1)/2$, where we have used \eqref{Bessel Melin transform} with $\lambda=\sigma+d/2-z$ and $\mu=\sigma+d/2-1$.

Also if we set $g(r)=e^{-r^2}$, then for $\Re z >0$,
\begin{align}
\label{Mellin transform of Gaussian}
    \mathfrak{m} g(z) &= \int_{0}^{\infty} e^{-s^2} s^{z-1} \, ds = \frac{1}{2} \int_0^{\infty} e^{-r} \, r^{z/2-1}\, dr = \frac{\Gamma(z/2)}{2} .
\end{align}
Consequently, subtracting \eqref{Mellin transform of mdsigma} and \eqref{Mellin transform of Gaussian} and putting $z=-i \xi$, we obtain the Mellin transform of $D_{\sigma}$ given by
\begin{align*}
    \mathfrak{m} D_{\sigma}(\xi) &= \frac{\Gamma(-i \xi/2)}{2} \left[2^{-i \xi} \frac{\Gamma(\sigma+d/2)}{\Gamma(\sigma+d/2+i \xi/2)}-1 \right] ,
\end{align*}
Actually, one can see that $\mathfrak{m} D_{\sigma}$ has a removable singularity at $\xi=0$.

On the other hand from \eqref{Mellin transform of B beta} we have
\begin{align*}
    \mathfrak{m}F_{\beta}(\xi) &= -2^{-i \xi} \Gamma(\beta+d/2) \frac{\Gamma(1-i\xi/2)}{\Gamma(\beta+d/2+i\xi/2)} .
\end{align*}
Let us set
\begin{align*}
    R_{\sigma, \beta}(\xi) &= \frac{\mathfrak{m} D_{\sigma}(\xi)}{\mathfrak{m}F_{\beta}(\xi)} , 
\end{align*} 
From the above two Mellin transform computations and using the fact $\Gamma(z+1)=z \Gamma(z)$ yields
\begin{align*}
    R_{\sigma, \beta}(\xi) &= \frac{1}{i \xi \Gamma(\beta+d/2)} \left[\Gamma(\sigma+d/2) \frac{\Gamma(\beta+d/2+i\xi/2)}{\Gamma(\sigma+d/2+i \xi/2)} - 2^{i \xi} \Gamma(\beta+d/2+i\xi/2) \right] .
\end{align*}
Since $\mathfrak{m}F_{\beta}$ has no singularity at $\xi=0$, $R_{\sigma, \beta}$ has a removable singularity at $\xi=0$ and satisfies
\begin{align}
\label{Decay estimate of R sigma beta}
    |R_{\sigma, \beta}(\xi)| &\leq C (1+|\xi|)^{-1/2-\epsilon} ,
\end{align}
for some $\epsilon>0$.

Since $\beta=\sigma+1/2-\epsilon$, using \eqref{Asymptotics of Gmma function} we get
\begin{align*}
    \frac{1}{|\xi|} \left|\frac{\Gamma(\beta+d/2+i\xi/2)}{\Gamma(\sigma+d/2+i \xi/2)} \right| &\lesssim |\xi|^{-1} |\xi|^{\beta-\sigma} \sim |\xi|^{-1/2-\epsilon} , \quad \text{for} \quad |\xi| \geq 1 ,
\end{align*}
and
\begin{align*}
    |\xi|^{-1} \left|\Gamma(\beta+d/2+i\xi/2) \right| &\lesssim |\xi|^{\beta+d/2-3/2} e^{-\pi |\xi|/4}, \quad \text{for} \quad |\xi| \geq 1  .
\end{align*}
On the other hand, since $R_{\sigma, \beta}$ extends continuously to $\xi=0$ and bounded on $|\xi| \leq 1$, combining with the above two estimates we obtain \eqref{Decay estimate of R sigma beta}, that is, we have
\begin{align}
\label{Second bound for Rsigma beta}
    \sup_{\xi \in \mathbb{R}} (1+|\xi|)^{1/2+\epsilon} |R_{\sigma, \beta}(\xi)| \leq C .
\end{align}
Now, let us define
\begin{align*}
    U_{\lambda}(v) = D_{\sigma}(e^v \sqrt{\lambda}) \quad \text{and} \quad V_{\lambda}(v) = F_{\beta}(e^v \sqrt{\lambda}) .
\end{align*}
Then using the definition of Fourier transform and Mellin transform \eqref{Definition of Mellin transform} we get
\begin{align*}
    \widehat{U_{\lambda}}(\xi) = \lambda^{i \xi/2} \mathfrak{m} D_{\sigma}(\xi) \quad \text{and} \quad \widehat{V_{\lambda}}(\xi) = \lambda^{i \xi/2} \mathfrak{m} F_{\beta}(\xi) .
\end{align*}
Therefore, it satisfies
\begin{align}
\label{Fourier trnaform of U and V relation}
    \widehat{U_{\lambda}}(\xi) &= R_{\sigma, \beta}(\xi) \widehat{V_{\lambda}}(\xi) .
\end{align}
Let us also set
\begin{align*}
    U_x(v) &= D_{\sigma}(e^v \sqrt{\mathcal{L}}) f(x) \quad \text{and} \quad V_x(v) = F_{\beta}(e^v \sqrt{\mathcal{L}}) f(x) .
\end{align*}
Then using the fact \eqref{Fourier trnaform of U and V relation} and functional calculus we obtain
\begin{align*}
    \widehat{U_{x}}(\xi) &= R_{\sigma, \beta}(\xi) \widehat{V_{x}}(\xi) .
\end{align*}
Consequently, for each fixed $x$, applying Sobolev embedding, Plancherel theorem and \eqref{Second bound for Rsigma beta} yields
\begin{align}
\label{Sobolev embedding to Ux}
    \sup_{v \in \mathbb{R}}|U_x(v)| \leq C \|U_x\|_{L^2_{1/2+\epsilon}(\mathbb{R})} &\leq C \|V_x\|_{L^2(\mathbb{R})} .
\end{align}
From \eqref{Calculation for spherical square function} note that $t \frac{\partial}{\partial t} A_t^{\beta}(s) = F_{\beta}(t \sqrt{s})$.
Consequently, from the definition of $V_x(v)$ and making the change of variable $t=e^v$ we obtain
\begin{align}
\label{L2 norm of Vx}
    \|V_x\|_{L^2(\mathbb{R})} & = \left(\int_{0}^{\infty} |F_{\beta}(t \sqrt{\mathcal{L}}) f(x)|^2 \, \frac{dt}{t} \right)^{1/2} \\
    &\nonumber = \left(\int_{0}^{\infty} \left|t \frac{\partial}{\partial t} A_t^{\beta}(\mathcal{L}) f(x) \right|^2 \, \frac{dt}{t} \right)^{1/2} = \mathcal{G}^{\beta}(\mathcal{L}) f(x) .
\end{align}
Hence, combining \eqref{Sobolev embedding to Ux} and \eqref{L2 norm of Vx} we see that
\begin{align}
\label{Dominate error by square function}
    \sup_{t>0} |D_{\sigma}(t \sqrt{\mathcal{L}}) f(x)| &\leq C \, \mathcal{G}^{\beta}(\mathcal{L}) f(x) .
\end{align}
Consequently, from \eqref{Dominate maximal spherical by heat and error} and \eqref{Dominate error by square function} and using Theorem \ref{Theorem: Boundedness of spherical maximal function Grushin} we obtain
\begin{align*}
    \Big\|\sup_{t>0}|A_t^{\sigma}(\mathcal{L})f|\Big\|_{L^p} &\leq C \Big\|\sup_{t>0}|e^{-t^2 \mathcal{L}}f|\Big\|_{L^p} + C \|\mathcal{G}^{\beta}(\mathcal{L}) f\|_{L^p} \\
    &\leq C \Big\|\sup_{t>0}|e^{-t^2 \mathcal{L}}f|\Big\|_{L^p} + C \|\mathfrak{S}^{\alpha}(\mathcal{L})f\|_{L^p} .
\end{align*}
Finally, applying Lemma \ref{Lemma: Maximal heat semigroup} and Theorem \ref{Theorem: Stein square function Grushin} we get the required result. \qed

%%%%%%%%%%%%%%%%%%%
%%%%%%%%%%%%%%%%%%%

\subsection{Proof of Theorem \ref{Theorem: Local smoothing in Grushin setup}}
In order to prove this theorem, we use ideas from \cite{Lee_Roger_Seeger_Improved_Stein_Square_Function_2012}. First we need to consider the following square function, which is little different then the one defined in \eqref{Definition: Local square function Grushin}. Let $\zeta : \mathbb{R}^2 \to \mathbb{R}$ be a function such that it is smooth and does not vanishes on the set $\{(\eta, t) : \tfrac{1}{2} \leq \eta \leq 4 , \tfrac{1}{2} < t < \tfrac{5}{2} \}$. Then for any $j \geq 0$, we define
\begin{align*}
    \widetilde{\phi}(2^j(t-\mathcal{L}))f(x) &= \frac{1}{(2\pi)^{d_2}} \int_{\mathbb{R}^{d_2}} \sum_{k=0}^{\infty} \phi(2^j(t-[k]|\lambda|)\zeta([k]|\lambda|, t)) P_k^{\lambda} f^{\lambda}(x') \, e^{i \lambda \cdot x''} \, d\lambda .
\end{align*}

Consequently, we consider the local square function with localized frequency denoted by $\mathfrak{S}_{j, loc}^{\widetilde{\phi}}(\mathcal{L})$ and defined as in \eqref{Definition: Local square function Grushin} with $\phi$ replaced with $\widetilde{\phi}$. Then we have the following result.

\begin{lemma}
\label{Lemma: Generalized Square function estimate Grushin}
Let $\mathfrak{p}_{d_1, d_2}' \leq p < \infty$. Whenever $\alpha>\alpha_d(p)$ we have
\begin{align*}
    \|\mathfrak{S}_{j, loc}^{\widetilde{\phi}}(\mathcal{L})f\|_{L^p} &\leq C 2^{j(\alpha-\frac{1}{2})} \|f\|_{L^p} .
\end{align*}
Moreover,
\begin{align*}
    \|\mathfrak{S}_{j, loc}^{\widetilde{\phi}}(\mathcal{L})f\|_{L^2} &\leq C 2^{-j/2} \|f\|_{L^2} .
\end{align*}
    
\end{lemma}

\begin{proof}
Note that $\zeta$ is smooth and does  ot vanishes on the set where $\eta \sim 1$ and $t \sim 1$. Therefore, following the proof of Proposition \ref{Proposition: Local square function estimate Grushin} with obvious modification, one can obtain the required result. 
\end{proof}

Before we give the proof of Theorem \ref{Theorem: Local smoothing in Grushin setup}, we discuss $L^p(\mathbb{R}^n; L^2(I))$ mixed norm regularity estimates for the solutions of fractional Schr\"odinger equation associated with the Grushin operator. 

\begin{proposition}
\label{Proposition: Lp to L2 local smoothing for Grushin}
Suppose $\chi \in C_c^{\infty}(\frac{5}{8}, \frac{15}{8})$ non-negative function such that for $\eta>0$ it satisfies $\sum_{k \in \mathbb{Z}} \chi(2^{-k} \eta)= 1$. Let $\mathfrak{p}_{d_1, d_2}' \leq p < \infty$, $a \in (0, \infty)$ and $I$ be a compact interval. Then for $k \geq 1$ and $\alpha>\alpha_d(p)$ we have
\begin{align*}
    \left\|\left( \int_I |e^{i s \mathcal{L}^{a/2}} \chi(2^{-k} \sqrt{\mathcal{L}}) f|^2 \, ds \right)^{1/2} \right\|_{L^p(\mathbb{R}^n)} &\leq C 2^{k a \alpha} \|f\|_{L^p(\mathbb{R}^n)} .
\end{align*}
    
\end{proposition}

Since the above proposition can proved exactly in the same way as in \cite[Theorem 1.16]{Singh_Steins_Square_function_2026} with the corresponding modification in Grushin setup, we omit the proof for brevity.

\begin{proof}[Proof of Theorem \ref{Theorem: Local smoothing in Grushin setup}]
Put $U(t)=e^{it \mathcal{L}^{a/2}}$. First we claim the following: for $\sigma>a\alpha_d(p)$,
\begin{align}
\label{Claim with the Sobolev norm}
    \|U(t)f\|_{L^p(\mathbb{R}^d; L^2(I))} &:= \left\|\left( \int_I |e^{i t \mathcal{L}^{a/2}} f|^2 \, dt \right)^{1/2} \right\|_{L^p(\mathbb{R}^d)} \leq C \|f\|_{L^p_{\sigma}(\mathbb{R}^d)} .
\end{align}
Indeed, this can be seen as follows. Let $\chi$ be as in Proposition \ref{Proposition: Lp to L2 local smoothing for Grushin} and write $P_k = \chi(2^{-k} \sqrt{\mathcal{L}})$. Consequently, we decompose $f$ into low and high frequency as follows
\begin{align}
\label{Decomposition of f in low and high}
    f &= f_{\mathrm{low}} + f_{\mathrm{high}} := \sum_{k \leq 0} P_k f + \sum_{k \geq 1} P_k f = P_{\mathrm{low}}f + \sum_{k \geq 1} P_k f .
\end{align}
\noindent \emph{Estimate of low frequency:}
Note that $P_{\mathrm{low}}f= \rho_0(\sqrt{\mathcal{L}})f$, where $\rho_0 \in C_c^{\infty}([0, \infty))$, supported in $[0,\frac{15}{8}]$ and equals to $1$ on a neighborhood of origin. Let
\begin{align*}
    m_t(\eta) &= e^{i t \eta^{a/2}} \rho_0(\sqrt{\eta}), \qquad \eta>0 .
\end{align*}
Now we claim the following: for $s\geq 0$
\begin{align*}
    \sup_{t\in I} \|m_t\|_{L^2_{s,\mathrm{sloc}}(\mathbb{R}_+)} \leq C <\infty ,
\end{align*}
where the local Sobolev norm is defined by
\begin{align*}
    \|m\|_{L^2_{s,\mathrm{sloc}}(\mathbb{R}_+)} &= \sup_{r>0}\|\varphi m(r\cdot)\|_{L^2_s(\mathbb{R})}, \quad \text{with} \quad \varphi \in C_c^{\infty}(0, \infty) .
\end{align*}
To prove the claim, fix an integer $N\geq s$ and split the scale parameter $r>0$ into three parts: $r$ is small, $r$ is bounded away from 0 and also bounded above and when $r$ is large. Then the first two cases uniform derivative bounds follows easily and for the last case the multiplier vanishes identically. This yields the desired uniform local Sobolev bound.

Assuming the above claim for the moment, and applying Mikhlin-H\"ormander multiplier theorem for $s>d/2$ (see \cite{Martini_Muller_Grushin_2014}) we obtain
\begin{align}
\label{Application of Mikhlin-Hormander}
    \sup_{t \in I} \|m_t(\mathcal{L})f\|_{L^p(\mathbb{R}^d)} &\leq C \|f\|_{L^p(\mathbb{R}^d)} .
\end{align}
Since $p \geq 2$, applying H\"older's inequality, Fubini and \eqref{Application of Mikhlin-Hormander} gives
\begin{align}
\label{Without Sobolev low estimate}
    \|m_t(\mathcal{L})f\|_{L^p(\mathbb{R}^d; L^2(I))} &\lesssim_I \|m_t(\mathcal{L})f\|_{L^p(\mathbb{R}^d; L^p(I))} \\
    %&\nonumber = \|m_t(\mathcal{L})f\|_{L^p(I; L^p(\mathbb{R}^d))} \\
    &\nonumber \lesssim \sup_{t \in I} \|m_t(\mathcal{L})f\|_{L^p(\mathbb{R}^d)} \lesssim \|f\|_{L^p(\mathbb{R}^d)} .
\end{align}

\noindent \emph{Estimate of high frequency:}
Choose $\widetilde{\chi} \in C_c^\infty(0,\infty)$ which equals $1$ on
$\supp\chi$, and put $\widetilde{P}_k=\widetilde{\chi}(2^{-k}\sqrt{\mathcal{L}})$. Then we have
\begin{align}
\label{Relation of Pk and Pk tilde}
    P_k \widetilde{P}_k = P_k .
\end{align}
Fix $\sigma>a\alpha_d(p)$. Choose $\gamma>\alpha_d(p)$ and
$\varepsilon>0$ such that $\sigma=a(\gamma+\varepsilon)$. Then note that for $1<p<\infty$ it satisfies,
\begin{align}
\label{Lp boundedness for Pk tilde}
    \|\widetilde{P}_k f\|_{L^p(\mathbb{R}^d)} &\leq C 2^{-k\sigma} \|f\|_{L^p_\sigma(\mathbb{R}^d)}, \qquad k\geq1.
\end{align}
Indeed, the above inequality follows from Mikhlin-H\"ormander multiplier theorem (\cite{Martini_Muller_Grushin_2014}) applied to the multiplier function $2^{k\sigma} \widetilde{\chi}(2^{-k}\sqrt{\lambda})(1+\lambda)^{-\sigma/2}$.

Recall that from Proposition \ref{Proposition: Lp to L2 local smoothing for Grushin} we have
\begin{align*}
    \|e^{i t \mathcal{L}^{a/2}}P_k g\|_{L^p(\mathbb{R}^d; L^2(I))} &\leq C 2^{k a \gamma} \|g\|_{L^{p}(\mathbb{R}^d)} .
\end{align*}
Consequently, in particular taking $g= \widetilde{P}_kf$ in the previous estimate and using the facts \eqref{Relation of Pk and Pk tilde} and \eqref{Lp boundedness for Pk tilde} yields
\begin{align}
\label{Lp boundedness with Sobolev norm}
    \|e^{i t \mathcal{L}^{a/2}}P_k f\|_{L^p(\mathbb{R}^d; L^2(I))} = \|e^{i t \mathcal{L}^{a/2}}P_k \widetilde{P}_k f\|_{L^p(\mathbb{R}^d; L^2(I))} &\leq C 2^{k a \gamma-k \sigma} \|f\|_{L^{p}_{\sigma}(\mathbb{R}^d)} \\
    &\nonumber \leq C 2^{-k a \varepsilon} \|f\|_{L^{p}_{\sigma}(\mathbb{R}^d)} .
\end{align}
Define the $L^2(I)$-valued function $F(x)(t) := U(t) \sum_{k \geq 1} P_k f(x)$. Applying vector-valued Littlewood-Paley inequality (see \cite[eq. (A.23)]{Lee_Roger_Seeger_Improved_Stein_Square_Function_2012}) for $1<p<\infty$ we get
\begin{align*}
    \|F\|_{L^p(\mathbb{R}^d; L^2(I))} &\lesssim \left\|\left(\sum_{\ell \in \mathbb{Z}} \|P_{\ell} F(\cdot)\|_{L^2(I)}^2 \right)^{1/2} \right\|_{L^p(\mathbb{R}^d)} .
\end{align*}
Note that, $U(t)$ and $P_{\ell}$ commutes. Since $\sum_{k \geq 1}P_k$ is supported on $[5/4, \infty)$, $P_{\ell} \sum_{k \geq 1} P_{k}=0$ for $\ell \leq -1$. Also $P_{\ell} P_k =0$, unless $|k-\ell| \leq 1$. Hence for fixed $\ell \geq 0$,
\begin{align*}
    P_{\ell} F(x)(t) &= U(t) \sum_{k \geq 1 : |k-\ell|\leq 1} P_{\ell} P_k f(x) .
\end{align*}
Consequently, using the fact $P_{\ell} \sum_{k \geq 1} P_{k} = P_{\ell}$ for $\ell \geq 2$, we obtain
\begin{align*}
    \|F\|_{L^p(\mathbb{R}^d; L^2(I))} &\lesssim \Bigg\|\Bigg(\sum_{\ell \geq 2} \|U(t) P_{\ell} f\|_{L^2(I)}^2 \Bigg)^{1/2} \Bigg\|_{L^p(\mathbb{R}^d)} + \|f\|_{L^p(\mathbb{R}^d)} \\
    %&= \left\|\left(\sum_{\ell \geq 0} |U(t) P_{\ell} f|^2 \right)^{1/2} \right\|_{L^p(\mathbb{R}^d; L^2(I))} \\
    &= \Bigg\|\sum_{\ell \geq 2} \int_I |U(t) P_{\ell} f(\cdot)|^2 \, dt\Bigg\|_{L^{p/2}(\mathbb{R}^d)}^{1/2} + \|f\|_{L^p(\mathbb{R}^d)} .
\end{align*}
Therefore, for $p\geq 2$, applying Minkowski's integral inequality in the last inequality and using \eqref{Lp boundedness with Sobolev norm} yields
\begin{align}
\label{With Sobolev high estimate}
    \Bigg\|\sum_{k \geq 1} U(t) P_{k} f \Bigg\|_{L^p(\mathbb{R}^d; L^2(I))} &\lesssim \Bigg(\sum_{\ell \geq 2} \|U(t) P_{\ell} f\|_{L^{p}(\mathbb{R}^d)}^{2} \Bigg)^{1/2} + \|f\|_{L^p(\mathbb{R}^d)} \\
    %&\nonumber \lesssim \Big(\sum_{\ell \geq 2} 2^{-2 \ell a \varepsilon} \Big)^{1/2} \|f\|_{L^p_{\sigma}(\mathbb{R}^d)} + \|f\|_{L^p(\mathbb{R}^d)} \\
    &\nonumber \lesssim \|f\|_{L^p_{\sigma}(\mathbb{R}^d)} .
\end{align}
Consequently, combining \eqref{Without Sobolev low estimate}, \eqref{With Sobolev high estimate} and the fact \eqref{Decomposition of f in low and high} we obtain
\begin{align*}
    \|U(t)f\|_{L^p(\mathbb{R}^d; L^2(I))} &\leq \|U(t) P_{\mathrm{low}}f\|_{L^p(\mathbb{R}^d; L^2(I))} + \Big\|\sum_{k\geq 1} U(t) P_k f \Big\|_{L^p(\mathbb{R}^d; L^2(I))} \\
    &\lesssim \|f\|_{L^p_{\sigma}(\mathbb{R}^d)} .
\end{align*}
This completes the proof of required claim \eqref{Claim with the Sobolev norm}.

Actually the above argument works for any compact interval $J$, and we get
\begin{align}
\label{Mixed norm estimate on J}
    \|U(t)f\|_{L^p(\mathbb{R}^d; L^2(J))} &\lesssim \|f\|_{L^p_{\sigma}(\mathbb{R}^d)} .
\end{align}
Let, $\psi \in C_c^{\infty}(\mathbb{R})$ supported in $J$ and equals to on $I$. We set $Tf(x,t) = \psi(t) U(t) f(x)$. Since $\supp \psi \subset J$, using \eqref{Mixed norm estimate on J} provides
\begin{align}
\label{Lp estimate of T}
    \|Tf\|_{L^p(\mathbb{R}^d; L^2(\mathbb{R}))} & \leq \|\psi\|_{L^{\infty}} \|U(t)f\|_{L^p(\mathbb{R}^d; L^2(J))} \\
    &\nonumber \lesssim \|f\|_{L^p_{\sigma}(\mathbb{R}^d)} .
\end{align}
On the other hand, since $\partial_t Tf=\psi'(t) U(t)f+ i\psi(t) U(t)\mathcal{L}^{a/2}f$, applying \eqref{Mixed norm estimate on J} and \eqref{Lp estimate of T} yields
\begin{align*}
    \|\partial_t Tf\|_{L^p(\mathbb{R}^d; L^2(\mathbb{R}))} &\leq \|\psi'(t) U(t)f\|_{L^p(\mathbb{R}^d; L^2(\mathbb{R}))} + \|T(\mathcal{L}^{a/2}f)\|_{L^p(\mathbb{R}^d; L^2(\mathbb{R}))} \\
    &\lesssim \|\psi'\|_{L^{\infty}} \|U(t)f\|_{L^p(\mathbb{R}^d; L^2(J))} + \|\mathcal{L}^{a/2} f\|_{L^p_{\sigma}(\mathbb{R}^d)} \\
    &\lesssim \|f\|_{L^p_{\sigma}(\mathbb{R}^d)} + \|f\|_{L^p_{\sigma+a}(\mathbb{R}^d)} \\
    &\lesssim \|f\|_{L^p_{\sigma+a}(\mathbb{R}^d)} .
\end{align*}
Consequently, using the above two estimates we obtain
\begin{align}
\label{Sobolev estimate of T}
    \|Tf\|_{L^p(\mathbb{R}^d; L^2_1(\mathbb{R}))} &\leq \|Tf\|_{L^p(\mathbb{R}^d; L^2(\mathbb{R}))} + \|\partial_t Tf\|_{L^p(\mathbb{R}^d; L^2(\mathbb{R}))} \\
    &\nonumber \lesssim \|f\|_{L^p_{\sigma+a}(\mathbb{R}^d)} .
\end{align}
Now applying complex interpolation between \eqref{Lp estimate of T} and \eqref{Sobolev estimate of T} for $0\leq \theta \leq 1$ yields
\begin{align}
\label{Boundedness of t after interpolation}
    \|Tf\|_{L^p(\mathbb{R}^d; L^2_{\theta}(\mathbb{R}))} &\leq C \|f\|_{L^p_{\sigma+a \theta}(\mathbb{R}^d)} ,
\end{align}
where we have used the following fact from \cite[Theorem 6.4.5(7)]{Berg_Lofstrom_Interpolation_Spaces}:
\begin{align*}
    [L^2(\mathbb{R}), L^2_1(\mathbb{R})]_\theta= L^2_{\theta}(\mathbb{R}) \quad \text{and} \quad [L^p_\sigma(\mathbb{R}^d),L^p_{\sigma+a}(\mathbb{R}^d)]_\theta =L^p_{\sigma+a\theta}(\mathbb{R}^d) .
\end{align*}
If $2\leq q<\infty$, set $\theta=\frac{1}{2}-\frac{1}{q}$ and for $q=\infty$ take $\theta=(\frac{1}{2}-\frac{1}{q})+\varepsilon$ for some $\varepsilon>0$. Note that then Sobolev embedding gives $L^2_{\theta}(\mathbb{R})\hookrightarrow L^q(\mathbb{R})$. Therefore, from \eqref{Boundedness of t after interpolation} we get
\begin{align*}
    \|Tf\|_{L^p(\mathbb{R}^d; L^q(\mathbb{R}))} &\leq \|Tf\|_{L^p(\mathbb{R}^d; L^2_{\theta}(\mathbb{R}))} \leq C \|f\|_{L^p_{\sigma+a (1/2-1/q)}(\mathbb{R}^d)} .
\end{align*}
Consequently, since $\psi=1$ on $I$, we obtain
\begin{align*}
    \|U(t)f\|_{L^p(\mathbb{R}^d; L^q(I))} &= \|Tf\|_{L^p(\mathbb{R}^d; L^q(I))} \leq \|Tf\|_{L^p(\mathbb{R}^d; L^q(\mathbb{R}))} \leq C \|f\|_{L^p_{\sigma+a (1/2-1/q)}(\mathbb{R}^d)} .
\end{align*}
Since $\sigma>a \alpha_d(p)$, for $2\leq q \leq \infty$ whenever $\alpha>a[d(\frac{1}{2}-\frac{1}{p})-\frac{1}{q}]$ we get
\begin{align*}
    \|U(t)f\|_{L^p(\mathbb{R}^d; L^q(I))} &\leq C \|f\|_{L^p_{\alpha}(\mathbb{R}^d)} .
\end{align*}
This complete the proof of Theorem \ref{Theorem: Local smoothing in Grushin setup}.
\end{proof}

\appendix
\section{}
\label{Appendix}

In this section we prove Proposition \ref{Proposition: Global square function estimate Grushin}. Note that the estimate \eqref{Square function estimate for p=2 case} can be easily proved using spectral theory for Grushin operator, similarly as done in the local case (see Proposition \eqref{Proposition: Local square function estimate Grushin}). Therefore, in the following we prove \eqref{Square function estimate for p biggar than infinity}, that is, for $\mathfrak{p}_{d_1, d_2}' \leq p<\infty$ whenever $\alpha>\alpha_d(p)$ we have
\begin{align}
\label{Square function estimate for p biggar than infinity Appendix}
    \|\mathfrak{S}_{j}^{\phi}(\mathcal{L})f\|_{L^p} &\lesssim 2^{j(\alpha-1/2)} \|f\|_{L^p}, \qquad j\geq 1 .
\end{align}
The idea of the proof is taken from \cite[Proposition 4.2]{Guo_Roos_Yung_Sharp_Variation_2020}. Let $\varphi \in C_c^{\infty}(\mathbb{R})$ such that $\supp{\varphi} \subseteq [1/2,2]$ and satisfies
\begin{align*}
    \sum_{n \in \mathbb{Z}} \varphi(2^{-2n} \eta) = 1, \quad \quad \text{for all} \quad \eta>0 .
\end{align*}
With the help of above partition of unity, we write
\begin{align}
\label{Dominate global square function by local one}
    \mathfrak{S}_{j}^{\phi}(\mathcal{L})f(x) &= \left(\sum_{k \in \mathbb{Z}} \int_{2^k}^{2^{k+1}} \Big| \phi\left(2^j \left(1-\frac{\mathcal{L}}{t^2} \right) \right) f(x) \Big|^2 \, \frac{dt}{t} \right)^{1/2} \\
    &\nonumber = \left(\sum_{k \in \mathbb{Z}} \int_{1}^{2} \Big| \phi\left(2^j \left(1-\frac{\mathcal{L}}{(2^k t)^2} \right) \right) \sum_{n\in \mathbb{Z}} \varphi(2^{-2n} \mathcal{L}) f(x) \Big|^2 \, \frac{dt}{t} \right)^{1/2} \\
    &\nonumber \leq \left(\sum_{k \in \mathbb{Z}} \int_{1}^{2} \Big| \phi\left(2^j \left(1-\frac{2^{-2k}\mathcal{L}}{t^2} \right) \right) \left(\sum_{n=-2}^{2}\varphi( 2^{-2k} 2^{-2n} \mathcal{L}) f \right)(x) \Big|^2 \, dt \right)^{1/2} .
\end{align}
Let us set
\begin{align}
\label{Definition of phi t k part}
    \phi_{t,k}(\eta) := \phi\left(2^j \left(1-\frac{2^{-2k}\eta}{t^2} \right) \right) \quad \text{and} \quad \varphi_k(\eta) := \sum_{n=-2}^{2}\varphi(2^{-2k} 2^{-2n} \eta) ,
\end{align}
and denote
\begin{align*}
    \Phi_{t, k}(\mathcal{L})f := \phi_{t,k}(\mathcal{L})\varphi_k(\mathcal{L})f .
\end{align*}
We also set $I=[1,2]$ and then note that
\begin{align*}
    \left\|\|\Phi_{t, k}(\mathcal{L})f\|_{L^2(I)} \right\|_{L^p(\mathbb{R}^d)} &= \left\| \left(\int_1^2 |\phi_{t,k}(\mathcal{L})\varphi_k(\mathcal{L})f(x)|^2 \, dt \right)^{1/2} \right\|_{L^p(\mathbb{R}^d)} ,
\end{align*}
and
\begin{align*}
    \left\| \| \|\Phi_{t, k}(\mathcal{L})f\|_{L^2(I)} \|_{\ell^2(\mathbb{Z})} \right\|_{L^p(\mathbb{R}^d)} &= \left\| \left(\sum_{k \in \mathbb{Z}} \int_1^2 |\Phi_{t, k}(\mathcal{L})f(x)|^2 \, dt \right)^{1/2} \right\|_{L^p(\mathbb{R}^d)} .
\end{align*}
From \eqref{Dominate global square function by local one} we see that in order to prove \eqref{Square function estimate for p biggar than infinity Appendix}, enough to show that: for all $\mathfrak{p}_{d_1, d_2}' \leq p<\infty$ and $\alpha>\alpha_d(p)$,
\begin{align}
\label{To prove local to global}
    \left\| \| \|\Phi_{t, k}(\mathcal{L})f\|_{L^2(I)} \|_{\ell^2(\mathbb{Z})} \right\|_{L^p(\mathbb{R}^d)} &\leq C 2^{j(\alpha-1/2)} \|f\|_{L^p(\mathbb{R}^d)} . 
\end{align}
On the other hand, note that from Proposition \ref{Proposition: Local square function estimate Grushin}: for all $\mathfrak{p}_{d_1, d_2}' \leq p<\infty$ and $\alpha>\alpha_d(p)$ we have
\begin{align}
\label{Result for local square function}
    \sup_{k \in \mathbb{Z}} \left\|\|\phi_{t,k}(\mathcal{L})g\|_{L^2(I)} \right\|_{L^p(\mathbb{R}^d)} &\leq C 2^{j(\alpha-1/2)} \|g\|_{L^p(\mathbb{R}^d)} ,
\end{align}
and
\begin{align}
\label{Result for local square function in L2 case}
    \sup_{k \in \mathbb{Z}} \left\|\|\phi_{t,k}(\mathcal{L})g\|_{L^2(I)} \right\|_{L^2(\mathbb{R}^d)} &\leq C 2^{-j/2} \|g\|_{L^2(\mathbb{R}^d)} .
\end{align}

In the following, we will show that the estimates \eqref{Result for local square function} and \eqref{Result for local square function in L2 case} implies \eqref{To prove local to global}. Let $\mathscr{B}$ be the Banach space $\mathscr{B}= \ell^2(\mathbb{Z})L^2(I)$. For measurable function $F: \mathbb{R}^d \to \mathscr{B}$ define the Hardy-Littlewood maximal function by
\begin{align*}
    \mathcal{M}F(x,u) &= \sup_{B \ni x} \frac{1}{|B|} \int_B |F(y)|_{\mathscr{B}} \, dy ,
\end{align*}
and sharp maximal function by
\begin{align}
\label{Definition of sharp maximal function}
    \mathcal{M}^{\#}F(x) &= \sup_{B \ni x} \frac{1}{|B|} \int_B |F(y)-F_B|_{\mathscr{B}} \, dy ,
\end{align}
where $F_B=\frac{1}{|B|} \int_B F(y) \, dy $.

We need the following lemma, whose proof is similar to \cite[Lemma 7.1]{Guo_Roos_Yung_Sharp_Variation_2020}, so we omit the details here.
\begin{lemma}
\label{Lemma: Maximal function dominated by Sharp maximal}
Let $0<p<\infty$ and $F \in L^{p_0}(\mathbb{R}^d, \mathscr{B})$ for some $0<p_0 \leq p$. If $\mathcal{M}^{\#} \in L^p(\mathbb{R}^d)$, then $\mathcal{M}F \in L^p(\mathbb{R}^d)$ and
\begin{align*}
    \|\mathcal{M}F\|_{L^p(\mathbb{R}^d)} &\leq C \|\mathcal{M}^{\#}F\|_{L^p(\mathbb{R}^d)} .
\end{align*}
    
\end{lemma}

For $f \in L^p(\mathbb{R}^d) \cap L^2(\mathbb{R}^d)$, we define the map $\Phi(\mathcal{L})f : \mathbb{R}^d \to \mathscr{B}$ by
\begin{align*}
    \Phi(\mathcal{L})f(x) &= (\Phi_{t,k}(\mathcal{L})f(x))_{t \in I, k \in \mathbb{Z}} .
\end{align*}
Then
\begin{align*}
    |\Phi(\mathcal{L})f(x)|_{\mathscr{B}} &= \|\|\Phi_{t,k}(\mathcal{L})f(x)\|_{L^2(I)} \|_{\ell^2(\mathbb{Z})} .
\end{align*}
Note that using \eqref{Square function estimate for p=2 case}, one can easily see that $\Phi(\mathcal{L})f \in L^2(\mathbb{R}^d, \mathscr{B})$. Indeed,
\begin{align*}
    \|\Phi(\mathcal{L})f\|_{L^2(\mathbb{R}^d, \mathscr{B})}^2 &= \int_{\mathbb{R}^d} \sum_{k \in \mathbb{Z}} \int_I |\Phi_{t,k}(\mathcal{L})f(x)|^2 \, dt \, dx \lesssim \|\mathfrak{S}_{j}^{\phi}(\mathcal{L})f\|_{L^2}^2 \lesssim 2^{-j} \|f\|_{L^2}^2 .
\end{align*}
Therefore, applying Lebesgue differentiation theorem to the scalar valued function $x \mapsto |\Phi(\mathcal{L})f(x)|_{\mathscr{B}}$ and using Lemma \ref{Lemma: Maximal function dominated by Sharp maximal} with $p_0=2$, we get
\begin{align}
\label{Dominate global square function by sharp maximal}
    \left\| \| \|\Phi_{t, k}(\mathcal{L})f\|_{L^2(I)} \|_{\ell^2(\mathbb{Z})} \right\|_{L^p(\mathbb{R}^d)} = \| |\Phi(\mathcal{L})f(\cdot)|_{\mathscr{B}} \|_{L^p(\mathbb{R}^d)} &\leq \|\mathcal{M}(\Phi(\mathcal{L})f)\|_{L^p(\mathbb{R}^d)} \\
    &\nonumber \leq C \|\mathcal{M}^{\#}(\Phi(\mathcal{L})f)\|_{L^p(\mathbb{R}^d)} .
\end{align}
From the definition of the sharp maximal function $\mathcal{M}^{\#}$ \eqref{Definition of sharp maximal function} one can see that, for almost every $x \in G$ we have
\begin{align*}
    \mathcal{M}^{\#}F(x) &\sim \frac{1}{|B_{x}|} \int_{B_{x}} |F(y)-F_{B_{x}}|_{\mathscr{B}} \, dy ,
\end{align*}
for some ball $B_{x}$ containing $x$. Moreover, we may choose the ball $B_{x}$ such that its radius is $2^{r(x)}$ for some $r(x)$. Hence we obtain
\begin{align*}
    \mathcal{M}^{\#}(\Phi(\mathcal{L})f)(x) &\sim \frac{1}{|B_{x}|} \int_{B_{x}} |\Phi(\mathcal{L})f(y)-(\Phi(\mathcal{L})f)_{B_{x}}|_{\mathscr{B}} \, dy \\
    &\lesssim \mathfrak{J}_1(\Phi_{t,k}(\mathcal{L})f, x) + \mathfrak{J}_2(\varphi_k(\mathcal{L})f, x) ,
\end{align*}
where
\begin{align}
\label{Expression of J1 case}
    \mathfrak{J}_1(\Phi_{t,k}(\mathcal{L})f, x) &= \frac{1}{|B_{x}|} \int_{B_{x}} \Big( \sum_{|k+r(x)| \leq N} \|\Phi_{t,k}(\mathcal{L})f(y)-(\Phi_{t,k}(\mathcal{L})f)_{B_{x}}\|_{L^2(I)}^2 \Big)^{1/2} \, dy ,
\end{align}
and
\begin{align}
\label{Expression of J2 case}
    \mathfrak{J}_2(\varphi_k(\mathcal{L})f, x) &= \frac{1}{|B_{x}|} \int_{B_{x}} \Big( \sum_{|k+r(x)| > N} \|\phi_{t,k}(\mathcal{L})\varphi_k(\mathcal{L})f(y)-(\phi_{t,k}(\mathcal{L})\varphi_k(\mathcal{L})f)_{B_{x}}\|_{L^2(I)}^2 \Big)^{1/2} \, dy ,
\end{align}
where $N$ will be chosen later.

So that we have
\begin{align}
\label{Dominate sharp maximal by J1 and J2 case}
    \|\mathcal{M}^{\#}(\Phi(\mathcal{L})f)\|_{L^p(\mathbb{R}^d)} &\lesssim \|\mathfrak{J}_1(\Phi_{t,k}(\mathcal{L})f, x)\|_{L^p(\mathbb{R}^d)} + \|\mathfrak{J}_2(\varphi_k(\mathcal{L})f, x)\|_{L^p(\mathbb{R}^d)} .
\end{align}
Now we make the following claims: for $2 \leq p\leq \infty$,
\begin{align}
\label{Claim for sigma1}
    \|\mathfrak{J}_1(\Phi_{t,k}(\mathcal{L})f, x)\|_{L^p(\mathbb{R}^d)} &\leq C N^{\frac{1}{2}-\frac{1}{p}} \left\| \| \|\Phi_{t, k}(\mathcal{L})f\|_{L^2(I)} \|_{\ell^p(\mathbb{Z})} \right\|_{L^p(\mathbb{R}^d)} ,
\end{align}
and
\begin{align}
\label{Claim for sigma2}
    \|\mathfrak{J}_2(\varphi_k(\mathcal{L})f, x)\|_{L^p(\mathbb{R}^d)} &\leq C (2^{-j/2} + 2^{j(Q+2)} 2^{-N}) \left\| \|\varphi_{k}(\mathcal{L})f \|_{\ell^2(\mathbb{Z})} \right\|_{L^p(\mathbb{R}^d)} .
\end{align}
Assuming the claim for a moment let us first complete the proof of \eqref{To prove local to global}. Using the estimate \eqref{Result for local square function} for $\mathfrak{p}_{d_1, d_2}' \leq p<\infty$ and $\alpha>\alpha_d(p)$ we get
\begin{align}
\label{Use of local square function estimate}
    \left\| \| \|\Phi_{t, k}(\mathcal{L})f\|_{L^2(I)} \|_{\ell^p(\mathbb{Z})} \right\|_{L^p(\mathbb{R}^d)} &= \left\| \| \|\phi_{t,k}(\mathcal{L})(\varphi_{k}(\mathcal{L})f)\|_{L^2(I)} \|_{L^p(\mathbb{R}^d)} \right\|_{\ell^p(\mathbb{Z})} \\
    &\nonumber \leq C 2^{j(\alpha-1/2)} \left\| \|\varphi_{k}(\mathcal{L})f \|_{L^p(\mathbb{R}^d)} \right\|_{\ell^p(\mathbb{Z})} \\
    &\nonumber = C 2^{j(\alpha-1/2)} \left\| \|\varphi_{k}(\mathcal{L})f \|_{\ell^p(\mathbb{Z})} \right\|_{L^p(\mathbb{R}^d)} \\
    &\nonumber \leq C 2^{j(\alpha-1/2)} \left\| \|\varphi_{k}(\mathcal{L})f \|_{\ell^2(\mathbb{Z})} \right\|_{L^p(\mathbb{R}^d)} ,
    % &\leq C \delta^{\frac{1}{2}-\alpha} \|f\|_{L^p(G)} .
\end{align}
where in the last line we have used $\ell^2 \subset \ell^p$ since $p \geq 2$.

Hence plugging the estimate \eqref{Use of local square function estimate} into \eqref{Claim for sigma1} and combining with \eqref{Claim for sigma2} from the estimate \eqref{Dominate sharp maximal by J1 and J2 case} we get 
\begin{align*}
    \|\mathcal{M}^{\#}\Phi(\mathcal{L})f\|_{L^p(\mathbb{R}^d)} &\lesssim (2^{j(\alpha-1/2)} N^{\frac{1}{2}-\frac{1}{p}} + 2^{j(\alpha-1/2)} + 2^{j(Q+2)} 2^{-N}) \left\| \|\varphi_{k}(\mathcal{L})f \|_{\ell^2(\mathbb{Z})} \right\|_{L^p(\mathbb{R}^d)} .
\end{align*}
Consequently, choosing $N \sim \log_2(2+\frac{2^{j(Q+2)}}{2^{j(\alpha-1/2)}})$, from \eqref{Dominate global square function by sharp maximal} for $\mathfrak{p}_{d_1,d_2}' \leq p<\infty$ and $\alpha>\alpha_d(p)$ we obtain
\begin{align*}
    \left\| \| \|\Phi_{t, k}(\mathcal{L})f\|_{L^2(I)} \|_{\ell^2(\mathbb{Z})} \right\|_{L^p(\mathbb{R}^d)} \lesssim \|\mathcal{M}^{\#}\Phi(\mathcal{L})f\|_{L^p(\mathbb{R}^d)} &\lesssim 2^{j(\alpha-1/2)} \left\| \|\varphi_{k}(\mathcal{L})f \|_{\ell^2(\mathbb{Z})} \right\|_{L^p(\mathbb{R}^d)} \\
    &\lesssim 2^{j(\alpha-1/2)} \|f\|_{L^p(\mathbb{R}^d)} ,
\end{align*}
where in the last inequality we have used Littlewood-Paley inequality, Lemma \ref{Lemma: Littlewood Paley theory for sub-Laplacian}. This completes the proof of \eqref{To prove local to global}.

Therefore it only remains to prove the claims \eqref{Claim for sigma1} and \eqref{Claim for sigma2}. Let us start with proof of \eqref{Claim for sigma1}. First linearizing $\mathfrak{J}_1$ and using complex interpolation enough to prove \eqref{Claim for sigma1} for the case $p=2$ and $p=\infty$, that is
\begin{align}
\label{Claim for sigma1 for p=2 case}
    \|\mathfrak{J}_1(\Phi_{t,k}(\mathcal{L})f, x)\|_{L^2(\mathbb{R}^d)} &\leq C \left\| \| \|\Phi_{t, k}(\mathcal{L})f\|_{L^2(I)} \|_{\ell^2(\mathbb{Z})} \right\|_{L^2(\mathbb{R}^d)} ,
\end{align}
and
\begin{align}
\label{Claim for sigma1 for p=infty case}
    \|\mathfrak{J}_1(\Phi_{t,k}(\mathcal{L})f, x)\|_{L^{\infty}(\mathbb{R}^d)} &\leq C N^{\frac{1}{2}} \left\| \| \|\Phi_{t, k}(\mathcal{L})f\|_{L^2(I)} \|_{\ell^{\infty}(\mathbb{Z})} \right\|_{L^{\infty}(\mathbb{R}^d)} .
\end{align}
Hence the proof of the claim \eqref{Claim for sigma1} reduces to the proof of \eqref{Claim for sigma1 for p=2 case} and \eqref{Claim for sigma1 for p=infty case}. We now start proving \eqref{Claim for sigma1 for p=2 case}. First note, from \eqref{Expression of J1 case} we have
\begin{align}
\label{Estimate of J1 for p=2 case}
    \mathfrak{J}_1(\Phi_{t,k}(\mathcal{L})f, x) &\lesssim \frac{1}{|B_{x}|} \int_{B_{x}} \left\| \|\Phi_{t,k}(\mathcal{L})f(y,t)\|_{L^2(I)} \right\|_{\ell^2(\mathbb{Z})} \, dy \\
    &\nonumber\lesssim \mathcal{M} (\left\| \|\Phi_{t,k}(\mathcal{L})f\|_{L^2(I)} \right\|_{\ell^2(\mathbb{Z})})(x) .
\end{align}
Hence we obtain
\begin{align*}
     \|\mathfrak{J}_1(\Phi_{t,k}(\mathcal{L})f, x)\|_{L^2(G)} &\leq C \left\| \| \|\Phi_{t, k}(\mathcal{L})f\|_{L^2(I)} \|_{\ell^2(\mathbb{Z})} \right\|_{L^2(\mathbb{R}^d)} ,
\end{align*}
which proves \eqref{Claim for sigma1 for p=2 case}.

On the other hand to prove \eqref{Claim for sigma1 for p=infty case}, note from \eqref{Expression of J1 case} using H\"older's inequality for each $x \in \mathbb{R}^d$, we have
\begin{align*}
    \mathfrak{J}_1(\Phi_{t,k}(\mathcal{L})f, x) &\lesssim \sup_{y \in \mathbb{R}^d} \Big( \sum_{|k+r(x)| \leq N} \|\Phi_{t,k}(\mathcal{L})f(y)\|_{L^2(I)}^2 \Big)^{1/2} \\
    &\lesssim N^{1/2} \sup_{y \in \mathbb{R}^d} \sup_{k \in \mathbb{Z}} \|\Phi_{t,k}(\mathcal{L})f(y)\|_{L^2(I)} ,
\end{align*}
where the constant is uniform in $x$. Hence we get \eqref{Claim for sigma1 for p=infty case}.

Now it remains to prove \eqref{Claim for sigma2}. Again as early linearizing $\mathfrak{J}_2$ and applying complex interpolation enough to prove the following:
\begin{align}
\label{Claim for sigma2 for p=2 case}
    \|\mathfrak{J}_2(\varphi_k(\mathcal{L})f, x)\|_{L^2(\mathbb{R}^d)} &\leq C 2^{-j/2} \left\| \|\varphi_{k}(\mathcal{L})f \|_{\ell^2(\mathbb{Z})} \right\|_{L^2(\mathbb{R}^d)} ,
\end{align}
and
\begin{align}
\label{Claim for sigma2 for p=infty case}
    \|\mathfrak{J}_2(\varphi_k(\mathcal{L})f, x)\|_{L^{\infty}(\mathbb{R}^d)} &\leq C (2^{-j/2} + 2^{j(Q+2)} 2^{-N}) \left\| \|\varphi_{k}(\mathcal{L})f \|_{\ell^2(\mathbb{Z})} \right\|_{L^{\infty}(\mathbb{R}^d)} .
\end{align}
For the estimate of \eqref{Claim for sigma2 for p=2 case}, similar to \eqref{Estimate of J1 for p=2 case} from \eqref{Expression of J2 case} we have
\begin{align*}
    \mathfrak{J}_2(\varphi_k(\mathcal{L})f, x) &\lesssim \mathcal{M}(\left\| \|\phi_{t,k}(\mathcal{L})\varphi_k(\mathcal{L})f\|_{L^2(I)} \right\|_{\ell^2(\mathbb{Z})})(x) .
\end{align*}
Hence applying \eqref{Result for local square function in L2 case} yields
\begin{align*}
    \|\mathfrak{J}_2(\varphi_k(\mathcal{L})f, x)\|_{L^2(\mathbb{R}^d)} &\leq C \left\| \| \|\phi_{t,k}(\mathcal{L})\varphi_k(\mathcal{L})f\|_{L^2(I)} \|_{\ell^2(\mathbb{Z})} \right\|_{L^2(\mathbb{R}^d)} \\
    &= C \left\| \| \|\phi_{t,k}(\mathcal{L})\varphi_k(\mathcal{L})f\|_{L^2(I)} \|_{L^2(\mathbb{R}^d)} \right\|_{\ell^2(\mathbb{Z})} \\
    &\leq C 2^{-j/2} \left\| \|\varphi_k(\mathcal{L})f \|_{L^2(G)} \right\|_{\ell^2(\mathbb{Z})} \\
    &= C 2^{-j/2} \left\| \|\varphi_k(\mathcal{L})f\|_{\ell^2(\mathbb{Z})} \right\|_{L^2(\mathbb{R}^d)} ,
\end{align*}
which gives the estimate \eqref{Claim for sigma2 for p=2 case}.

Now it only remains to estimate \eqref{Claim for sigma2 for p=infty case}. First for each $x \in \mathbb{R}^d$, we decompose as follows:
\begin{align*}
    \varphi_k(\mathcal{L})f(y) &= (\chi_{2B_{x}}\varphi_k(\mathcal{L})f)(y) + (\chi_{(2B_{x})^c} \varphi_k(\mathcal{L})f)(y) .
\end{align*}
Therefore from \eqref{Expression of J2 case} we obtain
\begin{align}
\label{Split J2 into J21 and J22 case}
    \mathfrak{J}_2(\varphi_k(\mathcal{L})f, x) &\lesssim \mathfrak{J}_{21}(x) + \mathfrak{J}_{22}(x) ,
\end{align}
where
\begin{align*}
    \mathfrak{J}_{21}(x) &= \frac{1}{|B_{x}|} \int_{B_{x}} \Big( \sum_{k \in \mathbb{Z}} \|\phi_{t,k}(\mathcal{L})(\chi_{2B_{x}}\varphi_k(\mathcal{L})f)(y) -[\phi_{t,k}(\mathcal{L})(\chi_{2B_{x}}\varphi_k(\mathcal{L})f)]_{B_{x}}\|_{L^2(I)}^2 \Big)^{1/2} \, dy ,
\end{align*}
and
\begin{align}
\label{Definition of J22 case}
     \mathfrak{J}_{22}(x) &= \frac{1}{|B_{x}|} \int_{B_{x}} \Big( \sum_{|k+r(x)| > N} \|\phi_{t,k}(\mathcal{L})(\chi_{(2B_{x})^c}\varphi_k(\mathcal{L})f)(y) \\
     &\nonumber \hspace{4cm}- [\phi_{t,k}(\mathcal{L})(\chi_{(2B_{x})^c}\varphi_k(\mathcal{L})f)]_{B_{x}}\|_{L^2(I)}^2 \Big)^{1/2} \, dy .
\end{align}
For the estimate of $\mathfrak{J}_{21}(x)$, applying H\"older's inequality yields
\begin{align*}
    \mathfrak{J}_{21}(x) &\leq C \frac{1}{|B_{x}|} \int_{B_{x}} \left( \sum_{k \in \mathbb{Z}} \|\phi_{t,k}(\mathcal{L})(\chi_{2B_{x}}\varphi_k(\mathcal{L})f)(y)\|_{L^2(I)}^2 \right)^{1/2} \, dy \\
    &\leq C \left(\frac{1}{|B_{x}|} \int_{B_{x}} \sum_{k \in \mathbb{Z}} \|\phi_{t,k}(\mathcal{L})(\chi_{2B_{x}}\varphi_k(\mathcal{L})f)(y)\|_{L^2(I)}^2 \, dy \right)^{1/2} \\
    % &\leq C \frac{1}{|B_{(x,u)}|} \left(\sum_{k \in \mathbb{Z}} \int_{B_{(x,u)}} \|\phi_{t,k}(\mathcal{L})(\chi_{2B_{(x,u)}}\varphi_k(\mathcal{L})f)(y,t)\|_{L^2(I)}^2 \, d(y,t) \right)^{1/2} \\
    &= C \frac{1}{|B_{x}|^{1/2}} \left\| \| \|\phi_{t,k}(\mathcal{L})(\chi_{2B_{x}}\varphi_k(\mathcal{L})f)\|_{L^2(I)} \|_{L^2(\mathbb{R}^d)} \right\|_{\ell^2(\mathbb{Z})} .
\end{align*}
Now in the above estimate using \eqref{Result for local square function in L2 case} provides
\begin{align*}
    \mathfrak{J}_{21}(x) &\leq C \frac{2^{-j/2}}{|B_{x}|^{1/2}} \left\| \| \chi_{2B_{x}}\varphi_k(\mathcal{L})f\|_{L^2(\mathbb{R}^d)} \right\|_{\ell^2(\mathbb{Z})} \\
    &= C 2^{-j/2} \left(\frac{1}{|B_{x}|} \int_{2B_{x}} \|\varphi_k(\mathcal{L})f(y)\|_{\ell^2(\mathbb{Z})}^2 \, dy \right)^{1/2} \\
    &\leq C 2^{-j/2} \sup_{y \in \mathbb{R}^d} \|\varphi_k(\mathcal{L})f(y)\|_{\ell^2(\mathbb{Z})} .
\end{align*}
Therefore we obtain
\begin{align}
\label{Final estimate of I}
    \|\mathfrak{J}_{21}(x)\|_{L^{\infty}(\mathbb{R}^d)} &\leq C 2^{-j/2} \left\| \|\varphi_{k}(\mathcal{L})f \|_{\ell^2(\mathbb{Z})} \right\|_{L^{\infty}(\mathbb{R}^d)} .
\end{align}
Next we will estimate $\mathfrak{J}_{22}(x)$. Note that from \eqref{Definition of J22 case} we have
\begin{align}
\label{First estimate of J22 case}
     & \mathfrak{J}_{22}(x) \\
     &\nonumber \leq C \frac{1}{|B_{x}|^2} \int_{B_{x}} \int_{B_{x}} \left( \sum_{|k+r(x)| > N} \|\phi_{t,k}(\mathcal{L})(\chi_{(2B_{x})^c}\varphi_k(\mathcal{L})f)(y) \right. \\
     &\nonumber \hspace{6cm}\left. -\phi_{t,k}(\mathcal{L})(\chi_{(2B_{x})^c}\varphi_k(\mathcal{L})f)(z)\|_{L^2(I)}^2 \right)^{1/2} \, dy \, dz \\
     &\nonumber \leq C \sup_{y, z \in B_{x}} \Bigg( \sum_{|k+r(x)| > N} \Bigg\|\int_{(2B_{x})^c} [\mathcal{K}_{\phi_{t,k}(\mathcal{L})}(y,a) - \mathcal{K}_{\phi_{t,k}(\mathcal{L})}(z,a)] (\varphi_k(\mathcal{L})f)(a) \, da \Bigg\|_{L^2(I)}^2 \Bigg)^{1/2} \\
     &\nonumber \leq C \sup_{y,z \in B_{x}} \Bigg( \sum_{|k+r(x)| > N} \bigg|\int_{(2B_{x})^c} \sup_{t \in I} |\mathcal{K}_{\phi_{t,k}(\mathcal{L})}(y,a) \\
     &\nonumber \hspace{5cm} - \mathcal{K}_{\phi_{t,k}(\mathcal{L})}(z,a)| \, da \Bigg|^2 \, \Bigg)^{1/2} \| \|\varphi_k(\mathcal{L})f\|_{\ell^{\infty}(\mathbb{Z})} \|_{L^{\infty}(\mathbb{R}^d)} .
\end{align}
Now we make the following claim: for all $x \in \mathbb{R}^d$
\begin{align}
\label{Claim: for gradient kernel estimate}
     & \sup_{y,z \in B_{x}} \Bigg( \sum_{|k+r(x)| > N} \bigg|\int_{(2B_{x})^c} \sup_{t \in I} |\mathcal{K}_{\phi_{t,k}(\mathcal{L})}(y,a) - \mathcal{K}_{\phi_{t,k}(\mathcal{L})}(z,a)| \, da \Bigg|^2 \, \Bigg)^{1/2} \leq C 2^{j(Q+2)} 2^{-N} .
\end{align}
Assuming the claim, from \eqref{First estimate of J22 case} we obtain
\begin{align}
\label{Final estimate of II}
    \|\mathfrak{J}_{22}(x)\|_{L^{\infty}(\mathbb{R}^d)} &\leq C 2^{j(Q+2)} 2^{-N} \| \|\varphi_k(\mathcal{L})f\|_{\ell^{\infty}(\mathbb{Z})} \|_{L^{\infty}(\mathbb{R}^d)} \\
    &\nonumber \leq C 2^{j(Q+2)} 2^{-N} \| \|\varphi_k(\mathcal{L})f\|_{\ell^{2}(\mathbb{Z})} \|_{L^{\infty}(\mathbb{R}^d)} .
\end{align}
Therefore combining \eqref{Final estimate of I} and \eqref{Final estimate of II} from \eqref{Split J2 into J21 and J22 case} we see that
\begin{align*}
    \|\mathfrak{J}_2(\varphi_k(\mathcal{L})f, x)\|_{L^{\infty}(\mathbb{R}^d)} &\leq C (2^{-j/2} + 2^{j(Q+2)} 2^{-N}) \left\| \|\varphi_{k}(\mathcal{L})f \|_{\ell^2(\mathbb{Z})} \right\|_{L^{\infty}(\mathbb{R}^d)} ,
\end{align*}
and the proof of \eqref{Claim for sigma2 for p=infty case} is completed.

Therefore in remains to verify the claim \eqref{Claim: for gradient kernel estimate}. From \eqref{Definition of phi t k part} recall that
\begin{align*}
    \phi_{t,k}(\eta) = \phi\left(2^j\left(1-\frac{2^{-2k}\eta}{t^2} \right) \right) \quad \text{and} \quad \supp{\phi_{t,k}} \subseteq [2^{2k}t^2(1-2^{-j}), 2^{2k}t^2(1+2^{-j})].
\end{align*}
Since $t \in [1,2]$ and $j \geq 1$, we have $\supp{\phi_{t,k}} \subseteq [0, 2^{2(k+2)}]$. Therefore, Proposition \ref{Proposition: Pointwise kernel estimate for linear kernel} yields
\begin{align}
\label{Poitwise kernel with delta}
    |X^{\Gamma} \mathcal{K}_{\phi_{t,k}(\mathcal{L})}(x,y)| &\leq C 2^{k|\Gamma|} |B(x, 2^{-k})|^{-1} 2^{j(Q+2)} (1+2^{k} \varrho(x,y))^{-Q-1} .
\end{align}
If $y,z \in B_{x}$ and $k+r(x)>N$, then using \eqref{Poitwise kernel with delta} with $\Gamma=0$ and Lemma \ref{Lemma: Outside distance} we have
\begin{align}
\label{Kernel estimate without gradient estimate}
     & \int_{(2B_{x})^c} \sup_{t \in I} |\mathcal{K}_{\phi_{t,k}(\mathcal{L})}(y,a) - \mathcal{K}_{\phi_{t,k}(\mathcal{L})}(z,a)| \, da \\
     &\nonumber \leq \int_{(2B_{x})^c} \sup_{t \in I} (|\mathcal{K}_{\phi_{t,k}(\mathcal{L})}(y,a)| + |\mathcal{K}_{\phi_{t,k}(\mathcal{L})}(z,a)|) \, da \\
     &\nonumber \leq C\, 2^{j(Q+2)} \sum_{b \in \{y,z\}} |B(b, 2^{-k})|^{-1} \int_{\varrho(b,a) \gtrsim 2^{r(x)}} \frac{da}{(1+2^{k} \varrho(b,a))^{Q+1}} \\
     &\nonumber \leq C\, 2^{j(Q+2)} \sum_{b \in \{y,z\}} |B(b, 2^{-k})|^{-1} 2^{-k(Q+1)} 2^{-r(x)(Q+1)} |B(b, 2^{r(x)})| \\
     &\nonumber \leq C\, 2^{j(Q+2)} 2^{-k-r(x)} ,
\end{align}
where in the last inequality we have used $|B(b, 2^{r(x)})| \lesssim 2^{Q(k+r(x))} |B(b, 2^{-k})|$ from \eqref{Doubling property}.

On the other hand, if $y,z \in B_{x}$ and $k+r(x)<-N$, then using mean value theorem (see \cite[Lemma 2.2]{Molla_Singh_Commutator_Grushin}), applying \eqref{Poitwise kernel with delta} with $|\Gamma|=1$ and Lemma \ref{Lemma: distance weight integral} we get
\begin{align}
\label{Kernel estimate with gradient estimate}
    & \int_{(2B_{x})^c} \sup_{t \in I} |\mathcal{K}_{\phi_{t,k}(\mathcal{L})}(y,a) - \mathcal{K}_{\phi_{t,k}(\mathcal{L})}(z,a)| \, da \\
    &\nonumber \leq C \int_0^1 \int_{(2B_{x})^c} \sup_{t \in I} \varrho(y,z) |X\mathcal{K}_{\phi_{t,k}(\mathcal{L})}(\gamma(v),a)| \, da \, dv \\
    &\nonumber \leq C 2^{r(x)} 2^{j(Q+2)} 2^{k} \int_0^1 |B(\gamma(v), 2^{-k})|^{-1} \int_{\mathbb{R}^d} \frac{1}{(1+2^{k} \varrho(\gamma(v),a))^{Q+1}} \, da \, dv \\
    &\nonumber \leq C 2^{j(Q+2)} 2^{k+r(x)} ,
\end{align}
where $\gamma$ is a horizontal curve joining between $y$ and $z$ and in the second last line we have used $\varrho(y,z) \lesssim 2^{r(x)}$.

Finally, combining \eqref{Kernel estimate without gradient estimate} and \eqref{Kernel estimate with gradient estimate} we obtain
\begin{align*}
     & \Bigg( \sum_{|k+r(x)| > N} \bigg|\int_{(2B_{x})^c} \sup_{t \in I} |\mathcal{K}_{\phi_{t,k}(\mathcal{L})}(y,a) - \mathcal{K}_{\phi_{t,k}(\mathcal{L})}(z,a)| \, da \Bigg|^2 \, \Bigg)^{1/2} \\
     &\leq C 2^{j(Q+2)} \Bigg(\sum_{k+r(x) > N} 2^{-2(kQ-r(x))} + \sum_{k+r(x,u) < -N} 2^{2(k+r(x))} \Bigg)^{1/2} \\
     &\leq C 2^{j(Q+2)} 2^{-N} ,
\end{align*}
which proves the claim \eqref{Claim: for gradient kernel estimate}. \qed

\section*{Acknowledgments}
The author is supported from institute post-doctoral fellowship, Indian Institute of Science Education and Research Mohali.

\providecommand{\bysame}{\leavevmode\hbox to3em{\hrulefill}\thinspace}
\providecommand{\MR}{\relax\ifhmode\unskip\space\fi MR }
% \MRhref is called by the amsart/book/proc definition of \MR.
\providecommand{\MRhref}[2]{%
  \href{http://www.ams.org/mathscinet-getitem?mr=#1}{#2}
}
\providecommand{\href}[2]{#2}

\end{document}